\documentclass[12pt,letterpaper]{article}
\ifdefined\XeTeXversion\else
\usepackage[T1]{fontenc}
\usepackage[utf8]{inputenc}
\fi
\usepackage{lmodern}
\usepackage{amsmath,amssymb,amsthm}
\usepackage[pass]{geometry}
\usepackage{xcolor}
\allowdisplaybreaks[1]
\usepackage[stretch=10,shrink=10,step=5]{microtype}
\makeatletter
\renewcommand{\paragraph}{\@startsection{paragraph}{4}{\z@}%
  {-8pt plus -1pt minus -1pt}{3pt plus 1pt minus 1pt}{\normalfont\normalsize\bfseries}}
\makeatother
\usepackage[bookmarks=true,colorlinks=true,linkcolor=blue,citecolor=blue,urlcolor=blue]{hyperref}
\hypersetup{pdftitle={An asymptotically tight bound on the defect in the list version of Hadwiger's conjecture},pdfauthor={Yangyan Gu and Rongxing Xu},pdfkeywords={Hadwiger's conjecture, defective coloring, list coloring, complete minors}}
\newtheorem{theorem}{Theorem}[section]
\newtheorem{lemma}[theorem]{Lemma}

\newtheorem{conjecture}[theorem]{Conjecture}
\newtheorem{claim}{Claim}[section]
\numberwithin{equation}{section}
\theoremstyle{plain}
\newtheorem{definition}{Definition}[section]
\theoremstyle{remark}

\theoremstyle{plain}
\newcommand{\Prob}{\mathbb P}
\newcommand{\E}{\mathbb E}
\title{\large\bfseries An asymptotically tight bound on the defect in the list version of Hadwiger's conjecture}
\author{Yangyan Gu\thanks{School of Mathematics, Physics and Information Science, Shaoxing University, Zhejiang, 312000, China. Email: \href{mailto:yygu@usx.edu.cn}{\textcolor{black}{\texttt{yygu@usx.edu.cn}}}. Supported by the National Natural Science Foundation of China (Young Scientists Fund, Grant No.~12601684; General Program, Grant No.~12671412).}\qquad Rongxing Xu\thanks{School of Mathematical Sciences, Zhejiang Normal University, Jinhua, Zhejiang, 321004, China. Email: \href{mailto:xurongxing@zjnu.edu.cn}{\textcolor{black}{\texttt{xurongxing@zjnu.edu.cn}}}. Supported by the National Natural Science Foundation of China (Young Scientists Fund, Grant No.~12401472).}}
\date{\today}
\begin{document}
\maketitle

\begin{abstract}
\hypersetup{linkcolor=black,citecolor=black,urlcolor=black}
A coloring has defect at most $d$ if each vertex has at most $d$
neighbors of its own color. For an integer $t\ge2$, let $\lambda(t)$
be the least integer $d$ such that every $K_{t+1}$-minor-free graph
has a $t$-coloring of defect at most $d$. Define $\lambda_\ell(t)$
analogously, requiring each vertex to receive a color from an
arbitrary list of $t$ colors assigned to it. Clearly,
$\lambda(t)\le\lambda_\ell(t)$.
Edwards, Kang, Kim, Oum and Seymour
\hyperlink{cite.EKKOS2015}{\mbox{[\emph{SIAM J. Discrete Math.}, 2015]}}
proved that $\lambda(t)=O(t^2\ln t)$. Their proof also gives
$\lambda_\ell(t)=O(t^2\ln t)$. For ordinary coloring, van den Heuvel and Wood
\hyperlink{cite.HW2018}{\mbox{[\emph{J. Lond. Math. Soc.}, 2018]}}
improved the bound to $\lambda(t)\le t-1$ for $t\ge3$.
We prove that
\[
 \lambda_\ell(t)=(1+o(1))\frac{\ln t}{\ln\ln t}.
\]
For all sufficiently large $t$, this also improves the upper bound on $\lambda(t)$.
\end{abstract}
\noindent\textbf{Keywords.} Hadwiger's conjecture, defective coloring, list coloring, complete minors.

\section{Introduction}

All graphs are finite and simple. A graph $H$ is a \emph{minor} of $G$
if it can be obtained from a subgraph of $G$ by contracting edges.
A graph is \emph{$H$-minor-free} if it has no $H$ minor.

A \emph{$k$-coloring} of a graph $G$ assigns each vertex a color from
a fixed set of $k$ colors. Following Cowen, Cowen and
Woodall~\cite{CCW1986}, we say that a coloring has \emph{defect at
most $d$} if each vertex has at most $d$ neighbors of its own color.
A coloring is proper if it has defect zero.

A \emph{$k$-list assignment} $L$ of $G$ assigns each vertex $v$ a set
$L(v)$ of $k$ colors. An \emph{$L$-coloring} of $G$ assigns each vertex
$v$ a color from $L(v)$. In the list version of defective coloring,
introduced independently by Eaton and Hull~\cite{EH1999} and
\v{S}krekovski~\cite{S1999}, we require an $L$-coloring of defect
at most $d$ for every $k$-list assignment $L$.

For an integer $t\ge2$, the parameter $\lambda(t)$, first studied by
Edwards, Kang, Kim, Oum and Seymour~\cite{EKKOS2015}, is the least
integer $d$ such that every $K_{t+1}$-minor-free graph has a $t$-coloring
of defect at most $d$. Hadwiger's conjecture~\cite{H1943}
is equivalent to the assertion that $\lambda(t)=0$ for every integer
$t\ge2$. OpenAI~\cite{O2026-1} recently disproved this conjecture.
It follows that $\lambda(t)\ge1$ for all sufficiently large $t$.
In the other direction, Edwards et al.~\cite{EKKOS2015} proved that
$\lambda(t)=O(t^2\ln t)$. For $t\ge3$, van den Heuvel and Wood~\cite{HW2018}
observed that the decomposition of van den Heuvel et al.~\cite{HOQRS2017}
implies $\lambda(t)\le3t-7$ and improved this bound to $\lambda(t)\le t-1$.

Norin and Steiner~\cite{NS2026} proved the Linear Hadwiger Conjecture,
which states that $\chi(G)=O(t)$ for every $K_{t+1}$-minor-free
graph $G$. More recently, Norin~\cite{N2026} proved that
$\chi(G)\le 3t-2$. A conjecture of Steiner~\cite{S2024} on hypergraph
coloring would imply the stronger bound
$\chi(G)\le\lceil\frac{3t}{2}\rceil$.

In a $t$-coloring of defect at most $d$, each color class induces
a graph of maximum degree at most $d$ and hence can be partitioned
into at most $d+1$ independent sets. Thus every $K_{t+1}$-minor-free
graph $G$ satisfies $\chi(G)\le(\lambda(t)+1)t$. In particular,
a constant upper bound on $\lambda(t)$ would imply the Linear
Hadwiger Conjecture, and $\lambda(t)\le1$ would imply $\chi(G)\le2t$.

\begin{conjecture}\label{conj:ordinary}
There is an absolute constant $C$ such that $\lambda(t)\le C$ for
every integer $t\ge2$. Perhaps one can take $C=1$.
\end{conjecture}

Morin (see Wood~\cite{W2026}) conjectured that there is an absolute
constant $c$ such that for every integer $t\ge2$, every
$K_{t+1}$-minor-free graph has a $t$-coloring in which each
monochromatic component has at most $c$ vertices. This is stronger
than Conjecture~\ref{conj:ordinary}. Wood~\cite{W2026} recently
conjectured that $c=2$ suffices. This is equivalent to saying that
one can take $C=1$ in Conjecture~\ref{conj:ordinary}.

For list coloring, let $\lambda_\ell(t)$ be the least integer $d$
such that every $K_{t+1}$-minor-free graph $G$ admits an $L$-coloring
of defect at most $d$ for every $t$-list assignment $L$ of $G$. Clearly,
$\lambda_\ell(t)\ge\lambda(t)\ge1$ for all sufficiently large $t$.
As Ossona de Mendez, Oum and Wood~\cite{OOW2019} observed, the proof
of Edwards et al.~\cite{EKKOS2015} also applies to lists,
so $\lambda_\ell(t)=O(t^2\ln t)$. To our knowledge, this was the
best previous upper bound.

% The proof of van den Heuvel and Wood~\cite{HW2018} does not extend
% directly to list coloring. They partition $V(G)$ into sets
% $V_1,\ldots,V_m$ such that each $G[V_i]$ has maximum degree at most
% $t-1$ and each $V_i$ is adjacent to at most $t-1$ earlier parts.
% They color the parts in order, assigning all vertices of $V_i$ a
% single color unused on the earlier parts adjacent to $V_i$. Thus
% every monochromatic edge has both ends in the same part. For an
% arbitrary $t$-list assignment, the vertices of $V_i$ need not have
% a common color in their lists.
%
% We determine the leading term of $\lambda_\ell(t)$.

We show that $\lambda_\ell(t)$ is unbounded, disproving the list
version of Conjecture~\ref{conj:ordinary}. In fact, we determine the
leading term of $\lambda_\ell(t)$.

\begin{theorem}\label{thm-main}
As $t$ tends to infinity,
\[
 \lambda_\ell(t)=(1+o(1))\frac{\ln t}{\ln\ln t}.
\]
\end{theorem}

Since $\lambda(t)\le\lambda_\ell(t)$, by Theorem~\ref{thm-main} we have
$\lambda(t)\le(1+o(1))\frac{\ln t}{\ln\ln t}$. For all sufficiently
large $t$, this improves on the bound $\lambda(t)\le t-1$ of
van den Heuvel and Wood~\cite{HW2018}.

In Section~\ref{sec-lower} we prove the lower bound in
Theorem~\ref{thm-main} using a construction similar to that of
Steiner~\cite{S2022}. For the upper bound we assign weights to the
vertices of a $K_{t+1}$-minor-free graph $G$ and partition them
into levels. Vertices of equal weight form a level, and those of
larger weight come first.
In Section~\ref{sec:weights-main} we introduce two rules for
increasing the weights to control the distribution of neighbors
among the levels. We show that if a weight exceeds $|V(G)|$, then
many vertices must have reached the same weight by the second
rule. In Section~\ref{sec:weight-proof} we restrict the choice of
vertices in the second rule. Under this restriction, if a weight
exceeded $|V(G)|$, we could use the neighborhoods of these vertices
just before they reached the common weight to construct a $K_{t+1}$
minor. Thus the weights are bounded, and the process stops with
the desired ordered partition.

We color the vertices in rounds. We use the numbers of neighbors
at earlier levels to estimate how many colors will remain at each
vertex and to distinguish between small and large vertices.
In Section~\ref{sec:order} we use the levels and these estimates
to schedule a round for each vertex. We show
how to color the small vertices in each round while keeping enough
colors for the remaining vertices. In Section~\ref{sec:color} we
complete each round and prove that every vertex receives a color
in its scheduled round or the next. We then bound the number of
neighbors of each vertex that receive its color.

We end this section with some notation. For a graph $G$ and a set
$S\subseteq V(G)$, let $G[S]$ be the subgraph of $G$ induced by $S$
and $G-S=G[V(G)\setminus S]$. The \emph{neighborhood} $N_G(S)$ of $S$
consists of all vertices in $V(G)\setminus S$ with a neighbor in $S$.
For $v\in V(G)$, let $N_G(v)=N_G(\{v\})$ and $N_G[v]=N_G(v)\cup\{v\}$.
The degree of $v$ is $d_G(v)=|N_G(v)|$, and $\Delta(G)$ denotes the
maximum degree of $G$. When $G$ is clear, we omit the subscript $G$
and use $N(S)$, $N(v)$ and $N[v]$.

Two disjoint vertex sets are \emph{adjacent} if an edge joins them.
An \emph{$H$-model} in $G$ consists of pairwise disjoint nonempty
connected vertex sets, called \emph{branch sets}, one for each
vertex of $H$, with adjacent branch sets for adjacent vertices
of $H$. Thus $G$ has an $H$ minor if and only if it contains an
$H$-model.

\section{Proof of the lower bound in Theorem~\ref{thm-main}}\label{sec-lower}

We construct a graph consisting of two cliques of the same order
with few missing edges between them. We then paste many copies
of this graph along one of the cliques. If the defect is less
than their common order, our choice of lists forces the other
clique in some copy to use colors from a small common set. The
construction is similar to those in~\cite{S2022,W2018}.

\subsection{Two cliques with few missing edges between them}\label{sec:outline-lower}

We choose the missing edges between the two cliques at random.
To bound the number of non-neighbors of each vertex, we use the
following form of the Chernoff bound.

\begin{lemma}[{Chernoff bound~\cite{MU2017}}]\label{lem:chernoff}
Let $X$ be a sum of independent $0$--$1$ random variables and let
$\mu$ be its mean. If $0<a\le\mu$, then $\Prob(X\ge\mu+a)\le\exp(-\frac{a^2}{3\mu})$.
\end{lemma}

Let
\begin{equation}\label{eq-random-parameters}
 n=t-\left\lceil\frac{t\ln\ln t}{\ln t}\right\rceil,\qquad
 r=\left\lceil\frac{4n}{\ln t}\right\rceil.
\end{equation}

\begin{lemma}\label{lem-lower-block}
For all sufficiently large $t$, there is a $K_{t+1}$-minor-free graph $H$
whose vertex set can be partitioned into two cliques $A$ and $B$ of
size $n$ each and in which every vertex has at most $r$ non-neighbors.
\end{lemma}

\begin{proof}
Let $A$ and $B$ be disjoint sets of $n$ vertices each. We form a
random bipartite graph $J$ on $(A,B)$ by including each possible edge
independently with probability $p=\frac{2}{\ln t}$. In the complement
$H$ of $J$, both $A$ and $B$ are cliques, and each vertex $v$ has
exactly $d_J(v)$ non-neighbors. We show that with probability
tending to one, $H$ has no $K_{t+1}$ minor and $\Delta(J)\le r$.

Suppose that $H$ contains a $K_{t+1}$-model and let $s=t+1-n$.
Choosing one vertex from each branch set leaves only $2n-(t+1)$
vertices. At most $2n-(t+1)$ branch sets can contain another
vertex, so at least $2s$ branch sets are singletons.

Interchanging $A$ and $B$ if necessary, we may assume that at least $s$
of these singletons lie in $B$. Let $X$ consist of $s$ such vertices.
Since at most $n$ branch sets meet $B$, we can choose $s$ branch
sets $Y_1,\ldots,Y_s$ contained in $A$. Every $x\in X$ has a
neighbor in each $Y_i$.

Now let $X\subseteq B$ be a fixed set of $s$ vertices and let
$Y_1,\ldots,Y_s$ be fixed pairwise disjoint nonempty subsets of $A$.
For $x\in X$ and $1\le i\le s$, the probability that all edges
from $x$ to $Y_i$ are missing in $H$ is $p^{|Y_i|}$. Distinct pairs $(x,i)$
involve disjoint sets of random edges. Thus the probability that
every $x\in X$ has a neighbor in each $Y_i$ is
\[
 \prod_{i=1}^s(1-p^{|Y_i|})^s
 \le \exp\left(-s\sum_{i=1}^s p^{|Y_i|}\right)
 \le \exp\left(-s^2p^{\frac ns}\right).
\]
The last inequality follows from the arithmetic--geometric mean
inequality and $\sum_{i=1}^s|Y_i|\le n$, since
\[
 \frac1s\sum_{i=1}^s p^{|Y_i|}
 \ge p^{\frac1s\sum_{i=1}^s |Y_i|}\ge p^{\frac ns}.
\]

There are at most $2^n$ choices for $X$. To count the choices for
$(Y_1,\ldots,Y_s)$, we label each vertex of $A$ by $i$ if it belongs
to $Y_i$ and by $0$ if it belongs to none of the sets. There are at most
$(s+1)^n$ such labelings. By the union bound, allowing either $A$ or $B$
to contain the chosen singletons, we have
\begin{equation}\label{eq-random-decay}
 \Prob(H\text{ contains a }K_{t+1}\text{ minor})\le
     2[2(s+1)]^n\exp\left(-s^2p^{\frac ns}\right).
\end{equation}
By equation~\eqref{eq-random-parameters}, we have
\[
 s=\left\lceil\frac{t\ln\ln t}{\ln t}\right\rceil+1
 >\frac{t\ln\ln t}{\ln t}>\frac{t}{\ln t},
 \qquad \frac ns<\frac{\ln t}{\ln\ln t}.
\]
Since $p=\frac2{\ln t}<1$, we have
\[
 s^2p^{\frac ns}
 \ge \frac{t^2}{(\ln t)^2}
       \exp\left(\frac{\ln t}{\ln\ln t}(\ln 2-\ln\ln t)\right)
 =\frac{t}{(\ln t)^2}\exp\left(\frac{(\ln 2)\ln t}{\ln\ln t}\right)
 \ge 3n\ln t.
\]
The last inequality holds since $\frac{\ln t}{(\ln\ln t)^2}$ tends to infinity.
As $2(s+1)\le t$ for sufficiently large $t$, the right side of
inequality~\eqref{eq-random-decay} is at most $2t^{-2n}$.

For each vertex $v$, the degree $d_J(v)$ is a sum of $n$ independent
Bernoulli random variables with mean $p$, so $\E[d_J(v)]=np$.
Since $r\ge2np$, by Lemma~\ref{lem:chernoff} with $\mu=a=np$
and the union bound over the $2n$ vertices, we have
\[
 \Prob(\Delta(J)>r)
 \le\sum_{v\in A\cup B}\Prob(d_J(v)>2np)
 \le 2n \exp\left(-\frac{np}{3}\right)=o(1),
\]
where the last equality holds since $\frac{np}{\ln n}$ tends to infinity.

Thus with positive probability $H$ has no $K_{t+1}$ minor and each
vertex has at most $r$ non-neighbors, as required.
\end{proof}

\subsection{Pasting copies along a clique}

To paste copies of the graph in Lemma~\ref{lem-lower-block},
we use the following lemma of Bar\'at, Joret and Wood~\cite{BJW2011}.

\begin{lemma}[{\cite{BJW2011}}]\label{lem:paste}
If two $K_{t+1}$-minor-free graphs are pasted along a common
clique, then the resulting graph is $K_{t+1}$-minor-free.
\end{lemma}

The construction works for lists of any size $k\ge t$.

\begin{lemma}\label{lem:lower-lists}
Let $n$ and $r$ be as in equation~\eqref{eq-random-parameters}.
For all sufficiently large $t$ and every integer $k\ge t$, there
are a $K_{t+1}$-minor-free graph $G$ and a $k$-list assignment
$L$ of $G$ such that every $L$-coloring of $G$ has defect at least
$\lfloor\frac{n-1}{k-n+r}\rfloor$.
\end{lemma}

\begin{proof}
Let $H$ be as in Lemma~\ref{lem-lower-block}.
We start with $k^n n^2$ disjoint copies $H_i^j$ of $H$, where
$1\le i\le k^n$ and $1\le j\le n^2$, and identify the copies of $A$
vertex by vertex. Let $B_i^j$ be the copy of $B$ in $H_i^j$.
Since $A$ is a clique, by repeated applications of
Lemma~\ref{lem:paste} the resulting graph $G$ is
$K_{t+1}$-minor-free.

We assign pairwise disjoint lists $L(u)$ of $k$ colors to the
vertices $u\in A$. Let $\phi_1,\ldots,\phi_{k^n}$ be the colorings
of $A$ from these lists. We reserve the $n^2$ copies indexed by
$i$ for the coloring $\phi_i$. Let $C$ be a set of $k-n+r$ colors
disjoint from $\bigcup_{u\in A}L(u)$. By Lemma~\ref{lem-lower-block}, each
$v\in B_i^j$ has at least $n-r$ neighbors in $A$. We form $L(v)$
by adding to $C$ the colors that $\phi_i$ assigns to any $n-r$
of these neighbors. Since the lists on $A$ are pairwise disjoint,
the added colors are distinct. None is in $C$, so
$|L(v)|=|C|+n-r=k$.

Let $\psi$ be an $L$-coloring of $G$ of defect $d$. Since
$k-n+r\ge1$, we may assume that $d<n$. On $A$, the coloring $\psi$ agrees with
some $\phi_i$. Each of the $n$ vertices of $A$ is incident with
at most $d$ monochromatic edges. Thus at most $nd<n^2$ monochromatic
edges join $A$ to $B_i^1,\ldots,B_i^{n^2}$. For some $j$ there is
no monochromatic edge between $A$ and $B_i^j$.

For each $v\in B_i^j$, every color in $L(v)$ that is not in $C$ is
the color of a neighbor of $v$ in $A$. Thus all $n$ vertices of
$B_i^j$ receive colors in $C$, and at least $\lceil\frac{n}{|C|}\rceil$
of them receive the same color. Since $B_i^j$ is a clique,
\[
 d\ge\left\lceil\frac{n}{|C|}\right\rceil-1
 =\left\lfloor\frac{n-1}{k-n+r}\right\rfloor.\qedhere
\]
\end{proof}

We apply Lemma~\ref{lem:lower-lists} with $k=t$. By
equation~\eqref{eq-random-parameters}, we have
\[
 \frac{t\ln\ln t}{\ln t}
 \le t-n+r
 \le\frac{t\ln\ln t}{\ln t}+\frac{4t}{\ln t}+2.
\]
Thus $t-n+r\sim\frac{t\ln\ln t}{\ln t}$. Since $n\sim t$, we have
\[
 \lambda_\ell(t)
 \ge\left\lfloor\frac{n-1}{t-n+r}\right\rfloor
 \sim\frac{\ln t}{\ln\ln t}.
\]

\section{Counting weight increases}\label{sec:weights-main}

Let $G$ be a nonempty $K_{t+1}$-minor-free graph. Throughout the
proof of the upper bound, $\varepsilon\in(0,10^{-5})$ is fixed
and $t$ is sufficiently large in terms of $\varepsilon$.

We assign a weight to each vertex and place vertices of equal
weight in the same level. A vertex with many neighbors at earlier
levels may have few colors left when we come to color it. In
that case we need a stronger bound on the number of neighbors
near its own level. We first specify the two conditions on the
weights that we shall use. We then show that if some weight exceeds
$|V(G)|$, then many vertices must have reached the same weight
by an increase made when the weight function was stable.

\subsection{Conditions on the weights}\label{sec:counts}

Vertices of larger weight come first. The weights are powers of
$\beta$, where
\[
 p=\left\lfloor\frac{20000}{\varepsilon}\right\rfloor+1,\qquad
 \beta=(\ln t)^{20/p}.
\]

\begin{definition}\label{def:level}
Let $f\colon V(G)\to\{1,\beta,\beta^2,\ldots\}$ be a weight function.
For each $v\in V(G)$, the \emph{level} of $v$ with respect to $f$ is
\[
 \ell_f(v)=1+\log_\beta\frac{\max_{x\in V(G)}f(x)}{f(v)}.
\]
For each integer $j\ge0$, let
\[
 N_f^j(v)=\{u\in N(v):\ell_f(u)\le\ell_f(v)-j\}.
\]
\end{definition}

For example, if the weights are $1,\beta,\ldots,\beta^k$,
then the vertices of weights $\beta^k,\beta^{k-1},\ldots,1$ form
levels $1,2,\ldots,k+1$, respectively. The nonempty levels form
an ordered partition of $V(G)$. We retain empty levels in the
numbering. Since $\ell_f(v)-\ell_f(u)=\log_\beta(f(u)/f(v))$,
we have
\[
 N_f^j(v)=\{u\in N(v):f(u)\ge\beta^j f(v)\}.
\]

If we avoid the colors used on $N_f^j(v)$, at least $t-|N_f^j(v)|$
colors remain in a list of $t$ colors at $v$. Increasing $j$ can
improve this bound, but we then have to account for the colors
used on the intervening levels. Let $a=p^5$. Starting with
$j=7a$, we compare the bounds at successive levels by dividing
each new bound by a further factor of $a$.

\begin{definition}\label{def:slack}
For a weight function $f$ and a vertex $v\in V(G)$, the
\emph{slack} of $v$ with respect to $f$ is
\[
 s_f(v)=\max\left\{1,\max_{i\ge0}
             \frac{t-|N_f^{7a+i}(v)|}{a^i}\right\},
\]
where $i$ ranges over the nonnegative integers.
\end{definition}

When $f$ is clear, we abbreviate $\ell_f(v)$, $N_f^j(v)$ and
$s_f(v)$ to $\ell(v)$, $N^j(v)$ and $s(v)$, respectively.

We use the definition in two ways. First, for every integer $i\ge0$,
\begin{equation}\label{eq:profile}
 t-|N^{7a+i}(v)|\le a^i s(v).
\end{equation}
Thus if $s(v)$ is small, even $N^{7a+i}(v)$ has at least
$t-a^i s(v)$ vertices. Second, if $s(v)>1$, equality holds
for some $i$, since the quotient in Definition~\ref{def:slack}
tends to zero as $i$ tends to infinity. For this choice of $i$,
avoiding the colors on $N^{7a+i}(v)$ leaves at least $a^i s(v)$
colors. We will use this latter bound when we start keeping
colors for $v$.

Suppose that $x$ has many neighbors at much earlier levels.
How many neighbors can $x$ have at its own level? We use a
weighted count in which each neighbor far enough ahead of $x$
counts for nearly one and each neighbor at the same level counts
for less. For $y$ adjacent to $x$, we also need to bound the
number of neighbors of $y$ at the level of $x$. We therefore
count the neighbors of the two ends of an edge together, counting
each common neighbor only once.

For a nonempty set $S\subseteq V(G)$, let $\gamma_S=\max_{x\in S}f(x)$.
The contribution of $z\in N(S)$ depends on the ratio
$c=f(z)/\gamma_S$. For $b\ge1$ and $c>0$, let
\[
 \psi_b(c)=\frac{c}{c+\beta^{3/2}\ln(3b)(1+|\log_\beta c|)^2}.
\]
We use $b=t$ for every $S$. When the slack is small we need a
stronger bound. For this purpose let $\rho=\exp((\ln\ln t)^4)$.

\begin{definition}\label{def:stable}
A weight function $f$ is \emph{stable} if for every set $S$
consisting of a single vertex or the two ends of an edge, the
inequality
\begin{equation}\label{eq:stable}
 \sum_{z\in N(S)}\psi_b\left(\frac{f(z)}{\gamma_S}\right)
 \le t-\frac12
\end{equation}
holds if $b=t$ or if $b=\rho^{100}$ and some $x\in S$ satisfies
\begin{equation}\label{eq:tight}
 a^{\log_\beta(\gamma_S/f(x))}s(x)\le\rho^2.
\end{equation}
\end{definition}

For $S=\{x\}$ the extra condition is simply $s(x)\le\rho^2$.
For $S=\{x,y\}$ with $\ell(x)\le\ell(y)$, we use the stronger
bound if $s(x)\le\rho^2$ or $a^{\ell(y)-\ell(x)}s(y)\le\rho^2$.
Indeed, $\gamma_S=f(x)$ in this case.

A vertex at least $p$ levels earlier than every vertex in $S$
contributes at least $\psi_t(\beta^p)$, which tends to one since
$\beta^p=(\ln t)^{20}$. The difference between the two choices of
$b$ is more apparent at weight $\gamma_S$. Here the contribution is
\[
 \psi_b(1)=\frac{1}{1+\beta^{3/2}\ln(3b)}.
\]
Replacing $t$ by $\rho^{100}$ replaces $\ln(3t)$ in the denominator
by $\ln 3+100(\ln\ln t)^4$. Thus the same bound in
inequality~\eqref{eq:stable} allows far fewer neighbors of weight
$\gamma_S$.

A vertex $v$ is \emph{small} if $s(v)\le\rho$ and \emph{large}
otherwise. For a small vertex, stability will suffice. At a large
vertex we may have too many neighbors at its own level even when
$f$ is stable.

For each $v$, let $D_v=N^{4p}(v)$. These are the neighbors at
least $4p$ levels earlier than $v$. Since $4p<7a$, we have
$N^{7a}(v)\subseteq D_v$. By inequality~\eqref{eq:profile} with $i=0$,
\begin{equation}\label{eq:initial}
 t-|D_v|\le t-|N^{7a}(v)|\le s(v)\le t.
\end{equation}
For a large vertex $v$, let $B_v$ consist of the large neighbors
$u$ of $v$ not in $D_v$ that satisfy
\[
 \ell(u)<\ell(v)+6a \qquad\text{and}\qquad s(u)<\beta^3s(v).
\]
Let $B_v^0$ be the set of vertices in $B_v$ at the level of $v$.

Let
\[
 d_0=(1+20\varepsilon)\frac{\ln t}{\ln\ln t}
 \qquad\text{and}\qquad \omega=p^{-30a}.
\]
In any coloring of $B_v^0$, at most $|B_v^0|/d_0$ colors occur
at least $d_0$ times. We distinguish two types of large vertices
by comparing this bound with $\omega^4s(v)$.

\begin{definition}\label{def:main}
Let $v$ be a large vertex. We call $v$ a \emph{main vertex} if
\[
 |B_v^0|\ge\omega^4d_0s(v)
\]
and an \emph{ordinary vertex} if $|B_v^0|<\omega^4d_0s(v)$.
The \emph{main neighbors} and \emph{ordinary neighbors} of any
vertex $x$ are the main and ordinary vertices in $N(x)$, respectively.
\end{definition}

At a main vertex $v$ we have to consider all of $B_v$. Let
\[
 q(v)=\frac{|B_v|}{d_0}.
\]
There are at most $q(v)$ colors that occur at least $d_0$ times on
$B_v$. Some neighbors in $B_v$ may already have been colored by
the time we consider $v$. In particular, a neighbor with much
smaller slack may be colored earlier even if it is at the same
level as $v$. We count the vertices of
\[
 A_v=\{u\in B_v:2s(u)\le q(v)\}
\]
individually, as we do the vertices of $D_v$. Each remaining
neighbor in $B_v$ counts as $1/d_0$. Since $D_v$ and $B_v$ are
disjoint, the total is
\[
 |D_v|+|A_v|+\frac{|B_v\setminus A_v|}{d_0}
 \le |D_v|+|A_v|+q(v).
\]

Our aim is to find a stable weight function for which
$|D_v|+|A_v|+q(v)\le t+\varepsilon\omega^4s(v)$ at every main
vertex $v$. Stability alone controls the neighborhoods we need
when coloring small vertices. The additional inequality will
ensure that a main vertex cannot remain uncolored in two
consecutive rounds in which we try to color it.

\subsection{Two rules for increasing the weights}\label{sec:increases}

We start with weight one at every vertex. Suppose that
inequality~\eqref{eq:stable} fails at $S$. If we raise the weight
of each vertex of $S$ to $\beta\gamma_S$, then $\gamma_S$ increases
by a factor of $\beta$. Thus each neighbor of $S$ contributes less to
the sum in inequality~\eqref{eq:stable}. On the other hand, a vertex
of $S$ may now contribute more to the sum for another set.

After each increase we recompute the levels and all other quantities
that depend on $f$. The two rules for increasing weights are as follows.

\begin{enumerate}
\renewcommand{\theenumi}{R\arabic{enumi}}
\renewcommand{\labelenumi}{\theenumi}
\item\label{increase:unstable} Suppose that $f$ is not stable.
If inequality~\eqref{eq:stable} fails with $b=t$ for some singleton
or pair of adjacent vertices, let $S$ be any such set.
Otherwise, take $b=\rho^{100}$ and choose a singleton or pair
of adjacent vertices $S$ for which inequality~\eqref{eq:stable}
fails and some $x\in S$ satisfies inequality~\eqref{eq:tight}.
In either case we raise the weight of every vertex in $S$ to
$\beta\gamma_S$.
\item\label{increase:stable} If $f$ is stable, we choose a vertex $v$ and
multiply $f(v)$ by $\beta$.
\end{enumerate}

Increasing a single weight by~\ref{increase:stable} may cause
inequality~\eqref{eq:stable} to fail at several sets. To estimate
how many vertices then reach a given weight by~\ref{increase:unstable},
we need two bounds. The first concerns the contribution of
neighbors at earlier levels. The second uses contractions to
bound the number of sets at which we apply~\ref{increase:unstable}.

\subsubsection{A bound on weighted neighborhoods}

When we use~\ref{increase:unstable} with $b=\rho^{100}$,
inequality~\eqref{eq:stable} still holds with $b=t$.
A neighbor that lies well before every vertex of $S$ contributes
nearly one to the sum in inequality~\eqref{eq:stable}. We estimate
the error in counting it as one. For $b\in\{t,\rho^{100}\}$ and
$c\ge\beta^p$, we have
\begin{equation}\label{eq:score}
 1-\psi_b(c)\le\frac1{\sqrt c}.
\end{equation}
Indeed, let $j=\log_\beta c$. Since $j\ge p$ and
$(1+j)^2/\beta^{j/2}$ is decreasing in $j$, we have
\[
 \frac{\beta^{3/2}\ln(3b)(1+j)^2}{\sqrt c}
 \le\frac{\beta^{3/2}\ln(3t)(1+p)^2}{(\ln t)^{10}}<1.
\]
Here we used $\beta^{p/2}=(\ln t)^{10}$. Thus the denominator
in the definition of $\psi_b(c)$ is at most $c+\sqrt c$, and
inequality~\eqref{eq:score} follows.

For a neighbor of smaller weight, we need a lower bound on its
contribution. If $\beta^{-6a}\le c\le1$, then
\begin{equation}\label{eq:score-small}
 \psi_b(c)\ge\frac{c}{\beta^2\ln t}.
\end{equation}
In fact, $|\log_\beta c|\le6a$, so the denominator is at most
$1+\beta^{3/2}\ln(3t)(1+6a)^2\le\beta^2\ln t$ for sufficiently
large $t$. We will also use the fact that $\psi_b$ is increasing.
This follows since $(1+|\log_\beta c|)^2/c$ is decreasing for
$c>0$ when $\ln\beta>2$.

\begin{lemma}\label{lem:layer}
Suppose that inequality~\eqref{eq:stable} holds for $S$ and $b\in\{t,\rho^{100}\}$.
Let $T\subseteq N(S)$ be the disjoint union of sets $T_i$, $i\ge0$.
Suppose that for some $s_0>0$ and every integer $i\ge0$,
\[
 t-\left|\bigcup_{j\ge i}T_j\right|\le a^i s_0
 \qquad\text{and}\qquad
 f(z)\ge\beta^{p+i}\gamma_S\quad\text{for every }z\in T_i.
\]
Then
\[
 \sum_{i\ge0}\beta^{-i/2}|T_i|\le4as_0,\qquad
 \sum_{z\in T}\psi_b(f(z)/\gamma_S)\ge |T|-\frac{4as_0}{(\ln t)^5}.
\]
\end{lemma}

\begin{proof}
For $z\in T_i$ we have $f(z)/\gamma_S\ge\beta^{p+i}$. Thus by
inequality~\eqref{eq:score},
\[
 1-\psi_b\left(\frac{f(z)}{\gamma_S}\right)
 \le\beta^{-(p+i)/2}
 =\frac{\beta^{-i/2}}{(\ln t)^{10}}\le\frac{\beta^{-i/2}}{(\ln t)^5}.
\]
Summing over $T$ and using inequality~\eqref{eq:stable}, we have
\[
 |T|-t\le\sum_{z\in T}\bigl(1-\psi_b(f(z)/\gamma_S)\bigr)
 \le\frac1{(\ln t)^5}\sum_{i\ge0}\beta^{-i/2}|T_i|.
\]
Since $T_i$ is disjoint from $\bigcup_{j\ge i+1}T_j$, we have
$|T_i|\le |T|-t+a^{i+1}s_0$. Multiplying by $\beta^{-i/2}$
and summing over $i$, we obtain
\[
 \sum_{i\ge0}\beta^{-i/2}|T_i|
 \le \frac{|T|-t}{1-1/\sqrt\beta}+\frac{as_0}{1-a/\sqrt\beta}
 \le \frac2{(\ln t)^5}\sum_{i\ge0}\beta^{-i/2}|T_i|+2as_0.
\]
For the last inequality we used the upper bound on $|T|-t$
and $\sqrt\beta\ge2a$. Since $\frac2{(\ln t)^5}\le\frac12$,
the sum on the left is at most $4as_0$. By inequality~\eqref{eq:score},
the sum of $1-\psi_b(f(z)/\gamma_S)$ over $z\in T$ is therefore
at most $\frac{4as_0}{(\ln t)^5}$.
\end{proof}

\subsubsection{Making sets of neighbors into cliques}

Let $(A,B)$ be a partition of the vertex set of a graph $J$.
We call the vertices of $B$ \emph{roots} and prescribe a set
$B(x)\subseteq N_J(x)\cap B$ of roots for each $x\in A$.
If $B(x)$ is a clique of order at least $t$, then $B(x)\cup\{x\}$
contains a $K_{t+1}$. We would like to obtain such a clique by
contractions. Two difficulties arise. A contraction may use $x$
itself, and it may identify two roots in $B(x)$.

Let $\mu$ be a nonnegative measure on $A$ and
$f^*\colon B\to[1,\infty)$ a weight function on the roots.
For $x\in A$ and $Q\subseteq B$, let $\mu(x)=\mu(\{x\})$ and
$f^*(Q)=\sum_{u\in Q}f^*(u)$.

We contract pairwise disjoint connected sets covering $B$, each
containing at least one root. Singletons are allowed. Let $B'(x)$
be the image of $B(x)$ after the contractions.
For $x\in A$, let $\xi(x)>0$ be the allowed decrease in
$|B(x)|$, and let
\[
 \sigma(x)=\frac{\mu(x)}{16\xi(x)}
                \sum_{u\in B(x)}\frac1{f^*(u)}.
\]

\begin{lemma}\label{lem:merge}
Let $m\ge4$. Suppose that for every $x\in A$ we have
$\sigma(x)\le1$, that $f^*(u)\ge\mu(x)$ for each $u\in B(x)$,
and that at most $m$ pairs of vertices in $B(x)$ are nonadjacent.
We can perform the contractions described above and delete some
of the remaining vertices of $A$ so that the following hold,
where $Z_1$ consists of the vertices of $A$ contracted or deleted.
\begin{enumerate}
\renewcommand{\theenumi}{(\arabic{enumi})}
\renewcommand{\labelenumi}{\textup{\theenumi}}
\item\label{merge:loss} $\mu(Z_1)\le(4+64\ln m)f^*(B)+
 \sum_{x\in A}\mu(x)\sigma(x)+m^{-3}\mu(A)$.
\item\label{merge:clique} For every $x\in A\setminus Z_1$, the set $B'(x)$
is a clique and $|B(x)|-|B'(x)|\le\xi(x)$.
\item\label{merge:path} Let $P$ be an $x,y$-path of length at most three
in $J[A\setminus Z_1]$, and let $u\in B(x)$ and $v\in B(y)$.
If $\mu(z)\le\min\{f^*(u),f^*(v)\}$ for every $z\in V(P)$,
then the images of $u$ and $v$ coincide or are adjacent.
\end{enumerate}
\end{lemma}

\begin{proof}
Initially each root forms a singleton. We enlarge and join these
sets, keeping them connected and pairwise disjoint. The weight
of a set is the maximum weight of a root in it. A vertex of $A$
is unused if it belongs to none of the sets.

Consider two nonadjacent sets. If $B(x)$ meets both sets for
some unused $x$, then $x$ has a neighbor in each and we can join
them through $x$. The number of sets meeting $B(y)$ then decreases
by one for every other unused vertex $y$ for which $B(y)$ meets
both sets. For all other unused vertices it stays the same.

Let $d$ be the smaller of the weights of the two sets. Joining
them decreases the sum of the weights by $d$. To decide whether
to join them, let $c$ be the sum of $\mu(x)/\xi(x)$ over all
unused $x$ for which $B(x)$ meets both sets. Whenever
$0<c\le64d\ln m$, we join the two sets through one such $x$.
We repeat until no such pair remains.

For each vertex $y$ still unused, every decrease by one in the
number of sets meeting $B(y)$ contributes $\mu(y)/\xi(y)$ to
the sum of the values of $c$ over all the joins. If the decrease
exceeds $\xi(y)$, the contribution is at least $\mu(y)$. Since
the sum of the values of $d$ is at most $f^*(B)$, the total
measure of these vertices is at most $64f^*(B)\ln m$.

At each unused vertex $x$ we now choose at most one root.
For each $u\in B(x)$ the probability of choosing $u$ is
$\mu(x)/(16\xi(x)f^*(u))$. These probabilities sum to
$\sigma(x)\le1$, and with probability $1-\sigma(x)$ we choose
no root. The choices at distinct vertices are independent.
If $x$ chooses $u$, we add $x$ to the set containing $u$.

Consider a pair of sets that were nonadjacent just before the
random choices. If $c>0$, then $c>64d\ln m$. Each $x$ in the sum
defining $c$ has a prescribed root of weight at most $d$ in the
set of weight $d$. If $x$ chooses this root, the two sets become
adjacent, since $x$ has a neighbor in the other set. The choices
at the vertices $x$ are independent, so the probability that
the two sets remain nonadjacent is at most
\[
 \prod_x\left(1-\frac{\mu(x)}{16\xi(x)d}\right)
 \le\exp\left(-\frac c{16d}\right)<m^{-4},
\]
where the product is over the same vertices as the sum defining $c$.

For each unused $x$ of positive measure before the random choices,
every pair of nonadjacent sets that both meet $B(x)$ has $c>0$.
There are at most $m$ such pairs, since each accounts for a
different nonadjacent pair in $B(x)$. By the union bound, the probability
that any of these pairs remains nonadjacent is at most $m\cdot m^{-4}=m^{-3}$.
Thus the expected total measure of the vertices added at random
and the unused vertices at which the clique condition fails is at most
\[
 \sum_{x\in A}\mu(x)\sigma(x)+m^{-3}\mu(A).
\]
Vertices of measure zero do not affect this bound. We fix a choice
for which the total measure is at most this large. Adding a vertex
to one set does not identify any roots. Hence the bound
$64f^*(B)\ln m$ still applies to the unused vertices at which
the decrease exceeds $\xi(x)$. We delete all unused vertices at
which either requirement in~\ref{merge:clique} fails.

Suppose that~\ref{merge:path} fails for a path $P$ and roots $u,v$. The sets
containing $u$ and $v$ are distinct and nonadjacent. We join them
by adding the vertices of $P$, using the edges $ux$ and $yv$.
For each remaining $z$, the sets meeting $B(z)$ are pairwise
adjacent by~\ref{merge:clique}. Thus at most one of the two sets meets $B(z)$,
so~\ref{merge:clique} still holds. Each join reduces the number of sets. We
repeat until~\ref{merge:path} holds and contract each set to a vertex.

It remains to count the vertices used to join sets. In the first
part of the proof the joining vertex $x$ has a prescribed root in
each set, so $\mu(x)\le d$. In the last part, by the hypothesis
on $P$, each of its at most four vertices has measure at most
$\min\{f^*(u),f^*(v)\}\le d$. The sum of the weights of the sets
starts at $f^*(B)$, drops by $d$ at each join and does not change
when we add vertices at random. Thus the vertices used in all the
joins have total measure at most $4f^*(B)$. Adding the three
bounds proves~\ref{merge:loss}.
\end{proof}

Suppose now that $J$ is $K_{t+1}$-minor-free and that for each
$x\in A$ there are at most $m$ nonadjacent pairs in $B(x)$,
where $m\ge4$, and
\[
 \sum_{u\in B(x)}\frac1{f^*(u)}<2(|B(x)|-t+1).
\]
With counting measure on $A$ and $\xi(x)=(|B(x)|-t+1)/2$,
we have $\sigma(x)<1/4$. If some vertex $x$ remained, then by
Lemma~\ref{lem:merge}\ref{merge:clique} we would have $|B'(x)|>t-1$.
Since $x$ is adjacent to every vertex of the clique $B'(x)$,
the minor would contain a $K_{t+1}$. Thus $Z_1=A$. By
Lemma~\ref{lem:merge}\ref{merge:loss} and $m^{-3}\le1/4$, we have
$|A|\le(4+64\ln m)f^*(B)+|A|/2$, and hence
\begin{equation}\label{eq:count-merge}
 |A|\le(8+128\ln m)f^*(B).
\end{equation}

\subsubsection{Counting vertices of a given weight}

To find many vertices that reached the same weight
by~\ref{increase:stable}, we bound the number that reached it
by~\ref{increase:unstable}. The vertex in~\ref{increase:stable}
may be chosen arbitrarily.

\begin{lemma}\label{lem:increases}
Let $\widehat f$ be the weight function after any finite sequence
of increases. Choose $f_0>0$ to maximize
$f_0|\{x:\widehat f(x)\ge f_0\}|$, and let
$r=|\{x:\widehat f(x)\ge f_0\}|$. If $f_0>1$, then at least
$\frac{3r}{4}$ vertices have weight exactly $f_0$ and reached
$f_0$ by~\textup{\ref{increase:stable}}.
\end{lemma}

\begin{proof}
Suppose that $f_0>1$. By the choice of $f_0$, for every $c>0$ we have
\[
 c|\{x:\widehat f(x)\ge c\}|\le f_0 r.
\]
Some vertex has weight $f_0$, since otherwise we could increase
$f_0$ without changing $r$. As all weights are powers of $\beta$,
the weights greater than $f_0$ are at least $\beta f_0$. Taking
$c=\beta f_0$, we see that there are at most $r/\beta$ such vertices.
It remains to count the vertices that reached $f_0$ by~\ref{increase:unstable}.

The sets $S$ on which we raised the weights to $f_0$ by~\ref{increase:unstable}
are pairwise disjoint since weights only increase. At most
$r/\beta$ of these sets contain a vertex of final weight greater
than $f_0$. We discard these sets. For a fixed $b\in\{t,\rho^{100}\}$,
let $\mathcal D$ consist of the remaining sets $S$ for which
we used~\ref{increase:unstable} with this value of $b$. We show that
$|\mathcal D|\le r/32$.

\paragraph{Step~1. Choosing the roots at random.}
We shall contract each of several sets $S\in\mathcal D$ to a
vertex and apply inequality~\eqref{eq:count-merge}. For this we
need many roots in $N(S)$ for each of these sets, but the total
weight of the roots should be small.

Let $\gamma=f_0/\beta$. Just before we increased the weights on
$S\in\mathcal D$, we had $\gamma_S=\gamma$. To compare the
inequalities that failed at different sets $S$, we replace the
weight of each neighbor $z$ at that time by its final weight
$\widehat f(z)$. For $\widehat f(z)=\gamma\beta^i$, where
$i\in\mathbb Z$, let
\[
 g(z)=\frac{\beta^i}{\beta^{3/2}\ln(3b)(1+|i|)^2}.
\]
Since $\psi_b$ is increasing, for every $S\in\mathcal D$ we have
\[
 \sum_{z\in N(S)}\frac{g(z)}{1+g(z)}
 =\sum_{z\in N(S)}\psi_b\left(\frac{\widehat f(z)}{\gamma}\right)
 >t-\frac12.
\]
By the choice of $f_0$, at most $\frac{\beta r}{\beta^i}$ vertices
have weight $\widehat f(z)=\gamma\beta^i$. Thus
\begin{equation}\label{eq:total}
 \sum_z g(z)\le
 \frac{r}{\sqrt\beta\ln(3b)}
 \sum_{i\in\mathbb Z}\frac1{(1+|i|)^2}
 \le\frac{3r}{\sqrt\beta\ln(3b)}.
\end{equation}

For each vertex $z$, independently of all other vertices,
we decide whether to put $z$ in the set $B$ of roots as follows.
If $g(z)\ge\frac14$, we put $z$ in $B$ and assign it weight
$f^*(z)=8g(z)$. If $g(z)<\frac14$, we put $z$ in $B$ with
probability $4g(z)$ and give it weight $2$ if chosen.
In both cases the expected contribution of $z$ to $f^*(B)$ is
$8g(z)$, so $\E[f^*(B)]=8\sum_z g(z)$.

For each $S$ we count the roots in $N(S)$, subtracting the
reciprocal of the weight of each root. Let
\[
 Z_z=
 \begin{cases}
  1-\frac1{f^*(z)}&\text{if }z\in B,\\
  0&\text{if }z\notin B.
 \end{cases}
\]
If $g(z)\ge\frac14$, then $f^*(z)=8g(z)\ge1+g(z)$ and hence
$Z_z\ge\frac{g(z)}{1+g(z)}$. If $g(z)<\frac14$, then $Z_z$ is
$\frac12$ with probability $4g(z)$ and zero otherwise. Thus in
the latter case
\[
 \E[e^{-Z_z}]=1-4g(z)(1-e^{-1/2})\le e^{-g(z)}.
\]
In either case $\E[e^{-Z_z}]\le\exp(-\frac{g(z)}{1+g(z)})$.

For any fixed $S\in\mathcal D$, if $\sum_{z\in N(S)} Z_z\le t-1$,
then $\prod_{z\in N(S)}e^{-Z_z}\ge e^{1-t}$. By Markov's
inequality and independence, we have
\[
 \Prob\left(\sum_{z\in N(S)} Z_z\le t-1\right)
 \le e^{t-1}\prod_{z\in N(S)}\E[e^{-Z_z}]
 \le \exp\left(t-1-\sum_{z\in N(S)}\frac{g(z)}{1+g(z)}\right)
 <e^{-1/2}.
\]
For each outcome we keep the sets $S\in\mathcal D$ for which
$\sum_{z\in N(S)}Z_z>t-1$ and $S\cap B=\emptyset$. Since the
sets in $\mathcal D$ are disjoint, at most $|B|$ meet $B$.

Since the retained sets $S$ are pairwise disjoint, connected and
disjoint from $B$, we can contract each of them to a vertex $x_S$.
Let $A$ be the set of the resulting vertices. For each $x_S\in A$,
we can prescribe a set $B(S)\subseteq N(S)\cap B$ of roots satisfying
\[
 \sum_{z\in B(S)}\left(1-\frac1{f^*(z)}\right)>t-1,
 \quad\text{or equivalently}\quad
 \sum_{z\in B(S)}\frac1{f^*(z)}<|B(S)|-t+1.
\]
Indeed, the first inequality holds for $N(S)\cap B$ by the choice
of $S$. Each summand is at least $\frac12$, so at most $2t$
roots suffice. Each $x_S$ is adjacent to every vertex of $B(S)$.

If $b=t$, we may now apply inequality~\eqref{eq:count-merge}
with $m=4t^2$, since $|B(S)|\le2t$. Thus
\[
 |A|\le(8+128\ln(4t^2))f^*(B).
\]
For $b=t$ we can therefore proceed directly to
\hyperref[step:count]{Step~4}. When $b=\rho^{100}$, the factor
$\ln t$ in this estimate is too large, since the denominator in
inequality~\eqref{eq:total} contains only $\ln(3b)$. In the next
two steps we reduce the number of nonadjacent pairs in the image
of each $B(S)$ to at most $4b^2$, so that we can take $m=4b^2$.

\paragraph{Step~2. Prescribing roots for each set.}
Suppose now that $b=\rho^{100}$. We choose $B(S)$ more carefully.
For each $x_S\in A$ we first find at least $t-b$ neighbors of
$S$ that are certain to be chosen as roots and have large weight.
Let $f$ be the weight function just before the increase on $S$.
By~\ref{increase:unstable}, some $x\in S$ satisfies
inequality~\eqref{eq:tight}. Let
$d=\log_\beta(\gamma/f(x))$ and $j=\lceil\log_\beta b^{100}\rceil$.
For $T=N^{7a+d+j}(x)$, by inequalities~\eqref{eq:profile}
and~\eqref{eq:tight} we have
\[
 t-|T|\le a^{d+j}s(x)\le a^j\rho^2
 \le ab^{1/10}\rho^2\le b,
\]
where $\log_\beta a<1/1000$ and $\rho^2=b^{1/50}$.

For each integer $i\ge0$, let $T_i$ consist of the vertices of $T$
at level $\ell(x)-7a-d-j-i$. Each $z\in T_i$ has weight
$f(z)=\beta^{7a+d+j+i}f(x)=\beta^{7a+j+i}\gamma>\gamma$.
In particular, $z\notin S$ and hence $T\subseteq N(S)$. By
inequality~\eqref{eq:profile},
\[
 t-\left|\bigcup_{k\ge i}T_k\right|
 =t-|N^{7a+d+j+i}(x)|\le a^{i+d+j}s(x)\le a^ib.
\]
By~\ref{increase:unstable}, the sum in inequality~\eqref{eq:stable} with
$\psi_t$ was at most $t-\frac12$ just before the increase.
Since $j\ge p$, by Lemma~\ref{lem:layer} applied to $\psi_t$ with
$s_0=\rho^{100}$, we have $\sum_{i\ge0}\beta^{-i/2}|T_i|\le4ab$.
For every $z\in T_i$, we have $\widehat f(z)\ge\beta^{j+i}\gamma$,
and hence
\[
 g(z)\ge
 \frac{\beta^{j+i}}{\beta^{3/2}\ln(3b)(1+j+i)^2}
 \ge b^{99}\beta^{i/2}.
\]
Here $(1+j+i)^2\le(1+j)^2\beta^{i/2}$ and
$\beta^{3/2}\ln(3b)(1+j)^2\le b$.
Thus $T\subseteq B$ with probability one. Since $|T|\ge t-b$,
we may take any $\min\{t,|T|\}$ vertices of $T$ for $X_S$.
Since $f^*(z)\ge g(z)$ on $B$,
\[
 \sum_{z\in X_S}\frac1{f^*(z)}
 \le b^{-99}\sum_{i\ge0}\beta^{-i/2}|T_i|\le4ab^{-98}.
\]

Starting with $X_S$, we add vertices of $N(S)\cap B$ one at a time
until the resulting set $B(S)$ satisfies
$\sum_{z\in B(S)}\left(1-\frac1{f^*(z)}\right)>t-1$.
This is possible by the choice of $S$. The vertices of $X_S$
contribute at least $|X_S|-4ab^{-98}>|X_S|-1$, and each additional
vertex contributes at least $\frac12$. Hence
\[
 |B(S)\setminus X_S|\le 2(t-|X_S|)\le 2b,\qquad
 |B(S)|\le 2t-|X_S|\le t+b.
\]

\paragraph{Step~3. Reducing the number of nonadjacent pairs.}
For each $x_S$ we want the image of $X_S$ to be a clique.
We also need each of the at most $2b$ other roots in $B(S)$
to be adjacent to all but at most $b$ vertices of this clique.

Let $B_1=\bigcup_S X_S$. For $z\in B\setminus B_1$ let
$\mu(z)$ be the number of sets $B(S)$ containing $z$, and let
$B_2$ consist of the vertices with $\mu(z)>b^{10}$.
Since $|B(S)\setminus X_S|\le2b$, we have
\[
 \sum_{z\in B\setminus B_1}\mu(z)\le2b|A|,\qquad
 |B_2|\le\frac{2|A|}{b^9}.
\]
For each $z\in B\setminus(B_1\cup B_2)$ in turn, if some remaining
$x_Q$ satisfies $z\in B(Q)$, we contract the edge $zx_Q$, keeping
the name $z$ for the resulting vertex. Let $X(z)=X_Q$ in this
case and $X(z)=\emptyset$ otherwise. Thus $z$ is adjacent to
every vertex of $X(z)$, and we have used at most $|B|$ vertices
of $A$.

We apply Lemma~\ref{lem:merge} to the graph induced by $B$ and the
remaining vertices of $A$. The roots are the vertices of
$B_1\cup B_2$, with weight $f^*(z)/b^{10}$ on $B_1$ and $b^2$
on $B_2$. At each remaining $x_S$ we take measure one and prescribe
$B(S)\cap(B_1\cup B_2)$. At each $z\in B\setminus(B_1\cup B_2)$
we take measure $\mu(z)$ and prescribe $X(z)$. Every root in
$B_1$ has weight at least $b^{89}$, whereas $\mu(z)\le b^{10}$.

We take $m=t^4$ and allow a decrease of $\frac12$ at every
vertex. Each prescribed set has at most $t+b\le2t$ vertices.
At $x_S$, the sum of the reciprocal weights on $X_S$ is at most
$b^{10}\cdot4ab^{-98}=4ab^{-88}$. Each of the at most $2b$
other roots has weight at least $b^2$. At $z$ the same estimate
for $X(z)$ suffices. Thus
\[
 \sigma(x_S)\le\frac18\left(4ab^{-88}+\frac2b\right)\le\frac1b,
 \qquad
 \sigma(z)\le\frac{b^{10}}8\cdot4ab^{-88}\le ab^{-78}.
\]
The measures of the remaining $x_S$ sum to at most $|A|$,
and those of the vertices $z\in B\setminus(B_1\cup B_2)$ sum to
at most $2b|A|$. The roots in $B_2$ have total weight
$b^2|B_2|\le2|A|/b^7$. Thus by Lemma~\ref{lem:merge}\ref{merge:loss}, the
total measure of the vertices contracted or deleted is at most
\[
 (4+256\ln t)\left(\frac{f^*(B)}{b^{10}}+\frac{2|A|}{b^7}\right)
 +\frac{|A|}{b}+2ab^{-77}|A|+\frac{(1+2b)|A|}{t^{12}}
 \le f^*(B)+\frac{|A|}{2},
\]
where the last inequality holds since $(\ln t)^2<b\le t$.

If a vertex $z\in B\setminus(B_1\cup B_2)$ was contracted or
deleted, we also discard every remaining $x_S$ with $z\in B(S)$.
There are at most $\mu(z)$ such vertices. Thus the number of
vertices of $A$ lost in this application, including those just
discarded, is at most the same measure bound. Let $A_1$ be the
set of remaining vertices of $A$.

By Lemma~\ref{lem:merge}\ref{merge:clique}, the prescribed roots at any remaining
vertex have distinct images forming a clique, since the allowed
decrease was less than one. In particular, for $x_S\in A_1$,
the roots of $B(S)$ in $B_1\cup B_2$ have distinct images,
and those not in $B_1\cup B_2$ were neither contracted nor deleted.
Thus $B(S)$ still has $|B(S)|$ distinct images. Let $X'_S$
and $X'(z)$ be the images of $X_S$ and $X(z)$.

Suppose $x_S\in A_1$ and $z\in B(S)\setminus(B_1\cup B_2)$.
When we considered $z$, the vertex $x_S$ was still available,
so we contracted some $x_Q$ onto $z$. Thus $|X(z)|\ge t-b$.
Both ends of the edge $x_Sz$ have measure at most $b^{10}$,
and the roots in $X_S\cup X(z)$ have weight at least $b^{89}$.
By Lemma~\ref{lem:merge}\ref{merge:path}, $X'_S\cup X'(z)$ is a clique.
Since the clique has at most $t$ vertices and $|X'(z)|=|X(z)|$,
we have $|X'_S\setminus X'(z)|\le t-|X'(z)|\le b$.
Thus $z$ is adjacent to all but at most $b$ vertices of $X'_S$.

There are at most $2b$ vertices in $B(S)\setminus X_S$.
The images of the prescribed roots at $x_S$ form a clique.
Thus the number of nonadjacent pairs in the image of $B(S)$ is at most
\[
 2b^2+\binom{|B(S)\setminus X_S|}{2}<4b^2.
\]
We now use the images of all remaining vertices of $B$ as roots.
Each image receives the sum of the original weights $f^*(z)$
of the vertices it contains. Since the vertices of $B(S)$ have distinct images,
the sum of their reciprocal weights has not increased.
The total weight of all the images is at most $f^*(B)$.

By inequality~\eqref{eq:count-merge} with $m=4b^2$, we have
$|A_1|\le(8+128\ln(4b^2))f^*(B)$.
We used at most $|B|$ vertices of $A$ in the contractions of
edges $zx_Q$ and lost at most $f^*(B)+\frac{|A|}2$ more in the
application of Lemma~\ref{lem:merge}. Hence
\[
 |A|\le |B|+f^*(B)+\frac{|A|}2+|A_1|.
\]

\paragraph{Step~4. Counting the sets.}\label{step:count}
Since $2|B|\le f^*(B)$, for $b=\rho^{100}$ we have
\[
 |A|+|B|\le 3|B|+2f^*(B)+2|A_1|
 \le (20+256\ln(4b^2))f^*(B).
\]
For $b=t$ we obtained the same bound with $m=4t^2$.
Each $S\in\mathcal D$ satisfies $\sum_{z\in N(S)}Z_z>t-1$
with probability at least $1-e^{-1/2}$. At most $|B|$ such
sets meet $B$. By linearity of expectation and
inequality~\eqref{eq:total}, we have
\begin{align*}
 (1-e^{-1/2})|\mathcal D|
 &\le\E[|A|+|B|]\le(20+256\ln(4b^2))\E[f^*(B)]\\
 &\le(20+256\ln(4b^2))\frac{24r}{\sqrt\beta\ln(3b)}=o(r).
\end{align*}

Here $\ln(4b^2)\le2\ln(3b)$ and $\sqrt\beta$ tends to infinity.
Thus $|\mathcal D|\le r/32$ for each value of $b$. Including the
at most $r/\beta$ discarded sets and using $|S|\le2$, we conclude
that the number of vertices of weight $f_0$ that reached it
by~\ref{increase:stable} is at least
\[
 r-\frac r\beta-2\left(\frac r\beta+\frac{2r}{32}\right)
 \ge\frac{3r}{4}.\qedhere
\]
\end{proof}

\section{An ordered partition for the coloring}\label{sec:weight-proof}

To obtain the ordered partition into levels, we choose weights
satisfying both conditions in Subsection~\ref{sec:counts}.
The only change to the rules in Section~\ref{sec:weights-main}
is a restriction on the choice of the vertex in~\ref{increase:stable}.

Starting with weight one at every vertex, we use~\ref{increase:unstable}
whenever the weight function is not stable. When it is stable,
we apply~\ref{increase:stable} only to a main vertex $v$ for which
\begin{equation}\label{eq:increase-main}
 |D_v|+|A_v|+q(v)>t+\varepsilon\omega^4s(v).
\end{equation}
All quantities in inequality~\eqref{eq:increase-main} are evaluated
just before the increase. If there is no such vertex, we stop.

It suffices to show that no weight can exceed $n=|V(G)|$.
Indeed, each weight is a power of $\beta$ and at least one
weight increases at each application of either rule.
If some weight exceeds $n$, many vertices reach a common weight
by~\ref{increase:stable}. Among their neighbors at earlier levels
we shall find a clique after suitable contractions. We shall also
find a highly connected subgraph disjoint from this clique in
the same minor of $G$.
We can then use this subgraph to extend the clique
to a $K_{t+1}$-model.

\subsection{Neighborhoods before a weight increase}\label{sec:before-increase}

We consider any finite sequence of increases subject to the
restriction on~\ref{increase:stable} in this section. Let
$\widehat f$ be the resulting weight function. As in
Lemma~\ref{lem:increases}, choose $f_0>0$ to maximize
$f_0|\{x:\widehat f(x)\ge f_0\}|$ and let
$r=|\{x:\widehat f(x)\ge f_0\}|$. In this subsection and the
next two we consider the case $f_0>1$. Let $U$ consist of the
vertices $v$ with $\widehat f(v)=f_0$ that reached $f_0$
by~\ref{increase:stable}. By Lemma~\ref{lem:increases},
$|U|\ge\frac{3r}{4}$.

The vertices in $U$ reached weight $f_0$ in different applications
of~\ref{increase:stable}. For
$v\in U$, let $f^{(v)}$ be the weight function just before $v$
reached $f_0$. At that point $f^{(v)}$ was stable, $v$ was
main and $f^{(v)}(v)=\gamma$, where $\gamma=f_0/\beta$.
We use $s(v),D_v,B_v,B_v^0,A_v$ and $q(v)$ as determined by
$f^{(v)}$. When $x\in B_v$, its slack at this point is
$s_{f^{(v)}}(x)$. We keep the subscript here since $x$ may
belong to several of the sets $B_v$.

For each $v\in U$, let $k(v)$ be the least power of two at
least $\frac32 s(v)$. Since $v$ was main just before it reached
$f_0$, by Definition~\ref{def:main} we have
$|B_v^0|\ge\omega^4 d_0s(v)$. Here $\omega$ depends only on
$\varepsilon$, so $\omega^4\ge1/(\ln\ln t)^2$ for sufficiently
large $t$. Recalling that $q(v)=|B_v|/d_0$ and
$d_0=(1+20\varepsilon)\frac{\ln t}{\ln\ln t}$, we have
\begin{equation}\label{eq:kv}
 \rho<s(v)\le t,\quad \tfrac32s(v)\le k(v)<3s(v),\quad
 |B_v|\ge |B_v^0|\ge\frac{s(v)\ln t}{(\ln\ln t)^3},\quad
 q(v)\ge\frac{s(v)}{2(\ln\ln t)^2}.
\end{equation}
In the construction of the minor, if $|A_v|>2s(v)$, we keep any
$\lfloor2s(v)\rfloor$ vertices of $A_v$ and leave $B_v$ and
$q(v)$ unchanged. Inequality~\eqref{eq:increase-main} still
holds. Indeed, by inequality~\eqref{eq:initial},
$|D_v|+\lfloor2s(v)\rfloor\ge t+s(v)-1>t+\varepsilon\omega^4s(v)$.
Thus for every $v\in U$ we have
\begin{equation}\label{eq:failure}
 |D_v|+|A_v|+q(v)>t+\varepsilon\omega^4s(v),\qquad |A_v|\le2s(v).
\end{equation}

The sets $D_v$ depend on different weight functions, but we
need a single set of roots containing all of them.
Let $f$ be the last of the stable weight functions $f^{(v)}$
with $v\in U$. We have $f^{(v)}(x)\le f(x)\le\widehat f(x)$
for every vertex $x$. In particular, by the choice of $f_0$,
for all $v\in U$ and $c>0$,
\begin{equation}\label{eq:common-weight}
 \gamma\le f(v)\le\beta\gamma,\qquad
 |\{x:f(x)\ge c\}|\le\frac{\beta\gamma r}{c}.
\end{equation}
Every $u\in D_v$ has $f(u)\ge\beta^{4p}\gamma$, whereas for
$x\in B_v$ we know only that $f(x)\ge\beta^{-6a}\gamma$.
Let
\[
 W=\{x:f(x)\ge\beta^{2p}\gamma\},\qquad
 Z=\{x:\beta^{-6a}\gamma\le f(x)<\beta^{2p}\gamma\}.
\]
Thus $U\subseteq Z$, $D_v\subseteq W$ and $B_v\subseteq W\cup Z$.

We use $W$ as the root set in Lemma~\ref{lem:merge}, with
$f^*(u)=(f(u)/\gamma)^{3/4}\ge(\ln t)^{30}$ for $u\in W$.
By inequality~\eqref{eq:common-weight}, at most
$\beta r\beta^{-i}$ vertices have weight $\beta^i\gamma$ under $f$.
Hence
\begin{equation}\label{eq:root-total}
 f^*(W)\le\beta r\sum_{i\ge2p}\beta^{-i/4}
 \le\frac{2\beta r}{(\ln t)^{10}}.
\end{equation}

The vertices in
\[
 Z^+=\{z:\gamma\le f(z)<\beta^p\gamma\}
\]
will be used to find the highly connected subgraph. Note that
$U\subseteq Z^+\subseteq Z$. For the contractions we need bounds
on the sum of the reciprocals of the root weights, both at $v$
and at its neighbors in $B_v\cap Z$. To find the highly connected
subgraph we also need many edges from $v$ to $B_v^0\cap Z^+$
and an upper bound on the number of vertices of $U$ adjacent
to the other end of each such edge.

\begin{lemma}\label{lem:before}
For each $v\in U$, the following hold.
\begin{enumerate}
\renewcommand{\theenumi}{(\arabic{enumi})}
\renewcommand{\labelenumi}{\textup{\theenumi}}
\item\label{before:roots} For $y=v$ and $Q=D_v$, or for
$y\in B_v\cap Z$ and $Q=N_{f^{(v)}}^{7a}(y)$, we have
$Q\subseteq W$, $f^*(u)\ge(\ln t)^{60}$ for every $u\in Q$, and
\[
 \sum_{u\in Q}\frac1{f^*(u)}
 \le\frac{4a s_{f^{(v)}}(y)}{(\ln t)^{60}}.
\]
\item\label{before:earlier} At most $2s(v)$ neighbors $u$ of $v$
not in $D_v$ satisfy $f(u)\ge\beta^p\gamma$.
\item\label{before:degree} For every $x\in B_v\cap Z$,
\[
 |N(x)\cap U|\le
 \begin{cases}
  (\ln t)^{24}k(v)&\text{if }x\in B_v\cap Z^+,\\
  (\ln t)^{44}k(v)&\text{if }x\in B_v\cap(Z\setminus Z^+).
 \end{cases}
\]
\end{enumerate}
\end{lemma}

\begin{proof}
For $v\in U$, let $y$ and $Q$ be as in~\ref{before:roots}.
We use levels with respect to $f^{(v)}$ to partition $Q$, but
estimate the contributions of its vertices under $f$. Let
$s_0=s_{f^{(v)}}(y)$. For $i\ge0$, let $T_i$ consist of the
vertices of $Q$ at level $\ell_{f^{(v)}}(y)-7a-i$ with respect
to $f^{(v)}$. When $y=v$, we include the remaining vertices
of $D_v$ in $T_0$. The union of the $T_j$ with $j\ge i$ contains
$N_{f^{(v)}}^{7a+i}(y)$. By inequality~\eqref{eq:profile},
\[
 t-\left|\bigcup_{j\ge i}T_j\right|\le a^i s_0.
\]

For a neighbor $u$ at level $\ell_{f^{(v)}}(y)-7a-i$ under
$f^{(v)}$, we have
\[
 f(u)\ge f^{(v)}(u)=\beta^{7a+i}f^{(v)}(y)
 \ge\beta^{a+i}\gamma\ge\beta^{4p+i}\gamma,
\]
since $f^{(v)}(y)\ge\beta^{-6a}\gamma$. For the extra vertices
of $T_0$ when $y=v$, the bound $f(u)\ge\beta^{4p}\gamma$
holds by the definition of $D_v$.
In particular, $T_i\subseteq W$ and $f^*(u)\ge(\ln t)^{60}\beta^{3i/4}$
for every $u\in T_i$. As $y\in Z$, we have $f(y)<\beta^{2p}\gamma$,
so $f(u)\ge\beta^{p+i}f(y)$. We may therefore apply
Lemma~\ref{lem:layer} at the singleton $\{y\}$ with the stable
weight function $f$ and $b=t$. By the first inequality in that lemma,
\[
 \sum_{i\ge0}\sum_{u\in T_i}\frac1{f^*(u)}
 \le\frac1{(\ln t)^{60}}\sum_{i\ge0}\beta^{-i/2}|T_i|
 \le\frac{4a s_0}{(\ln t)^{60}}.
\]
This proves~\ref{before:roots}.
By Lemma~\ref{lem:layer} and inequality~\eqref{eq:stable},
the neighbors of $y$ not in $\bigcup_{i\ge0}T_i$ contribute at most
\[
 t-\left|\bigcup_{i\ge0}T_i\right|
 +\frac{4as_0}{(\ln t)^5}
 \le\left(1+\frac{4a}{(\ln t)^5}\right)s_0
\]
to the sum in inequality~\eqref{eq:stable} at $y$.

When $y=v$, we have $s_0=s(v)$. Each neighbor $u$ with
$f(u)\ge\beta^p\gamma$ contributes at least
$\psi_t(\beta^{p-1})>\frac34$, since $f(v)\le\beta\gamma$.
Thus
\[
 |\{u\in N(v)\setminus D_v:f(u)\ge\beta^p\gamma\}|\le2s(v).
\]
This proves~\ref{before:earlier}.

Suppose now that $y=x\in B_v\cap Z$. For every $u\in N(x)\cap U$,
we have
$f^{(v)}(u)\le f(u)<\beta^p\gamma\le\beta^{7a}f^{(v)}(x)$.
Hence $u\notin N_{f^{(v)}}^{7a}(x)$.
Under $f$, we have $\frac{f(u)}{f(x)}\ge\beta^{-2p}$, and this
ratio is at least $\beta^{-p}$ if $x\in Z^+$. By monotonicity
of $\psi_t$ and inequality~\eqref{eq:score-small}, the contribution
of $u$ at $x$ is at least $\frac1{\beta^{2p+2}\ln t}$, and at least
$\frac1{\beta^{p+2}\ln t}$ if $x\in Z^+$. The total contribution of
these neighbors is at most $2s_0$ by the estimate for the
neighbors not in $Q$. Thus
\[
 |N(x)\cap U|\le 2s_0\beta^{2p+2}\ln t,
 \qquad
 |N(x)\cap U|\le 2s_0\beta^{p+2}\ln t\quad\text{if }x\in Z^+.
\]
Since $s_0<\beta^3s(v)$, $\beta^p=(\ln t)^{20}$ and $\beta^5<\ln t$,
both bounds in~\ref{before:degree} follow from
inequality~\eqref{eq:kv}.
\end{proof}

\subsection{A bipartite subgraph and its neighborhoods}\label{sec:bip-neighborhoods}

We seek a minor in which the image of $D_v$ is a clique for
many vertices $v\in U$. In the same minor we need to retain enough edges
from $v$ to $B_v^0$ to find a highly connected subgraph.
We use only a small proportion of $B_v$ for this subgraph,
since we shall need the other vertices to join it to the clique.

To keep track of how many vertices of $B_v$ and $A_v$ we use,
for $v\in U$ and $Q\subseteq V(G)$ let
\[
 \mu^{(v)}(Q)=\frac{|B_v\cap Q|}{|B_v|}+\frac{|A_v\cap Q|}{k(v)}.
\]
We shall choose a bipartite subgraph $J$ of $G$ without isolated
vertices, with parts $S\subseteq U$ and $R\subseteq Z^+$, and a set
$T\subseteq Z\setminus(S\cup R)$. Each $v\in S$ will have
$Dk(v)$ neighbors in $J$, all in $B_v^0$, where
\[
 D=\left\lfloor\frac{\omega^8\ln t}{512(\ln\ln t)^3}\right\rfloor.
\]
Each edge of $J$ incident with $v\in S$ has weight
$\frac1{Dk(v)}$. Thus the total edge weight of $J$ is $|S|$.

For any such choice of $S,R,T$, we prescribe roots in $W$ as
follows. At $v\in S$ we prescribe $W_v=D_v\cup(A_v\cap W)$.
For $x\in R\cup T$ belonging to some $B_v$ with $v\in S$, we
choose one such $v$ minimizing $s_{f^{(v)}}(x)$ and let
\[
 s_{\min}(x)=s_{f^{(v)}}(x),\qquad W_x=N_{f^{(v)}}^{7a}(x).
\]
We use the same choice for both quantities, even if $x\in U$.
For every $u\in S$ with $x\in B_u$ we have
$s_{\min}(x)<\beta^3s(u)$, and if $x\in A_u$ then
$2s_{\min}(x)\le q(u)$. At the remaining vertices of $R\cup T$
we prescribe the empty set.

We contract disjoint connected sets covering $W$, each containing
a root, and delete some of the remaining vertices in $S\cup R\cup T$.
The images of $W,W_x,D_v$ are denoted by $W',W'_x,D'_v$, respectively.
Vertices not contracted or deleted retain their names.

\begin{lemma}\label{lem:bip-minor}
We can choose $J,S,R,T$ as above and perform the contractions
and deletions in $G[W\cup S\cup R\cup T]$ so that the resulting
minor $H$ has the following properties for some subgraph $J^*$
of $J$ in $H-W'$ and some set $T^*\subseteq T\cap V(H-W')$.
\begin{enumerate}
\renewcommand{\theenumi}{(\arabic{enumi})}
\renewcommand{\labelenumi}{\textup{\theenumi}}
\item\label{bip:sizes} We have $|S|\ge\frac{\omega^8 r}{128}$,
$|R|\le\beta r$ and $|T|\le\beta^{6a+1}r$. The edges of $J^*$
have total weight at least $\frac34|S|$.
\item\label{bip:edges} For every edge $vz$ of $J^*$ with $v\in S$
and $z\in R$,
\[
 k(v)\le d_J(z)\le(\ln t)^{24}k(v),\qquad
 \mu^{(v)}(Z\setminus T^*)\le2\omega^8.
\]
\item\label{bip:cliques} For each $x\in V(J^*)\cup T^*$, the set
$W'_x$ is a clique in $N_H(x)$. For $v\in S\cap V(J^*)$,
\[
 |W'_v|\ge |D_v|+|A_v\cap W|-\omega^8s(v),\qquad |D'_v|>t-k(v).
\]
For $x\in (R\cap V(J^*))\cup T^*$ belonging to some $B_v$ with
$v\in S$, we have $|W'_x|\ge t-(1+\omega^8)s_{\min}(x)$.
\item\label{bip:paths} If $y,v\in S$ have a common neighbor in $J^*$,
then $D'_y\cup W'_v$ is a clique, and so is $D'_y\cup W'_x$ for
each $x\in B_v\cap T^*$. Here $y=v$ is allowed.
\end{enumerate}
\end{lemma}

\begin{proof}
We first choose $J$ so that few vertices of $B_v$ and $A_v$
are used, for each $v\in S$. We then assign measures to the
vertices to control the losses in the contractions.

\paragraph{Step 1. Choosing the bipartite graph.}
Independently for each vertex of $Z^+$, we assign the label
$1$ or $2$, each with probability $\frac{\omega^8}{32}$, and
leave the vertex unlabeled otherwise. Let $Z_0$ be the set of
labeled vertices and let $T=Z\setminus Z_0$.
Let $S$ consist of the vertices $v\in U$ with label $1$ such that
$\mu^{(v)}(Z_0)\le\omega^8$ and at least $Dk(v)$ vertices of
$B_v^0$ have label $2$.

Suppose that $v\in U$ has label $1$. Since $v\notin B_v$, the
conditional expectation of $\mu^{(v)}(Z_0)$ is at most
$\frac{\omega^8}{16}\left(1+\frac{2s(v)}{k(v)}\right)
 <\frac{\omega^8}{4}$.
By Markov's inequality, the conditional probability that the first
condition fails is less than $\frac14$. Every $x\in B_v^0$ satisfies
$f(x)\ge f^{(v)}(x)=\gamma$. Since $B_v^0\cap D_v=\emptyset$,
by inequality~\eqref{eq:kv} and Lemma~\ref{lem:before}\ref{before:earlier},
\[
 |B_v^0\cap Z^+|\ge\frac{s(v)\ln t}{(\ln\ln t)^3}-2s(v)
 \ge\frac{k(v)\ln t}{4(\ln\ln t)^3}.
\]
Conditional on $v$ having label $1$, the number of vertices
of $B_v^0$ with label $2$ is binomial with mean
$\frac{\omega^8}{32}|B_v^0\cap Z^+|\ge4Dk(v)$.
Its variance is at most its mean. Thus, by Chebyshev's inequality,
the probability that fewer than $Dk(v)$ of them have label $2$
is at most $\frac{4Dk(v)}{(3Dk(v))^2}<\frac14$, since the mean
exceeds $Dk(v)$ by at least three quarters of the mean.
By the union bound, both conditions hold with conditional
probability at least $\frac12$. Hence
\[
 \E[|S|]\ge\sum_{v\in U}\frac{\omega^8}{32}\cdot\frac12
 =\frac{\omega^8|U|}{64}\ge\frac{\omega^8r}{128}.
\]
We choose a labeling for which $|S|\ge\frac{\omega^8r}{128}$.

For each $v\in S$, we choose $Dk(v)$ edges from $v$ to vertices
of $B_v^0$ with label $2$. Let $R$ be the set of their ends with label $2$.
These edges form the bipartite graph $J$ with parts $S$ and $R$.
For each edge $vz$ with $v\in S$ and $z\in R$, we have
$z\in B_v\cap Z^+$ and $N_J(z)\subseteq U$.
By inequality~\eqref{eq:common-weight} and
Lemma~\ref{lem:before}\ref{before:degree},
\begin{equation}\label{eq:parts}
 |S|\ge\frac{\omega^8 r}{128},\qquad |R|\le\beta r,\qquad
 |T|\le\beta^{6a+1}r,\qquad d_J(z)\le(\ln t)^{24}k(v).
\end{equation}

\paragraph{Step 2. Contracting sets of roots.}
We shall apply Lemma~\ref{lem:merge} to $G[W\cup S\cup R\cup T]$ with
root set $W$. To bound the weight of the edges of $J$ lost in
the contractions and deletions, we assign each vertex of $S\cup R$
measure equal to the total weight of its incident edges. On $T$
we use the sum of the measures $\mu^{(v)}$ for $v\in S$. Thus for
$Q\subseteq S\cup R\cup T$ we have
\[
 \mu(Q)=|S\cap Q|+\sum_{v\in S}
 \left(\frac{|N_J(v)\cap Q|}{Dk(v)}+\mu^{(v)}(Q\cap T)\right).
\]
Since $\mu^{(v)}(T)\le1+\frac{2s(v)}{k(v)}\le\frac73$, we have
$\mu(S\cup R\cup T)<5|S|$. For each $z\in R$, by
inequality~\eqref{eq:parts} each edge at $z$ has weight at most
$\frac{(\ln t)^{24}}{Dd_J(z)}$, so $\mu(z)\le\frac{(\ln t)^{24}}D$.
For $x\in T$, each $v\in S$ with $x\in B_v$ contributes at most
$\frac2{k(v)}$ to $\mu(x)$. If there is such a $v$, we choose
one with $k(v)$ minimum. By Lemma~\ref{lem:before}\ref{before:degree},
there are at most $(\ln t)^{44}k(v)$ such vertices. Thus
$\mu(x)\le2(\ln t)^{44}$.

We check the hypotheses of Lemma~\ref{lem:merge}. Each root
in $D_v$ or in a set $W_x$ with $x\in R\cup T$ has weight at
least $(\ln t)^{60}$ under $f^*$. Each root in $A_v\cap W$ has
weight at least $(\ln t)^{30}$ and $\mu(v)=1$. Thus each
prescribed root has weight at least the measure of the vertex at
which it is prescribed. Under the corresponding stable function
$f^{(v)}$, each neighbor in $D_v$ or $W_x$ contributes more
than $\frac12$ at $v$ or $x$, respectively. By
inequality~\eqref{eq:stable} and $|A_v|\le2t$, each prescribed
set has size at most $4t$, so we may take $m=t^4$.

For $v\in S$ we take $\xi(v)=\omega^8s(v)$. For $x\in R\cup T$
we take $\xi(x)=\omega^8s_{\min}(x)$ if $s_{\min}(x)$ is defined
and $\xi(x)=1$ otherwise. In the former case, by
Lemma~\ref{lem:before}\ref{before:roots},
\[
  \sigma(x)=\frac{\mu(x)}{16\omega^8s_{\min}(x)}\sum_{u\in W_x}\frac1{f^*(u)}
  \le\frac{8a}{16\omega^8(\ln t)^{16}}.
\]
In the latter case $W_x=\emptyset$ and $\sigma(x)=0$.
For $v\in S$, by Lemma~\ref{lem:before}\ref{before:roots} applied
to $D_v$ and the bound $|A_v|\le2s(v)$, we have
\[
 \sigma(v)\le\frac1{16\omega^8}
 \left(\frac{4a}{(\ln t)^{60}}+\frac2{(\ln t)^{30}}\right).
\]
Thus $\sigma(x)\le(\ln t)^{-5}$ for all $x\in S\cup R\cup T$.

Let $H$ be the minor obtained by applying Lemma~\ref{lem:merge},
and let $Z_1$ consist of the vertices in $S\cup R\cup T$ contracted
or deleted. Let $T^*=T\setminus Z_1$. By
Lemma~\ref{lem:merge}\ref{merge:loss},
\[
 \mu(Z_1)\le(4+256\ln t)f^*(W)
 +5\bigl((\ln t)^{-5}+t^{-12}\bigr)|S|=o(|S|),
\]
where the last equality follows from
inequalities~\eqref{eq:root-total} and~\eqref{eq:parts}.

By Lemma~\ref{lem:merge}\ref{merge:clique}, for each vertex $x$ of
$H-W'$ the set $W'_x$ is a clique in $N_H(x)$. The size of any
subset of $W_x$ decreases by at most $|W_x|-|W'_x|\le\xi(x)$
under the contractions. For $v\in S\setminus Z_1$, the sets $D_v$
and $A_v\cap W$ are disjoint. By inequalities~\eqref{eq:initial}
and~\eqref{eq:kv},
\[
 |W'_v|\ge|D_v|+|A_v\cap W|-\omega^8s(v),\qquad
 |D'_v|\ge t-(1+\omega^8)s(v)>t-k(v).
\]
For $x\in(R\cup T)\setminus Z_1$ belonging to some $B_v$ with
$v\in S$, by inequality~\eqref{eq:profile} with $i=0$ we have
\[
 |W'_x|\ge |W_x|-\omega^8s_{\min}(x)\ge t-(1+\omega^8)s_{\min}(x).
\]
Thus~\ref{bip:cliques} holds for all the vertices in question.

\paragraph{Step 3. Retaining the edges of the bipartite graph.}
We delete from $J$ all edges incident with $Z_1$ and all edges
at vertices $v\in S$ with $\mu^{(v)}(Z_1\cap T)>\omega^8$.
The edges incident with $Z_1$ have total weight at most $\mu(Z_1)$.
Also, at most $\omega^{-8}\mu(Z_1)$ vertices $v\in S$ satisfy
the second condition, since $\sum_{v\in S}\mu^{(v)}(Z_1\cap T)\le\mu(Z_1)$.
The edges at each of them have total weight one.
We also delete each edge $vz$ with $k(v)>d_J(z)$. At each
$z\in R$, every such edge has weight less than $\frac1{Dd_J(z)}$.
Thus the total weight deleted is at most
$(1+\omega^{-8})\mu(Z_1)+\frac{|R|}D=o(|S|)$.
Let $J^*$ consist of the remaining edges and their ends.
In particular, their total weight is at least $\frac34|S|$ for
sufficiently large $t$. For $v\in S\cap V(J^*)$,
\[
 \mu^{(v)}(Z\setminus T^*)=
 \mu^{(v)}(Z_0)+\mu^{(v)}(Z_1\cap T)\le2\omega^8.
\]
Together with inequality~\eqref{eq:parts}, this proves
\ref{bip:sizes} and~\ref{bip:edges}.

Finally, let $u$ be a common neighbor of $y,v\in S$ in $J^*$.
If $y\ne v$, the path $yuv$ was present before the contractions.
Each vertex on it has measure at most $(\ln t)^{24}$, whereas
each root in $D_y\cup W_v$ has weight at least $(\ln t)^{30}$.
By Lemma~\ref{lem:merge}\ref{merge:path}, $D'_y\cup W'_v$ is a
clique. For $y=v$ this follows from $D'_y\subseteq W'_y$.
For $x\in B_v\cap T^*$, we use the path $yuvx$ if $y\ne v$ and
$vx$ otherwise. Again all its vertices survived the contractions
and deletions, and $vx$ was an edge of $G$. The measures on this
path are at most $2(\ln t)^{44}$, and every root in $D_y\cup W_x$
has weight at least $(\ln t)^{60}$. By
Lemma~\ref{lem:merge}\ref{merge:path}, $D'_y\cup W'_x$ is a clique
as well.
\end{proof}

We shall choose several neighbors $v$ of a single vertex
$z\in R$ in $J^*$. We need a single small set containing nearly all of
$B_v\cap T^*$ for each of these vertices $v$. The union over
all neighbors of $z$ may be too large, so we allow ourselves to
discard some edges of $J^*$.

\begin{lemma}\label{lem:cover}
Let $H,J,J^*$ and $T^*$ be as in Lemma~\ref{lem:bip-minor}.
We can choose a subgraph $J_0$ of $J^*$ of total edge weight
at least $\frac12|S|$ and a set $U_z\subseteq T^*$ for each
$z\in R$ such that for every edge $vz$ of $J_0$ with $v\in S$ and $z\in R$,
\[
 |U_z|\le\beta^{18a}k(v),\qquad
 |(B_v\cap T^*)\setminus U_z|\le\omega^8|B_v|.
\]
\end{lemma}

\begin{proof}
For $R_0\subseteq R$, let $\mu(R_0)$ be the total weight of the
edges of $J^*$ with an end in $R_0$. By
Lemma~\ref{lem:bip-minor}\ref{bip:edges}, each edge of $J^*$ at
$z\in R$ has weight at most $\frac{(\ln t)^{24}}{Dd_J(z)}$.
Thus $\mu(z)=\mu(\{z\})\le\frac{(\ln t)^{24}}D$.

We consider the vertices $x$ of $T^*$ in any order. For each
$x$, we choose the set $R_x$ of vertices $z$ for which $U_z$
will contain $x$. We start with $R_x=\emptyset$ and
consider in turn the vertices $v\in S\cap V(J^*)$ with $x\in B_v$
that are not leaves of a star already kept. We select $v$ if
$|N_{J^*}(v)\setminus R_x|\ge\omega^{16} Dk(v)$.
When we select $v$, we add $N_{J^*}(v)$ to $R_x$. For each newly
added $z$, we associate $v$ with $(x,z)$ and assign this pair
weight $\frac1{Dk(v)}$. The total weight of the pairs
added at this step is between $\omega^{16}$ and one.

If the total weight of the pairs $(x,z)$ with $z\in R_x$ is at
least $(\ln t)^{60}$, we keep the star with center $x$ and all
the vertices selected for $x$ as leaves. Indeed, $x\in B_v$,
so the edge $xv$ is present in $H$ for every such $v$.
If the total weight is smaller, these vertices may be
selected again at later steps. In either case we retain $R_x$
and the weights of the pairs. Let $X$ and $S_0$ be the sets of
centers and leaves, respectively, of the stars kept. The stars
are disjoint and each has at least $(\ln t)^{60}$ leaves.
Thus $|X|\le\frac{|S|}{(\ln t)^{60}}$, and the total weight of
the pairs with $x\in X$ is between $\omega^{16}|S_0|$ and $|S|$.

We shall discard the edges at $S_0$. The next estimate allows
us to do so without losing much of the total edge weight.

\begin{claim}\label{cl:star-leaves}
The stars kept have $o(|S|)$ leaves in all.
\end{claim}

\begin{proof}
In $H$ we contract each of these stars to its center.
For $z\in R\cap V(J^*)$,
let $X_z=\{x\in X:z\in R_x\}$. Each $x\in X_z$ is now adjacent
to $z$, since the leaf $v$ associated with $(x,z)$ is adjacent
to $z$ in $J^*$. These leaves are distinct for distinct $x$,
so $|X_z|\le d_J(z)$.

If $|X_z|>3s_{\min}(z)$, then $z$ has more than $t$ neighbors in
$W'_z\cup X_z$. Indeed, by Lemma~\ref{lem:bip-minor}\ref{bip:cliques},
$z$ already has at least $t-(1+\omega^8)s_{\min}(z)$ neighbors
in $W'_z$. Let $R_0$ consist of the vertices $z\in R\cap V(J^*)$
with $|X_z|>3s_{\min}(z)$. We apply inequality~\eqref{eq:count-merge} to
the subgraph induced by $R_0$ and the roots
$X\cup\bigcup_{z\in R_0}W'_z$ in this minor.
Each vertex of $X$ has weight one. For each root in
$\bigcup_{z\in R_0}W'_z$, we add the weights $f^*(u)$ of all
vertices $u\in W$ contracted to it and divide by $(\ln t)^{40}$.
Each such root is the image of some $u\in W_z$ with
$f^*(u)\ge(\ln t)^{60}$, so its new weight is at least $(\ln t)^{20}$.

At each $z\in R_0$ we prescribe $W'_z\cup X_z$. Since $W'_z$
is a clique in $N_{H}(z)$, we have $|W'_z|<t$. Also
$|X_z|\le d_J(z)\le3t(\ln t)^{24}$ by
Lemma~\ref{lem:bip-minor}\ref{bip:edges} and inequality~\eqref{eq:kv}.
Hence there are fewer than $t^4$ nonadjacent pairs in the
prescribed set. For each member of $W'_z$ we can choose a
different preimage in $W_z$. By Lemmas~\ref{lem:before}\ref{before:roots}
and~\ref{lem:bip-minor}\ref{bip:cliques}, the sum of the
reciprocals of the new weights at $z$ is at most
\[
 |X_z|+\frac{4as_{\min}(z)}{(\ln t)^{20}}
 <2\bigl(|X_z|-(1+\omega^8)s_{\min}(z)+1\bigr)
 \le2\bigl(|W'_z\cup X_z|-t+1\bigr).
\]
Thus by inequality~\eqref{eq:count-merge} with $m=t^4$,
\[
 |R_0|\le(8+512\ln t)\left(\frac{f^*(W)}{(\ln t)^{40}}+|X|\right).
\]
Since $\mu(z)\le\frac{(\ln t)^{24}}D$ for $z\in R$ and
$|X|\le\frac{|S|}{(\ln t)^{60}}$, by
inequality~\eqref{eq:root-total} and Lemma~\ref{lem:bip-minor}\ref{bip:sizes}
we have
\[
 \mu(R_0)\le\frac{(\ln t)^{24}}D(8+512\ln t)
 \left(\frac{2\beta r}{(\ln t)^{50}}+\frac{|S|}{(\ln t)^{60}}\right)
 =o(|S|).
\]

For each $z\in R_0$, the pairs $(x,z)$ with $x\in X_z$ have
total weight at most $\mu(z)$, since they correspond to distinct
edges at $z$. At each $z\in (R\cap V(J^*))\setminus R_0$ there are at
most $3s_{\min}(z)$ such pairs. The vertex $v$ associated with each pair
satisfies $s_{\min}(z)<\beta^3s(v)<\beta^3k(v)$, so the total weight
at $z$ is at most $\frac{3\beta^3}D$. Hence
\[
 \omega^{16}|S_0|\le\mu(R_0)+\frac{3\beta^3|R|}D=o(|S|).
\]
Since $\omega^{16}$ is fixed, $|S_0|=o(|S|)$.
\end{proof}

We return to the original minor $H$. For each $z\in R$,
let $U_z=\{x\in T^*:z\in R_x\}$. Each pair $(x,z)$ has weight
$\frac1{Dk(v)}\ge\frac1{Dd_J(z)}$ by Lemma~\ref{lem:bip-minor}\ref{bip:edges}.
For $x\notin X$, the pairs at $x$ have total weight less than
$(\ln t)^{60}$. Thus
\[
 \sum_{z\in R}\frac{|U_z|}{d_J(z)}
 \le D\bigl(|S|+(\ln t)^{60}|T|\bigr).
\]
We now discard edges, always using $J^*$ to denote the graph
before these deletions. First we discard all edges at vertices
$z$ for which
$|U_z|>\beta^{12a}d_J(z)$. Since $\mu(z)\le\frac{(\ln t)^{24}}D$,
the total weight of these edges is at most
\[
 \frac{(\ln t)^{24}}{D\beta^{12a}}\sum_{z\in R}\frac{|U_z|}{d_J(z)}
 \le\frac{(\ln t)^{24}}{\beta^{12a}}
 \bigl(|S|+(\ln t)^{60}|T|\bigr)=o(|S|).
\]
Here $|T|/|S|\le128\beta^{6a+1}/\omega^8$ by
Lemma~\ref{lem:bip-minor}\ref{bip:sizes}, and
$(\ln t)^{84}/\beta^{6a-1}$ tends to zero since
$\beta^p=(\ln t)^{20}$ and $a=p^5$.
For every remaining edge $vz$, by Lemma~\ref{lem:bip-minor}\ref{bip:edges},
\[
 |U_z|\le\beta^{12a}d_J(z)\le\beta^{18a}k(v).
\]

By Claim~\ref{cl:star-leaves}, we may also discard the edges at
$S_0$, of total weight at most $|S_0|=o(|S|)$.
For each $v\in(S\setminus S_0)\cap V(J^*)$ and $x\in B_v\cap T^*$,
we considered $v$ when forming $R_x$. If we selected $v$, then
$N_{J^*}(v)\subseteq R_x$. Otherwise fewer than $\omega^{16} Dk(v)$
neighbors of $v$ in $J^*$ are not in $R_x$. Counting pairs
$(x,z)$ with $x\in B_v\cap T^*$ and $z\in N_{J^*}(v)\setminus R_x$,
we have
\[
 \sum_{z\in N_{J^*}(v)}|(B_v\cap T^*)\setminus U_z|
 \le\omega^{16} Dk(v)|B_v|.
\]
Finally we discard the remaining edges $vz$ with
$|(B_v\cap T^*)\setminus U_z|>\omega^8|B_v|$. At each $v$ they
have total weight at most $\frac{\omega^{16}}{\omega^8}=\omega^8$.
By Lemma~\ref{lem:bip-minor}\ref{bip:sizes}, $J^*$ had total
edge weight at least $\frac34|S|$. The first two deletions in
this proof removed edges of total weight at most $\frac18|S|$
for sufficiently large $t$. Since $\omega^8<\frac18$, the
remaining edges have total weight at least $\frac12|S|$.
These edges and their ends form the required subgraph $J_0$.
\end{proof}

\subsection{A clique and a highly connected subgraph}\label{sec:stars}

To find a highly connected subgraph, we group the remaining
edges $vz$ according to $k(v)$. We use the following theorem
of Mader~\cite{M1972}.

\begin{theorem}[{\cite{M1972}}]\label{thm:mader}
For every positive integer $j$, every graph of average degree at
least $4j$ contains a $j$-connected subgraph.
\end{theorem}

\begin{lemma}\label{lem:one-scale}
Let $J$ be a bipartite graph with parts $S$ and $R$ in which
each $v\in S$ is assigned a positive integer $k(v)$. Suppose that, for some
positive integer $j$, the neighbors of each vertex in $R$ receive at
most $j$ distinct integers. If $d\ge1$ and
\[
 \sum_{v\in S}\frac{d_J(v)}{k(v)}>4d\bigl(|S|+j|R|\bigr),
\]
then for some positive integer $k$, $J$ has a $\lceil kd\rceil$-connected
subgraph all of whose vertices in $S$ are assigned $k$.
\end{lemma}

\begin{proof}
For each value $k$, let $J_k$ consist of the edges incident
with vertices $v\in S$ for which $k(v)=k$, together with their
ends. Each vertex of $S$ belongs to at most one $J_k$, and each
vertex of $R$ belongs to at most $j$ of them. Thus
\[
 \sum_k\frac{|E(J_k)|}{k}
 =\sum_{v\in S}\frac{d_J(v)}{k(v)}
 >4d\bigl(|S|+j|R|\bigr)\ge4d\sum_k|V(J_k)|.
\]
For some $k$ the average degree of $J_k$ is greater than
$8kd\ge4\lceil kd\rceil$, since $kd\ge1$. By
Theorem~\ref{thm:mader}, $J_k$ has a $\lceil kd\rceil$-connected
subgraph.
\end{proof}

We now find a clique $A_0$ and a disjoint highly connected
subgraph in a minor of $G$. To extend $A_0$, we need vertices
adjacent to all of $A_0$. If we find too few, we shall also use
vertices adjacent to almost all of $A_0$. Let
$N_0=\lceil\frac{\ln t}{\beta^8}\rceil$.

\begin{lemma}\label{lem:configuration}
Let $\widehat f$ be the weight function after a finite sequence of
increases by~\textup{\ref{increase:unstable}} and~\textup{\ref{increase:stable}},
starting with weight one at every vertex. Suppose that each vertex
$v$ chosen in~\textup{\ref{increase:stable}} is a main vertex with
$|D_v|+|A_v|+q(v)>t+\varepsilon\omega^4s(v)$ just before the increase.
If $f_0$ chosen as in Lemma~\ref{lem:increases} satisfies $f_0>1$, then
for some integers $\rho<k<3t$ and $0\le m\le b\le3k$ with $b\ge1$,
a minor $H$ of $G$ contains pairwise disjoint sets $A_0,C,U^*$
and a set $Y\subseteq C$ satisfying the following conditions.
\begin{enumerate}
\renewcommand{\theenumi}{(\arabic{enumi})}
\renewcommand{\labelenumi}{\textup{\theenumi}}
\item\label{config:clique} $A_0$ is a clique of order $t+1-b$,
$|Y|=16kN_0$, and each vertex of $A_0$ has more than $8kN_0$
neighbors in $Y$.
\item\label{config:connected} $H[C]$ is
$\lceil k\ln t/\beta^3\rceil$-connected.
\item\label{config:leaves} We can choose $b-m$ vertices of $Y$
adjacent to every vertex of $A_0$. If $m>0$, then
$|U^*|\le k\beta^{18a}$, each vertex of $U^*$ is nonadjacent
to at most $k\beta^3$ vertices of $A_0$, and every remaining
vertex $y$ of $Y$ satisfies
\[
 |N_H(y)\cap U^*|\ge
 \max\left\{k\sqrt{\ln t},(1+4\varepsilon)m\frac{\ln t}{\ln\ln t}\right\}.
\]
\end{enumerate}
\end{lemma}

\begin{proof}
Suppose that $f_0>1$. We use the sets defined in
Subsection~\ref{sec:before-increase} for this sequence.
By Lemma~\ref{lem:bip-minor} we can choose the minor $H$, the
graphs $J,J^*$ and the set $T^*$ simultaneously. We then choose
$J_0$ and the sets $U_z$ as in Lemma~\ref{lem:cover}.

\paragraph{Step 1. Finding the highly connected subgraph.}
For every edge $vz$ of $J_0$ with $v\in S$ and $z\in R$, by
Lemma~\ref{lem:bip-minor}\ref{bip:edges},
\[
 \frac{d_J(z)}{(\ln t)^{24}}\le k(v)\le d_J(z).
\]
Here both bounds involve the degree of $z$ in the original
graph $J$. Since $k(v)$ is a power of two, at most
$1+\lfloor24\log_2\ln t\rfloor$ distinct values of $k(v)$ occur
among the neighbors of $z$ in $J_0$. Each edge of $J_0$ incident
with $v\in S$ has weight $\frac1{Dk(v)}$. Thus by
Lemma~\ref{lem:cover},
\[
 \sum_{v\in S\cap V(J_0)}\frac{d_{J_0}(v)}{k(v)}
 \ge\frac{D|S|}2
 >\frac{4\ln t}{\beta^3}\bigl(|S|+(1+24\log_2\ln t)|R|\bigr).
\]
For the strict inequality, by Lemma~\ref{lem:bip-minor}\ref{bip:sizes}
we have $|R|/|S|\le128\beta/\omega^8$. Also,
$D\ge\frac{\omega^8\ln t}{1024(\ln\ln t)^3}$. Thus it suffices that
\[
 \frac{\omega^8\beta^2}{8192(\ln\ln t)^3}>
 \frac1\beta+\frac{128}{\omega^8}(1+24\log_2\ln t),
\]
which holds since $\frac{\beta^2}{(\ln\ln t)^4}$ tends to infinity.

We apply Lemma~\ref{lem:one-scale} to $J_0$ with parts
$S\cap V(J_0)$ and $R\cap V(J_0)$, taking
$d=\frac{\ln t}{\beta^3}\ge1$ and $j=1+\lfloor24\log_2\ln t\rfloor$.
Thus for some $k$ we can choose a $\lceil k\ln t/\beta^3\rceil$-connected
subgraph of $J_0$ with vertex set $C$ such that $k(v)=k$ for
every $v\in S\cap C$. By inequality~\eqref{eq:kv},
\begin{equation}\label{eq:one-scale}
 (\ln t)^4<\rho<k<3t.
\end{equation}
Since $J_0$ is a subgraph of $H-W'$, the graph $H[C]$ has at
least the same connectivity.

We choose $u\in R\cap C$. Its degree in the selected subgraph
is at least $\lceil k\ln t/\beta^3\rceil$. Since
$16N_0\le\frac{32\ln t}{\beta^8}<\frac{\ln t}{\beta^3}$, we can
choose a set $Y$ of $16kN_0$ neighbors of $u$ in the selected
subgraph. All vertices $v\in Y$ have $k(v)=k$ and share the
same set $U_u$ in Lemma~\ref{lem:cover}. Let
$U^*=U_u\cap\bigcup_{v\in Y}B_v$. Then $U^*\subseteq T^*$,
$C\cap T^*=\emptyset$ and $|U^*|\le k\beta^{18a}$.

For each $v\in Y$, at most $2s(v)$ vertices of $B_v$ belong to
$W$ by Lemma~\ref{lem:before}\ref{before:earlier}. By
Lemma~\ref{lem:bip-minor}\ref{bip:edges}, $Z\setminus T^*$
contains at most $2\omega^8|B_v|$ vertices of $B_v$ and at most
$2\omega^8k$ vertices of $A_v$. By Lemma~\ref{lem:cover}, at
most $\omega^8|B_v|$ vertices of $B_v\cap T^*$ do not belong
to $U_u$. Since $A_v\subseteq B_v\subseteq W\cup Z$, by
inequality~\eqref{eq:kv}, we have
\begin{equation}\label{eq:available}
 |B_v\setminus U^*|\le3\omega^8|B_v|+2s(v)\le\varepsilon|B_v|,\qquad
 |A_v\cap T^*|\ge|A_v|-|A_v\cap W|-2\omega^8k.
\end{equation}

\paragraph{Step 2. Finding the clique.}
Let $y\in Y$. Since $u$ is a common neighbor of $y$ and each
$v\in Y$ in $J^*$, by Lemma~\ref{lem:bip-minor}\ref{bip:paths}
the set $D'_y\cup W'_v$ is a clique for every $v\in Y$.
For each $x\in B_v\cap T^*$, the set $D'_y\cup W'_x$ is also
a clique.

Let $A_0$ consist of the vertices of $D'_y$ that belong to $D'_v$
for more than half of the vertices $v\in Y$. Each vertex of $A_0$
has more than $8kN_0$ neighbors in $Y$. Each vertex of
$D'_y\setminus A_0$ is missing from at least $\frac{|Y|}2$ of the
sets $D'_v$. Since $D'_y\cup D'_v$ is a clique of order at most
$t$, by Lemma~\ref{lem:bip-minor}\ref{bip:cliques} we have
\[
 |D'_y\setminus A_0|\frac{|Y|}2
 \le\sum_{v\in Y}|D'_y\setminus D'_v|
 \le\sum_{v\in Y}(t-|D'_v|)<k|Y|.
\]
Hence $|D'_y\setminus A_0|<2k$. As $|D'_y|>t-k$, we have
$t-3k<|A_0|\le t$. Thus $b=t+1-|A_0|$ satisfies $1\le b\le3k$.

\paragraph{Step 3. Joining vertices of \texorpdfstring{$Y$}{Y} to the clique.}
We next choose up to $b$ disjoint paths from $Y$ to vertices
adjacent to all of $A_0$. The more paths we find, the
fewer neighbors in $U^*$ we need at the remaining vertices
of $Y$.

For every $v\in Y$, all vertices of $W'_v\setminus A_0$ are
adjacent to every vertex of $A_0$, since $A_0\cup W'_v$ is a
clique. The same holds for $W'_x\setminus A_0$ whenever $x\in A_v\cap T^*$.
Thus a path from $v$ to one of these vertices will suffice to
make one new branch set adjacent to all of $A_0$.

We choose as many disjoint edges $vz$ with $v\in Y$ and
$z\in W'_v\setminus A_0$ as possible, stopping at $b$ edges.
If there are fewer than $b$, we continue on the unused vertices
with disjoint paths $vxz$, where $v\in Y$, $x\in A_v\cap T^*$
and $z\in W'_x\setminus A_0$. We stop when we have $b$ paths
in all, counting the edges as paths of length one, or when no
further path can be chosen.

Suppose we have chosen $b-m$ paths. The order in which we
choose the paths is important. At an unused vertex $v\in Y$,
the ends in $W'_v\setminus A_0$ of the paths of length one
and the internal vertices in $A_v\cap T^*$ of the paths of
length two count different paths.

\begin{claim}\label{cl:unused-centers}
If $m>0$, then $q(v)>m-1$ for every unused vertex $v\in Y$.
\end{claim}

\begin{proof}
Let $v$ be such a vertex. When we finished choosing paths of
length one, every vertex of $W'_v\setminus A_0$ was already
used. Indeed, any unused vertex in this set could have been
paired with $v$.

Suppose first that every vertex of $A_v\cap T^*$ has also
been used. Since $T^*$ is disjoint from $C\cup W'$, each of
these vertices lies on a different path of length two. Thus
by Lemma~\ref{lem:bip-minor}\ref{bip:cliques} and
inequality~\eqref{eq:available},
\[
 \begin{aligned}
 b-m&\ge |W'_v\setminus A_0|+|A_v\cap T^*|\\
 &\ge |D_v|+|A_v\cap W|-\omega^8s(v)-|A_0|
      +|A_v|-|A_v\cap W|-2\omega^8k\\
 &=|D_v|+|A_v|-|A_0|-\omega^8(s(v)+2k).
 \end{aligned}
\]
Since $k<3s(v)$, we have
$\omega^8(s(v)+2k)<7\omega^8s(v)<\varepsilon\omega^4s(v)$.
Thus by inequality~\eqref{eq:failure},
$b-m>t-|A_0|-q(v)=b-1-q(v)$.

Now suppose that some $x\in A_v\cap T^*$ is unused. Each
$z\in W'_x\setminus A_0$ must be an end of a chosen path, as
otherwise we could add $vxz$. Since $2s_{\min}(x)\le q(v)$, by
Lemma~\ref{lem:bip-minor}\ref{bip:cliques} we have
\[
 b-m\ge|W'_x|-|A_0|\ge b-1-(1+\omega^8)s_{\min}(x)>b-1-q(v).
\]
In either case $q(v)>m-1$.
\end{proof}

Each path meets $C$ only in its initial vertex in $Y$ and
avoids $A_0$. Contracting each path onto its initial vertex
therefore preserves all edges of $H[C]$ and all edges between
$A_0$ and $Y$. The $b-m$ initial vertices become adjacent to
every vertex of $A_0$. If $m=0$, we may take the set $U^*$
in the statement to be empty and the proof is complete.

Suppose that $m>0$. Before contracting the paths, we check
which vertices can be used in $U^*$. For $v\in Y$ and
$x\in B_v\cap T^*$, the set
$A_0\cup W'_x$ is a clique of order at most $t$ and
$W'_x\subseteq N_{H}(x)$. Since $s_{\min}(x)<\beta^3s(v)$ and
$(1+\omega^8)s(v)\le k$, by Lemma~\ref{lem:bip-minor}\ref{bip:cliques},
\begin{equation}\label{eq:missing}
 |A_0\setminus N_{H}(x)|\le t-|W'_x|\le(1+\omega^8)s_{\min}(x)\le k\beta^3.
\end{equation}
In particular, this holds for every $x\in U^*$.

Each path uses at most one vertex of $U^*$ and there are at most
$3k$ paths. We show that for every $v\in Y$,
\begin{equation}\label{eq:room}
 |N_{H}(v)\cap U^*|-3k\ge
 \max\left\{k\sqrt{\ln t},(1+4\varepsilon)(q(v)+1)\frac{\ln t}{\ln\ln t}\right\}.
\end{equation}
Indeed, by inequalities~\eqref{eq:available} and~\eqref{eq:kv},
$v$ has at least $(1-\varepsilon)|B_v|$ neighbors in $U^*$ and
$|B_v|\ge\frac{k\ln t}{3(\ln\ln t)^3}$. This proves the first
bound. For the second, since $|B_v|=d_0q(v)$ and
$(1-\varepsilon)(1+20\varepsilon)>1+17\varepsilon$, it suffices
to show that $13\varepsilon q(v)\ge1+4\varepsilon+
\frac{3k\ln\ln t}{\ln t}$. By inequalities~\eqref{eq:kv}
and~\eqref{eq:one-scale},
\[
 13\varepsilon q(v)\ge\frac{13\varepsilon k}{6(\ln\ln t)^2}
 \ge 1+4\varepsilon+\frac{3k\ln\ln t}{\ln t}.
\]

By Claim~\ref{cl:unused-centers}, $m<q(y)+1$ for each unused
$y\in Y$. We remove from $U^*$ the vertices
on the chosen paths, losing at most $3k$ vertices, and contract
each path onto its initial vertex. In
the resulting minor, the new set $U^*$ satisfies~\ref{config:leaves}
by inequalities~\eqref{eq:missing} and~\eqref{eq:room}.
\end{proof}

\subsection{Extending the clique}\label{sec:end}

We first show how to prescribe the vertices of $Y$ in a
complete bipartite minor. We then use the branch sets on
the other side to join several vertices of $Y$ into a single
branch set.

The \emph{density} of a nonempty graph $J$ is
$\frac{|E(J)|}{|V(J)|}$. Kapadia, Norin and Qian~\cite{KNQ2021} proved the
following bound for complete bipartite minors.

\begin{theorem}[{\cite{KNQ2021}}]\label{thm:knq}
There is an absolute constant $C_{\ref{thm:knq}}$ such that for all
integers $2\le i\le j$, every graph of density at least
$C_{\ref{thm:knq}}(j+\sqrt{ij\ln i})$ has a $K_{i,j}$ minor.
\end{theorem}

To prescribe a vertex in each branch set, we use the following
special case of a theorem of Wollan~\cite{W2008}.

\begin{theorem}[{\cite{W2008}}]\label{thm:wollan}
Let $2\le i\le j$ be integers. Suppose that every graph of density
at least $c$ has a $K_{i,j}$ minor. If $J$ is $(i+j)$-connected
and has density at least $9c+26833(i+j)$, then for every injection
$\phi\colon V(K_{i,j})\to V(J)$ there is a $K_{i,j}$-model in $J$
in which the branch set corresponding to each vertex $x$ contains
$\phi(x)$.
\end{theorem}

\begin{lemma}\label{lem:rooted}
There is an absolute constant $C_{\ref{lem:rooted}}$ such that
for all integers $2\le i\le j$, every $(i+j)$-connected graph
of density at least $C_{\ref{lem:rooted}}(j+\sqrt{ij\ln i})$
contains a $K_{i,j}$-model with any $i+j$ distinct vertices
prescribed in the respective branch sets.
\end{lemma}

\begin{proof}
By Theorem~\ref{thm:knq}, we can take
$c=C_{\ref{thm:knq}}(j+\sqrt{ij\ln i})$ in Theorem~\ref{thm:wollan}.
Since $i+j\le2j$, it suffices to take
$C_{\ref{lem:rooted}}=9C_{\ref{thm:knq}}+53666$.
\end{proof}

To extend the clique we use only the three properties of $H$
in Lemma~\ref{lem:configuration}. We no longer need any
information about the weights.

\begin{lemma}\label{lem:extend}
Let $k,b,m$ be integers with $\rho<k<3t$, $1\le b\le3k$ and
$0\le m\le b$. Suppose that a graph $H$ contains pairwise
disjoint sets $A_0,C,U^*$ and a set $Y\subseteq C$ satisfying
\textup{\ref{config:clique}--\ref{config:leaves}} of
Lemma~\ref{lem:configuration}. Then $H$ has a $K_{t+1}$ minor.
\end{lemma}

\begin{proof}
We apply Lemma~\ref{lem:rooted} to $H[C]$ with $i=3k$ and
$j=|Y|=16kN_0$. By~\ref{config:connected}, the connectivity of $H[C]$ is at least
$\frac{k\ln t}{\beta^3}>3k+16kN_0$, so its minimum degree
is at least $\frac{k\ln t}{\beta^3}$ and its density is at least
$\frac{k\ln t}{2\beta^3}$. Since
$k<3t$, we have $\ln(3k)\le2\ln t$. Using
$N_0\le\frac{2\ln t}{\beta^8}$, we obtain
\[
 16kN_0+\sqrt{48k^2N_0\ln(3k)}
 \le\frac{32k\ln t}{\beta^8}+\frac{14k\ln t}{\beta^4}
 \le\frac{k\ln t}{2C_{\ref{lem:rooted}}\beta^3}.
\]
Thus we may choose a $K_{3k,16kN_0}$-model in $H[C]$ with
the vertices of $Y$ prescribed on the larger side and any $3k$
distinct vertices of $C\setminus Y$ on the smaller side.

We choose $b$ distinct branch sets on the smaller side, one for each of
the $b$ new branch sets. Each of the $b-m$ vertices of $Y$
in~\ref{config:leaves} lies in a different branch set on the
larger side. Pair each of these branch sets with a different
one of the $b$ chosen branch sets on the smaller side. If
$m=0$, the unions of these $b$ pairs, together with the
singletons in $A_0$, already
form the required model.

Suppose that $m>0$. For each of the other $m$ branch sets
we choose $N_0$ stars with centers in $Y$ and leaves in $U^*$.
We arrange the stars in $m$ rows, one row for each branch set.
It suffices that all but $kN_0$ vertices of $A_0$ have a
neighbor among the leaves of \emph{every} row. We can then
enlarge the branch sets of these exceptional vertices using
unused vertices of $Y$.

Since $2mN_0+b\le6kN_0+3k<|Y|$, we can choose disjoint sets
$Y_1,\ldots,Y_{N_0}$ of $2m$ vertices each from the remaining
vertices of $Y$. For each $y$ in their union let
$X_y=N_H(y)\cap U^*$. By~\ref{config:leaves},
\[
 |X_y|\ge\max\left\{k\sqrt{\ln t},(1+4\varepsilon)m\frac{\ln t}{\ln\ln t}\right\}.
\]

In each row the $j$th star has its center in $Y_j$ and
\[
 d=\left\lceil\frac{(1+\varepsilon)\ln t}{N_0\ln\ln t}\right\rceil
\]
leaves in $U^*$. We require all $mN_0$ stars to be disjoint.
Since $N_0\le\frac{2\ln t}{\beta^8}\le\varepsilon\frac{\ln t}{\ln\ln t}$
and $(1-\varepsilon)(1+4\varepsilon)>1+2\varepsilon$, the total
number of leaves satisfies
\begin{equation}\label{eq:leaves}
 mN_0 d\le(1+2\varepsilon)m\frac{\ln t}{\ln\ln t}
 \le(1-\varepsilon)|X_y|
\end{equation}
for every $y\in\bigcup_{j=1}^{N_0}Y_j$.

At most $kN_0$ vertices of $A_0$ may have no neighbor among
the leaves of one or more rows. Estimating the number of exceptions
separately for each row would introduce a factor of $m$.
Instead, we partition the rows into at most $2^{N_0}$ parts,
each of size at most $\lceil\frac{m}{2^{N_0}}\rceil$. Within a
part we use the same set of possible leaves in each column and
allow the same vertices of $A_0$ to be exceptional in every row.

At the start of a part we choose a vertex
$v_j\in Y_j$ for each $j$. All leaves in column $j$ of this
part will come from $X_{v_j}$. To obtain disjoint stars, we
choose the leaves of a star first and then choose its center
among their unused common neighbors in $Y_j$. Thus $v_j$
determines the set of possible leaves even in rows in which
$v_j$ is no longer available as a center.

Suppose that the stars in the preceding parts have been chosen.
An ordered $d$-tuple in $(U^*)^d$ is \emph{rare}
in $Y_j$ if it belongs to $X_y^d$ for fewer than
$\frac{m}{2^{N_0}}$ unused vertices $y\in Y_j$ at the start of
this part. For this count we allow repeated entries and entries
used in earlier parts. Counting each rare tuple once for each
unused $y\in Y_j$ for which it belongs to $X_y^d$, we count at most
\[
 \frac{m}{2^{N_0}}|U^*|^d
 \le mk^d\,2^{-N_0}\beta^{18ad}\le\frac{mk^d}2
\]
occurrences. Indeed, $|U^*|\le k\beta^{18a}$ and
$N_0\ge\frac{\ln t}{\beta^8}$. Since $\beta^{16}=(\ln t)^{320/p}$
and $320/p<1$, for sufficiently large $t$ we have
\[
 18ad\ln\beta\le360p^4\bigl(\ln\ln t+(1+\varepsilon)\beta^8\bigr)
 \le(N_0-1)\ln2.
\]
Each earlier row used just one of the $2m$ vertices of $Y_j$.
Of the at least $m$ unused vertices $y\in Y_j$, at most $\frac m2$
can have more than $k^d$ rare tuples in $X_y^d$. We choose
$v_j$ uniformly at random from the remaining candidates,
independently for different $j$.

For each $x\in A_0$ and $y\in\bigcup_{j=1}^{N_0} Y_j$, let
$\alpha(x,y)=\frac{|X_y\setminus N_{H}(x)|}{|X_y|}$.
We call $x$ \emph{exceptional} for this part if
\[
 \left(\frac2\varepsilon\right)^{N_0}
 \prod_{j=1}^{N_0}\alpha(x,v_j)\ge t^{-1/d}.
\]
The exceptional vertices are now fixed for the entire part.

\begin{claim}\label{cl:one-part}
For any such choice of $v_1,\ldots,v_{N_0}$, the disjoint stars
in this part can be chosen so that each vertex of $A_0$ that
is not exceptional for this part has a neighbor among the
leaves of every row in the part.
\end{claim}

\begin{proof}
Suppose we have already chosen the stars in some initial
rows of this part. We choose the stars in the next row as
follows. For $j=1,\ldots,N_0$
in turn, we choose uniformly at random a tuple in $X_{v_j}^d$
that is not rare in $Y_j$ and has distinct unused entries. For
each entry we exclude fewer than $mN_0 d$ leaves, including
earlier entries of the same tuple. Thus by inequality~\eqref{eq:leaves}
we have at least $\varepsilon|X_{v_j}|$ choices for each entry.
After excluding rare tuples, the number of choices is at least
\[
 (\varepsilon |X_{v_j}|)^d-k^d
 \ge\left(\frac{\varepsilon |X_{v_j}|}2\right)^d,
\]
since $|X_{v_j}|\ge k\sqrt{\ln t}$. At the start of the part,
the entries of the chosen tuple had at least
$\lceil\frac{m}{2^{N_0}}\rceil$ unused common neighbors in $Y_j$.
Each earlier row of this part used only one vertex of $Y_j$, and
there are fewer than $\lceil\frac{m}{2^{N_0}}\rceil$ earlier
rows. We choose any remaining common neighbor as the center.

For $x\in A_0$, at most $|X_{v_j}\setminus N_{H}(x)|^d$ tuples
have no entry adjacent to $x$. Given all previous choices, the
probability that $x$ has no neighbor among the leaves of the
$j$th star is therefore at most
$(\frac{2\alpha(x,v_j)}{\varepsilon})^d$. For $x$ not exceptional
for this part, we multiply the conditional bounds over $j$.
The probability that no leaf in the row is adjacent to $x$
is at most
\[
 \prod_{j=1}^{N_0}\left(\frac{2\alpha(x,v_j)}{\varepsilon}\right)^d
 =\left(\left(\frac2\varepsilon\right)^{N_0}
       \prod_{j=1}^{N_0}\alpha(x,v_j)\right)^d<\frac1t.
\]
Since $|A_0|\le t$, by the union bound we may fix the stars in
this row so that every such $x$ has a neighbor among their leaves.
Continuing in this way, we obtain all rows of the part.
\end{proof}

After choosing the $v_j$ in each part, we fix any choice of
stars as in Claim~\ref{cl:one-part}. Thus the choices available
in a later part can depend on all the earlier parts. We bound
the probability that a given vertex of $A_0$ is exceptional
in at least one part. For $x\in A_0$, let $\bar\alpha(x)$ be the mean
of $\alpha(x,y)$ over all $y\in\bigcup_{j=1}^{N_0} Y_j$, including
vertices already used. By condition~\ref{config:leaves},
\[
 \sum_{x\in A_0}\alpha(x,y)
 =\frac1{|X_y|}\sum_{u\in X_y}|A_0\setminus N_{H}(u)|
 \le k\beta^3.
\]
Thus $\sum_{x\in A_0}\bar\alpha(x)\le k\beta^3$. Conditional on
all choices before a given part, there are at least $\frac{m}2$
choices for each $v_j$. By independence and the
arithmetic--geometric mean inequality,
\[
 \E\left[\prod_{j=1}^{N_0}\alpha(x,v_j)\right]
 \le\prod_{j=1}^{N_0}\left(\frac{2}{m}\sum_{y\in Y_j}\alpha(x,y)\right)
 \le(4\bar\alpha(x))^{N_0}.
\]
By Markov's inequality, the conditional probability that $x$ is
exceptional for this part is at most
$t^{1/d}(\frac8\varepsilon\bar\alpha(x))^{N_0}$. This bound is
independent of the earlier choices. Hence by the union bound over
the at most $2^{N_0}$ parts, the probability that $x$ is
exceptional for at least one part is at most
\[
 \min\left\{1,
 \left(\frac{16}{\varepsilon}t^{\frac1{N_0 d}}\bar\alpha(x)\right)^{N_0}
 \right\}
 \le\frac{16}{\varepsilon}t^{\frac1{N_0 d}}\bar\alpha(x).
\]
Summing over $x\in A_0$, we see that the expected number of
vertices exceptional for at least one part is at most
\[
 \frac{16}{\varepsilon}t^{\frac1{N_0d}}\sum_{x\in A_0}\bar\alpha(x)
 \le\frac{16}{\varepsilon}k\beta^3 t^{\frac1{N_0 d}}.
\]
Since $N_0 d\ge(1+\varepsilon)\frac{\ln t}{\ln\ln t}$ and
$\beta^8N_0\ge\ln t$, we have
\[
 \frac{\beta^3t^{\frac1{N_0 d}}}{N_0}
 \le(\ln t)^{\frac{220}p-\frac{\varepsilon}{1+\varepsilon}}=o(1).
\]
Here $\frac{220}{p}<\frac{\varepsilon}{1+\varepsilon}$ by the
choice of $p$. Hence we can fix the choices in all the parts
so that at most $kN_0$ vertices of $A_0$ are exceptional for
at least one part. We set these vertices aside.

In each row we replace every center by the branch set of the
bipartite model containing it. To join all the stars in each
row, we add a different one of the remaining $m$ chosen branch
sets on the smaller side to each row. The resulting $m$
sets and the unions of the $b-m$ pairs chosen earlier are disjoint since
$C\cap U^*=\emptyset$. Each of these $b$ sets is connected,
and any two are adjacent since each contains a branch set
from each side of the bipartite model.

Each vertex of $A_0$ not set aside has a neighbor in every new
branch set, either at one of the $b-m$ chosen vertices of $Y$
or among the leaves of a row. We keep each such vertex as a singleton branch set.
For each $x\in A_0$ set aside, we choose a distinct unused
neighbor $y\in Y$ and add the branch set containing $y$ to
$\{x\}$. This is possible since each $x$ has more than
$8kN_0$ neighbors in $Y$, the pairs and stars use at most
$bN_0\le3kN_0$ vertices of $Y$, and at most $kN_0$
vertices of $A_0$ were set aside. The added branch sets are
distinct and each is adjacent to all $b$ chosen branch sets
on the smaller side.

Since $A_0$ is a clique, the $|A_0|+b=t+1$ branch sets form a
$K_{t+1}$-model in $H$.
\end{proof}

\subsection{Choosing the weights}\label{sec:same-weight}

We return to the two rules for increasing the weights. We can
now bound the weight of every vertex at every stage.

\begin{lemma}\label{lem:weight-bound}
Suppose that every vertex starts with weight one and that in
each application of~\textup{\ref{increase:stable}} we choose a
main vertex $v$ with $|D_v|+|A_v|+q(v)>t+\varepsilon\omega^4s(v)$
just before the increase. Then no weight exceeds $n=|V(G)|$
in any sequence of increases by~\textup{\ref{increase:unstable}}
and~\textup{\ref{increase:stable}}.
\end{lemma}

\begin{proof}
Suppose that some weight exceeds $n$. We stop at the first
such increase and let $\widehat f$ be the resulting weight
function. We choose $f_0$ and $r$ as in Lemma~\ref{lem:increases}.
Taking $c=\max_x\widehat f(x)$ in the maximum below, we have
\[
 f_0r=\max_{c>0}c|\{x:\widehat f(x)\ge c\}|
 \ge\max_x\widehat f(x)>n.
\]
Since $r\le n$, we have $f_0>1$. By Lemma~\ref{lem:configuration},
some minor of $G$ satisfies the hypotheses of Lemma~\ref{lem:extend}.
Thus $G$ has a $K_{t+1}$ minor, a contradiction.
\end{proof}

We can now choose the weights for the coloring.

\begin{lemma}\label{lem:weights}
Every nonempty $K_{t+1}$-minor-free graph $G$ has a stable
weight function $f$ such that for every main vertex $v$,
\[
 |D_v|+|A_v|+q(v)\le t+\varepsilon\omega^4 s(v).
\]
\end{lemma}

\begin{proof}
Initially $f(v)=1$ for every vertex $v$. Whenever $f$ is not
stable, we apply~\ref{increase:unstable}. When $f$ is stable,
we apply~\ref{increase:stable} to any main vertex that violates
the required inequality, stopping if there is no such vertex.

Let $n=|V(G)|$. By Lemma~\ref{lem:weight-bound}, after any
finite number of increases we have
\[
 \sum_{v\in V(G)}\log_\beta f(v)\le n\lfloor\log_\beta n\rfloor.
\]
Each increase adds at least one to the left-hand side. Hence
the process stops, at which point $f$ is stable and the
inequality holds at every main vertex.
\end{proof}

\section{Coloring the small vertices}\label{sec:order}

Let $L$ be a $t$-list assignment of $G$. Fix a weight function $f$
as in Lemma~\ref{lem:weights}. All levels and slacks in the rest of
the proof are taken with respect to $f$.

We color the vertices in rounds. In each round we first color
the small vertices scheduled for that round, one level at a time,
and then color a set of large vertices. Each large vertex must avoid
the colors of all its previously colored neighbors. A small
vertex need only avoid the colors used on certain earlier
neighbors and those used too often on the others.

In this section we determine the scheduled round of each vertex
and prove Lemma~\ref{lem:small-round}. It allows us to color the
small vertices of one round with few monochromatic edges at
each vertex, while keeping enough colors for later rounds.

\subsection{Bounds on neighborhoods}\label{sec:neighborhoods}

At a small vertex $x$ we avoid the colors already used on
\[
 T_x=\{z\in N(x):f(z)\ge(\ln t)^{3/10}f(x)\}.
\]
We need to count the neighbors of $x$ at its own or an earlier
level that do not belong to $T_x$. We also need to know how many
vertices at the level of $x$ can have the same color as a given
neighbor $y$ of $x$. Both counts follow from stability, applied
to $\{x\}$ in the first case and to $\{x,y\}$ in the second.

\begin{lemma}\label{lem:neighbors}
Let $x\in V(G)$, $y\in N[x]$ and $S=\{x,y\}$.
\begin{enumerate}
\renewcommand{\theenumi}{(\arabic{enumi})}
\renewcommand{\labelenumi}{\textup{\theenumi}}
\item\label{neighbor:pair} Let $d\ge0$ be an integer such that
$\ell(y)\ge\ell(x)-6a-d$, and let $T=N^{7a+d}(x)$.
Take $b=t$, or $b=\rho^{100}$ if some vertex of $S$ satisfies
inequality~\eqref{eq:tight}. For every $c>0$,
\begin{equation}\label{eq:pair}
 |\{z\in N(y)\setminus T:f(z)\ge c\gamma_S\}|
 \le 1+\frac{2a^d s(x)}{\psi_b(c)}.
\end{equation}
\item\label{neighbor:small} If $x$ is small and
$\gamma_S\le(\ln t)^{3/10}f(x)$, then
\begin{equation}\label{eq:small}
 |\{z\in N(y)\setminus N^{7a}(x):f(z)\ge f(x)\}|
 \le1+2\beta^2\frac{\gamma_S}{f(x)}s(x).
\end{equation}
\item\label{neighbor:earlier} If $x$ is small, then for $b=\rho^{100}$,
\begin{equation}\label{eq:smallT}
 |T_x|-\frac{4s(x)}{(\ln t)^{1/4}}
 \le\sum_{z\in T_x}\psi_b\left(\frac{f(z)}{f(x)}\right)
 \le t-\frac12.
\end{equation}
\end{enumerate}
\end{lemma}

\begin{proof}
For~\ref{neighbor:pair}, we have $\gamma_S=\max\{f(x),f(y)\}$,
and inequality~\eqref{eq:stable} holds for the stated choices of
$b$ by Definition~\ref{def:stable}. Since
$\ell(y)>\ell(x)-7a-d$, we have $T\subseteq N(S)$.
For each integer $i\ge0$, let $T_i$ consist of the vertices of
$T$ at level $\ell(x)-7a-d-i$. Each $z\in T_i$ has weight at least
$\beta^{a+i}\gamma_S$, and by inequality~\eqref{eq:profile},
\[
 t-\left|\bigcup_{j\ge i}T_j\right|
 =t-|N^{7a+d+i}(x)|\le a^{d+i}s(x).
\]
Since $a>p$, by Lemma~\ref{lem:layer} with $s_0=a^d s(x)$ the
vertices of $T$ contribute at least $|T|-4a^{d+1}s(x)/(\ln t)^5$.
Subtracting their contribution from the sum in
inequality~\eqref{eq:stable}, we have
\[
 \sum_{z\in N(S)\setminus T}\psi_b\left(\frac{f(z)}{\gamma_S}\right)
 \le t-|T|+\frac{4a^{d+1}s(x)}{(\ln t)^5}\le2a^d s(x).
\]
Each vertex of weight at least $c\gamma_S$ in this sum contributes
at least $\psi_b(c)$. The only neighbor of $y$ that may be missing
from $N(S)$ is $x$. This proves inequality~\eqref{eq:pair}.

For~\ref{neighbor:small}, suppose that $x$ is small and
$\frac{\gamma_S}{f(x)}\le(\ln t)^{3/10}$. Then
$\log_\beta\frac{\gamma_S}{f(x)}\le\frac{3p}{200}<6a$, so we may
take $d=0$. Since $a^{6a}s(x)\le\rho^2$, we take $b=\rho^{100}$.
We count the neighbors of $y$ of weight at least $f(x)$ by taking
$c=f(x)/\gamma_S$. Since $c\le1$, $|\log_\beta c|\le6a$ and
$\ln(3b)=\ln 3+100(\ln\ln t)^4$, the denominator in $\psi_b(c)$
is at most $\beta^2$. Hence $\psi_b(c)\ge c/\beta^2$, and
inequality~\eqref{eq:small} follows from inequality~\eqref{eq:pair}.

For~\ref{neighbor:earlier}, take $y=x$, $d=0$ and $b=\rho^{100}$.
The vertices of
$N(x)\setminus N^{7a}(x)$ contribute at most $2s(x)$ in all.
Each of them that belongs to $T_x$ contributes at least
$1-(\ln t)^{-1/4}$. Indeed,
\[
 1-\psi_b\bigl((\ln t)^{3/10}\bigr)
 \le\frac{\beta^{3/2}\ln(3b)(1+3p/200)^2}{(\ln t)^{3/10}}
 \le\frac1{(\ln t)^{1/4}}.
\]
Thus $|T_x\setminus N^{7a}(x)|\le3s(x)$. Since
$N^{7a}(x)\subseteq T_x$, we can use Lemma~\ref{lem:layer}
on $N^{7a}(x)$ and the last estimate on the remaining vertices
of $T_x$. It follows that
\[
 \sum_{z\in T_x}\left(1-\psi_b\left(\frac{f(z)}{f(x)}\right)\right)
 \le\frac{4as(x)}{(\ln t)^5}+\frac{3s(x)}{(\ln t)^{1/4}}
 \le\frac{4s(x)}{(\ln t)^{1/4}}.
\]
Together with inequality~\eqref{eq:stable} at $\{x\}$, this proves
inequality~\eqref{eq:smallT}.
\end{proof}

\subsection{Scheduling the vertices}\label{sec:rounds}

In round $k$ we color the small vertices at levels
$(k-1)a+1,\ldots,ka$ in this order. All small vertices at one
level receive their colors together. Thus a small vertex $v$
is scheduled for round $\lceil\ell(v)/a\rceil$.

Large vertices at the same level need not be colored in the same
round. We use their slacks to separate them. For a main vertex $v$
we use $s(v)$ itself. For an ordinary vertex $v$, we have
$|B_v^0|<\omega^4d_0s(v)$ by Definition~\ref{def:main}. We may
therefore reduce the slack until it reaches $\rho$ or equality
holds, whichever comes first. Thus the \emph{adjusted slack} is
\[
 s^*(v)=
 \begin{cases}
 \rho &\text{if $v$ is small},\\
 \displaystyle\max\left\{\rho,\frac{|B_v^0|}{\omega^4 d_0}\right\}
       &\text{if $v$ is ordinary},\\
 s(v)&\text{if $v$ is main}.
 \end{cases}
\]
In particular $\rho\le s^*(v)\le s(v)$ for every large vertex.

The \emph{scheduled round} of $v$ is $r_0(v)=\lfloor\tau(v)\rfloor$,
where
\[
 \tau(v)=1+\frac{\ell(v)-1}{a}+\log_\beta\frac{s^*(v)}{\rho}.
\]
For a small vertex the logarithm is zero, as required. At a fixed
level, multiplying the adjusted slack by $\beta$ postpones the
scheduled round by one. Since $s^*(v)\ge\rho$ for every $v$,
\[
 r_0(v)\ge1+\left\lfloor\frac{\ell(v)-1}{a}\right\rfloor
 =\left\lceil\frac{\ell(v)}a\right\rceil.
\]

We fix all the scheduled rounds before coloring any vertex.
The set $X_k$ of large vertices colored in round $k$ is chosen
only after the small vertices of that round have been colored.
We consider all large vertices scheduled for round $k$ and all
main vertices scheduled for round $k-1$ that are still uncolored.
More precisely, let $X_0=\emptyset$ and let
\[
 S_k=\{v:v\text{ is large and }r_0(v)=k\}
 \cup\{v:v\text{ is main},\ r_0(v)=k-1,\ v\notin X_{k-1}\}.
\]
We choose $X_k\subseteq S_k$ and color $G[X_k]$. We never
change an assigned color. We shall prove that every ordinary
vertex is colored in its scheduled round and that no main
vertex waits more than one additional round
(Lemmas~\ref{lem:ordinary} and~\ref{lem:main}). Regardless of
the choice of $X_k$, every vertex $u$ colored
in round $k$ satisfies $\ell(u)\le ar_0(u)\le ak$.

For each uncolored vertex $v$, let $R_v$ be its current list of
available colors. Initially $R_v=L(v)$. After coloring each level
of small vertices and again after coloring $X_k$, we update $R_v$.
If $v$ is small, we delete the colors just used on $T_v$. If
$v$ is large, we delete the colors just used on $N(v)$.
Choosing a sublist from which to color a vertex does not change
its list $R_v$.

We next compare the scheduled rounds of adjacent vertices $u$
and $v$. At an ordinary vertex $u$, replacing $s(u)$ by $s^*(u)$
reduces the logarithmic term in $\tau(u)$. To account for this
reduction, let
\[
 \theta(u)=
 \begin{cases}
 \displaystyle\log_\beta\frac{s(u)}{s^*(u)}&\text{if $u$ is ordinary},\\
 0&\text{if $u$ is small or main}.
 \end{cases}
\]
Thus $s(u)\le\beta^{\theta(u)}s^*(u)$ for every $u$.

\begin{lemma}\label{lem:schedule}
Let $uv\in E(G)$ and $j=|\ell(u)-\ell(v)|$. Then
\begin{equation}\label{eq:times}
 \tau(v)-\tau(u)\le
 \begin{cases}
 \theta(u)+3+4j&\text{if $\ell(u)<\ell(v)$},\\
 \theta(u)+3-\dfrac{9j}{10a}&\text{if $\ell(u)\ge\ell(v)$}.
 \end{cases}
\end{equation}
\end{lemma}

\begin{proof}
By the definition of $\tau$,
\[
 \tau(v)-\tau(u)=\log_\beta\frac{s^*(v)}{s^*(u)}
                  +\frac{\ell(v)-\ell(u)}a.
\]
If $s^*(v)=\rho$, the logarithm is nonpositive and both bounds
follow at once. Suppose that $s^*(v)>\rho$. If $v$ is ordinary,
then $|B_v^0|=\omega^4d_0s^*(v)$. If $v$ is main, then
$|B_v^0|\ge\omega^4d_0s^*(v)$. Thus it suffices to bound $|B_v^0|$.
We apply Lemma~\ref{lem:neighbors}\ref{neighbor:pair}
with $x=u$, $y=v$ and $b=t$.

Suppose first that $\ell(u)<\ell(v)$. Here $\gamma_S=f(u)$ and
$f(v)=\beta^{-j}f(u)$. We take $d=0$ and $c=\beta^{-j}$.
Every vertex of $B_v^0$ has weight $f(v)$ and lies later than
every vertex of $N^{7a}(u)$. Since $(1+j)^2\le4^j$, we have
\[
 \frac1{\psi_t(\beta^{-j})}
 =1+\beta^{3/2+j}\ln(3t)(1+j)^2\le\beta^{2+2j}\ln t.
\]
Consequently
\[
 \omega^4d_0s^*(v)\le |B_v^0|\le 1+2\beta^{2+2j}(\ln t)s(u).
\]
Since $3\ln t\le\beta\omega^4d_0$ for sufficiently large $t$,
we have $s^*(v)\le\beta^{3+2j}s(u)$. It follows that
$\tau(v)-\tau(u)\le\theta(u)+3+2j+j/a\le\theta(u)+3+4j$.

Now suppose that $\ell(u)\ge\ell(v)$. Here $\gamma_S=f(v)$,
so we can take $c=1$. This time we take $d=j$, so that
$N^{7a+j}(u)$ consists of the neighbors of $u$ at level
$\ell(v)-7a$ or earlier. Again all of $B_v^0$ is counted.
Since $1/\psi_t(1)\le\beta^2\ln t$, we have
\[
 \omega^4d_0s^*(v)\le |B_v^0|\le 1+2\beta^2(\ln t)a^j s(u).
\]
Hence $s^*(v)\le\beta^3 a^j s(u)$. As $\log_\beta a<1/(10a)$,
\[
 \tau(v)-\tau(u)\le\theta(u)+3+j\log_\beta a-\frac ja
                   \le\theta(u)+3-\frac{9j}{10a}.\qedhere
\]
\end{proof}

\subsection{Choosing sublists}

Suppose we require each neighbor $u$ of $v$ to choose its color
from a small fraction of $R_u$. The union of these sublists could
still contain all of $R_v$. If the lists were identical, we could
order the colors and restrict every neighbor to the same initial
segment. For arbitrary lists we assign a number in $(0,1)$ to each
color at each vertex. A color may get different numbers at different
vertices. We use a random partition to make the numbers agree
at adjacent vertices often enough for our purposes.

The following result is a consequence of a theorem of Conroy and
Filtser~\cite{CF2025}, applied to each component at scale
$(\ln t)^2$ with relative radius $\frac1{(\ln t)^2}$.

\begin{theorem}[{\cite{CF2025}}]\label{thm:padding}
There is an absolute constant $C_{\ref{thm:padding}}$ such that for
all sufficiently large $t$, every $K_{t+1}$-minor-free graph $J$
admits a random partition of $V(J)$ in which vertices in the same
part are at distance at most $(\ln t)^2$ in $J$, and each $N_J[v]$
lies in one part with probability at least $1-C_{\ref{thm:padding}}/\ln t$.
\end{theorem}

To obtain the bounds at all vertices simultaneously, we use
the following lemma.

\begin{lemma}[{Lov\'asz local lemma~\cite{MU2017}}]\label{lem:lll}
Let a finite family of events be determined by independent
random variables. If each event has probability at most $1/(e(d+1))$
and shares variables with at most $d$ others, then with positive
probability none occurs.
\end{lemma}

We use two kinds of sublists. A vertex $u$ assigned an interval
$(c,b]$ will be allowed to use colors in $S_u(c,b)$. At $v$ we
want one list $S_v(b)$ to contain every color in $R_v$ that
could be used by a neighbor whose interval ends at or before
$b$. We need a lower bound on the size of the first list and
an upper bound on the size of the second. Let $\zeta=\omega^{5/2}$.

\begin{lemma}\label{lem:labels}
Let $J$ be an induced subgraph of $G$ with
$\Delta(J)\le\exp((\ln t)^2)$. Suppose that each vertex $v$ of $J$
has a list $R_v$ of at most $t$ colors. There are sublists
$S_v(c,b)$ and $S_v(b)$ of $R_v$ for all $v\in V(J)$ and
$0\le c\le b\le1$ with the following properties.
\begin{enumerate}
\renewcommand{\theenumi}{(\arabic{enumi})}
\renewcommand{\labelenumi}{\textup{\theenumi}}
\item\label{lists:contain} If $u\in N_J[v]$ and $b\le q\le1$, then
$S_u(c,b)\cap R_v\subseteq S_v(q)$.
\item\label{lists:disjoint} If $uv\in E(J)$ and $(c_1,b_1]\cap(c_2,b_2]=\emptyset$, then
$S_u(c_1,b_1)\cap S_v(c_2,b_2)=\emptyset$.
\item\label{lists:size} For each $v$ we have
\[
 |S_v(c,b)|\ge(1-\zeta^2)(b-c)|R_v|-(\ln t)^8,\qquad
 |S_v(b)|\le(1+\zeta^2)b|R_v|+(\ln t)^8.
\]
\end{enumerate}
\end{lemma}

\begin{proof}
For each set $A$ that occurs as a part of the random partition
in Theorem~\ref{thm:padding} with positive probability, let $p_A$
be this probability. For each such $A$ and each color $i$ in
the union of the lists, we choose an exponential random variable
$Z_{A,i}$ of rate $p_A$, independently for all pairs $(A,i)$.
For $i\in R_v$, let $Z_i(v)=\min_{A\ni v}Z_{A,i}$. We label
$i$ at $v$ by $1-e^{-Z_i(v)}$. With probability one the minimum
is attained by a unique part.

The colors in $R_v$ with label at most $b$ form $S_v(b)$.
For $S_v(c,b)$ we take the colors in $R_v$ with label in $(c,b]$
for which the part attaining the minimum contains $N_J[v]$.
In particular, $S_v(0,b)\subseteq S_v(b)$.

If $u\in N_J[v]$ and $i\in S_u(c,b)\cap R_v$, then the part
attaining the minimum at $u$ contains $v$. Hence $Z_i(v)\le Z_i(u)$,
proving \ref{lists:contain}. If $i\in S_u(c_1,b_1)\cap S_v(c_2,b_2)$, then
$Z_i(u)=Z_i(v)$ by symmetry. The common label belongs to both
intervals, proving \ref{lists:disjoint}.

For each $v$, we have $\sum_{A\ni v}p_A=1$ since exactly one part
of the random partition contains $v$. For $A\ni v$, the density
at $q>0$ of $Z_i(v)$ with the minimum attained by $A$ is
\[
 p_A e^{-p_A q}\prod_{\substack{B\ni v\\B\ne A}}e^{-p_B q}=p_A e^{-q}.
\]
Summing over $A\ni v$, we see that $Z_i(v)$ has density $e^{-q}$
at $q>0$. Thus $1-e^{-Z_i(v)}$ is uniform on $(0,1)$. Moreover,
the joint density factors as $p_A e^{-q}$, so the part attaining
the minimum is independent of the label and has the same distribution
as the part containing $v$ in Theorem~\ref{thm:padding}. In
particular the probability that it contains $N_J[v]$ is at least
$1-C_{\ref{thm:padding}}/\ln t$. Therefore
\[
 \E[|S_v(c,b)|]\ge
 \left(1-\frac{C_{\ref{thm:padding}}}{\ln t}\right)(b-c)|R_v|,
 \qquad \E[|S_v(b)|]=b|R_v|.
\]

For fixed $v,c,b$, let $Z$ be either $|S_v(c,b)|$ or $|S_v(b)|$,
and let $\mu=\E[Z]$. Each color in $R_v$ is included independently
with the same probability, so $Z$ is binomial. If $R_v$ is empty
there is nothing to prove. Otherwise, for $q=\pm\frac1{\ln t}$,
\[
 \E[e^{q(Z-\mu)}]=e^{-q\mu}
 \left(1+\frac{\mu}{|R_v|}(e^q-1)\right)^{|R_v|}
 \le\exp(\mu(e^q-1-q))\le\exp(q^2\mu).
\]
By Markov's inequality applied to $e^{q(Z-\mu)}$ for both signs,
\[
 \Prob\left(|Z-\mu|\ge\frac{\mu}{\ln t}+\frac{(\ln t)^8}2\right)
 \le 2\exp\left(q^2\mu-\frac{\mu}{(\ln t)^2}-\frac{(\ln t)^7}2\right)
 =2\exp\left(-\frac{(\ln t)^7}2\right).
\]

We first restrict $c$ and $b$ to multiples of $1/t$ in $[0,1]$.
For a fixed $v$ there are at most $(t+1)^2$ choices for $(c,b)$
and two list sizes to check for each choice. By the union bound,
the probability that any of these sizes differs from its mean
$\mu$ by at least $\mu/\ln t+(\ln t)^8/2$ is at most
$4(t+1)^2\exp(-(\ln t)^7/2)$. The events at two vertices
share a variable only if some part $A$ contains both vertices.
Their distance in $J$ is then at most $(\ln t)^2$. Since
$\Delta(J)\le\exp((\ln t)^2)$, each event shares variables with
at most $2\exp((\ln t)^4)$ others. By Lemma~\ref{lem:lll}, with
positive probability none of these events occurs.

We choose such a labeling. For the lower bound we round $c$ up
and $b$ down to multiples of $1/t$, using the empty interval if
necessary. For the upper bound we round $b$ up. In either case
the change in length times $|R_v|$ is at most two. Since
\[
 \left(1-\frac1{\ln t}\right)
 \left(1-\frac{C_{\ref{thm:padding}}}{\ln t}\right)\ge1-\zeta^2,
 \qquad 1+\frac1{\ln t}\le1+\zeta^2,
\]
both bounds in~\ref{lists:size} follow.
\end{proof}

\subsection{Keeping colors for later rounds}\label{sec:keep}

We apply Lemma~\ref{lem:labels} each time we color a level of
small vertices and again when we color the large vertices of a
round. A vertex $v$ to be colored later must be included if we
want to use $S_v(b)$ to bound the number of colors it loses.
We cannot simply include all uncolored vertices, since the
maximum degree of their induced subgraph may be too large.
Let $k_0(v)$ be the first round in which we include $v$.

Consider first a small vertex $v$ with $s(v)<(\ln t)^{1/5}$.
By inequality~\eqref{eq:smallT},
\[
 |T_v|\le t-\frac12+\frac{4s(v)}{(\ln t)^{1/4}}
        <t-\frac12+\frac4{(\ln t)^{1/20}}<t.
\]
Only the vertices in $T_v$ can exclude colors from $R_v$, so at
least one color will always remain. We take $k_0(v)=r_0(v)$.

Now let $v$ be a small vertex with $s(v)\ge(\ln t)^{1/5}$ or an
ordinary vertex. In either case we can choose $i\ge0$ with
$t-|N^{7a+i}(v)|=a^i s(v)$ by Definition~\ref{def:slack}.
As long as all colored neighbors belong to $N^{7a+i}(v)$,
at least $a^i s(v)$ colors remain. We therefore take
\[
 k_0(v)=\max\left\{1,\left\lceil\frac{\ell(v)-i}{a}\right\rceil-7\right\}.
\]
Indeed, a vertex $u$ colored before round $k_0(v)$ satisfies
$\ell(u)\le a(k_0(v)-1)<\ell(v)-7a-i$ if $k_0(v)>1$.
If $k_0(v)=1$, no vertex has yet been colored. In both cases,
at the start of round $k_0(v)$ we have
\begin{equation}\label{eq:start}
 |R_v|\ge t-|N^{7a+i}(v)|=a^i s(v).
\end{equation}

Finally, at a main vertex $v$ we can count the vertices in
$D_v$ individually. We take
$k_0(v)=\max\{1,\lceil\ell(v)/a\rceil-1\}$.
Every neighbor $u$ already colored at the start of this round
satisfies $\ell(u)\le a(k_0(v)-1)<\ell(v)-a$ and hence belongs
to $D_v$, since $a>4p$.

In round $k$ we apply Lemma~\ref{lem:labels} once for each
level of small vertices and once for the large vertices. We
form $J$ anew before each application.

\begin{definition}\label{def:current}
In round $k$, let $J$ be the subgraph of $G$ induced by the
uncolored vertices $v$ with $k_0(v)\le k\le r_0(v)$ and the
uncolored main vertices scheduled for round $k-1$. Let $Y$
consist of the small vertices $x\in V(J)$ with
$|R_x|<(\ln t)^{20}$.
\end{definition}

In particular, $J$ contains $S_k$ before we color $X_k$ and
all uncolored small vertices scheduled for round $k$. We
first check that we can apply Lemma~\ref{lem:labels} to $J$.

\begin{lemma}\label{lem:current}
In round $k$ we have $|\ell(v)-ka|\le\ln t$ for every
$v\in V(J)$, and $\Delta(J)\le\exp((\ln t)^2)$.
\end{lemma}

\begin{proof}
For every $v\in V(J)$,
we have $k\le r_0(v)+1$. Since $s^*(v)\le t$, by the definition
of $\tau(v)$ we have $\ell(v)\ge1+a(k-2-\log_\beta t)$.
Since $k_0(v)\le k$, we have $\ell(v)\le a(k+1)$ if $v$ is main
and $\ell(v)\le ak$ if $v$ is small with $s(v)<(\ln t)^{1/5}$.
In all other cases $\ell(v)\le a(k+7)+i$, where
$i\le\log_a t$ since $a^i s(v)\le t$.
Thus $|\ell(v)-ka|\le\ln t$ for every $v\in V(J)$, since
$\frac{a}{\ln\beta}+\frac1{\ln a}<\frac12$ for sufficiently large $t$.
For each $u\in N_J(v)$ we now have $f(u)\ge\beta^{-2\ln t}f(v)$.
Since $\ln\beta=(20/p)\ln\ln t$, for sufficiently large $t$ we have
\[
 \frac1{\psi_t(\beta^{-2\ln t})}
 =1+\beta^{3/2+2\ln t}\ln(3t)(1+2\ln t)^2
 \le \exp\left(\frac{(\ln t)^2}2\right).
\]
Thus by inequality~\eqref{eq:stable} with $S=\{v\}$ and $b=t$,
\[
 d_J(v)\le\frac{t}{\psi_t(\beta^{-2\ln t})}
 \le t\exp\left(\frac{(\ln t)^2}2\right)\le\exp((\ln t)^2).\qedhere
\]
\end{proof}

For $x\in Y$ the lower bound on the size of $S_x(0,\zeta)$
in Lemma~\ref{lem:labels}\ref{lists:size} may be negative. We allow
some vertices of $Y$ to use all their available colors. The following
lemma bounds the number of colors they can exclude at a neighbor.

\begin{lemma}\label{lem:short}
Suppose that for every small vertex $v\in V(J)$ with
$s(v)\ge(\ln t)^{1/5}$, each update since the start of round
$k_0(v)$ has left at least a fraction $1/p$ of the colors
available at $v$ just before the update. Then the following hold.
\begin{enumerate}
\renewcommand{\theenumi}{(\arabic{enumi})}
\renewcommand{\labelenumi}{\textup{\theenumi}}
\item\label{short:list} For every small vertex $v\in V(J)$,
$|R_v|\ge1$ and $s(v)\le(\ln t)^{1/5}|R_v|$. If
$s(v)\ge(\ln t)^{1/5}$, then
\begin{equation}\label{eq:keep-small}
 |R_v|\ge \omega s(v) 2^{r_0(v)-k}.
\end{equation}
\item\label{short:cost} For every $v\in V(J)$,
\begin{equation}\label{eq:short-cost}
 |N(v)\cap Y|(\ln t)^{20}\le\rho^{1/4}.
\end{equation}
\end{enumerate}
\end{lemma}

\begin{proof}
For~\ref{short:list}, suppose first that $s(v)\ge(\ln t)^{1/5}$
and let $i$ be the integer used to choose $k_0(v)$.
There are at most $a+1$ updates in each round. Thus by
inequality~\eqref{eq:start},
\[
 |R_v|\ge\frac{a^i s(v)}{p^{(a+1)(k-k_0(v)+1)}}.
\]
Since $r_0(v)=\lceil\ell(v)/a\rceil$, we have
$r_0(v)-k_0(v)\le8+i/a$. Thus inequality~\eqref{eq:keep-small}
follows from
\[
 2^{8+i/a}p^{(a+1)(9+i/a)}\le p^{30a+5i}=\frac{a^i}{\omega}.
\]
In particular $|R_v|\ge\omega(\ln t)^{1/5}$. Together with the
bound for $s(v)<(\ln t)^{1/5}$, this shows that every small vertex
$v$ of $J$ satisfies $|R_v|\ge1$ and $s(v)\le(\ln t)^{1/5}|R_v|$.

For~\ref{short:cost}, suppose that $N(v)\cap Y\ne\emptyset$.
To count all of
$N(v)\cap Y$ using inequality~\eqref{eq:pair}, we choose a vertex
$x$ in this set with $\ell(x)$ largest. Then every vertex in the
set has weight at least $f(x)$. We first bound how far the level
of $x$ can be from the levels being colored in round $k$. If $s(x)\ge(\ln t)^{1/5}$, then by
inequality~\eqref{eq:keep-small},
$2^{r_0(x)-k}\le\frac{|R_x|}{\omega s(x)}<\frac{(\ln t)^{20}}{\omega}$.
Otherwise $r_0(x)=k$. Since $x$ is small and $\frac{20}{\ln 2}<30$,
for sufficiently large $t$ we have
$k\le\tau(x)=1+\frac{\ell(x)-1}{a}<r_0(x)+1\le k+32\ln\ln t$.
Every vertex of $N(v)\cap Y$ is still uncolored, so its level
lies between $(k-1)a+1$ and $\ell(x)$. To apply
inequality~\eqref{eq:pair} with $y=v$, we choose $d$ so that
$v$ and every vertex in $N(v)\cap Y$ lie at level $\ell(x)-d$
or later.

If $\ell(v)\ge(k-1)a+1$, we take
$d=\ell(x)-((k-1)a+1)=a(\tau(x)-k)\le32a\ln\ln t$.
If $\ell(v)\le(k-1)a$, we take $d=\ell(x)-\ell(v)$. In this
case $\theta(x)=0$ and $\tau(v)\ge k-1$, so by
inequality~\eqref{eq:times} we have
$\frac{9d}{10a}\le3+\tau(x)-\tau(v)\le4+32\ln\ln t$.
Thus $d\le40a\ln\ln t$ in both cases.

For $u\in N(v)\cap Y$, we have $u\notin N^{7a+d}(x)$ and
$f(u)\ge f(x)\ge\beta^{-d}\max\{f(x),f(v)\}$.
Since $s(x)\le(\ln t)^{1/5}|R_x|\le(\ln t)^{21}$, by
inequality~\eqref{eq:pair} with $b=t$ and $c=\beta^{-d}$,
\[
 |N(v)\cap Y|(\ln t)^{20}
 \le\left(1+\frac{2a^d(\ln t)^{21}}{\psi_t(\beta^{-d})}\right)(\ln t)^{20}
 \le\rho^{1/4}.
\]
For the last inequality, $d\ln\beta\le40a(\ln\ln t)^2$, whereas
$\ln\rho=(\ln\ln t)^4$ and $a$ is fixed.
\end{proof}

\subsection{Coloring the small vertices of a round}\label{sec:small}

When coloring the small vertices at one level, consider a small
vertex $v$ at a later level. If $R_v$ is large, we can bound the
number of colors lost at $v$ by counting either the colors in the
chosen sublists that belong to $R_v$ or the neighbors of $v$ at
the current level. If $R_v$ is small, $v$ may have as many such
neighbors as available colors. We then need several neighbors to
use the same color or some to use colors not in $R_v$. Changing
one choice changes the number of colors left at $v$ by at most
one, so we can use the following inequality.

\begin{lemma}[{McDiarmid~\cite{M1989}}]\label{lem:bd}
Let $Z$ be a function of $k\ge1$ independent random variables.
If changing one variable changes $Z$ by at most one, then for
every $b>0$ we have $\Prob(Z\le\E[Z]-b)\le\exp(-2b^2/k)$.
\end{lemma}

Let $X$ consist of the small vertices at a fixed level in round
$k$. By Lemma~\ref{lem:current} we may apply
Lemma~\ref{lem:labels} to the current lists on $J$. For each $x\in X$, we use
$S_x(0,\zeta)$ if $|R_x|\ge(\ln t)^{15}$ and $R_x$ otherwise.
In either case we discard from the list of choices for $x$ every
color used by at least $(\ln t)^{4/5}$ previously colored neighbors
of $x$.
In the lemma and its proof, $R_v$ is the list just before we color $X$.

\begin{lemma}\label{lem:small-level}
Suppose that for each small vertex $v\in V(J)$ with
$s(v)\ge(\ln t)^{1/5}$, each update since the start of round
$k_0(v)$ has preserved at least a fraction $\frac1p$ of the colors
available at $v$ before the update. Then we can color $X$ from
the specified lists so that the following hold.
\begin{enumerate}
\renewcommand{\theenumi}{(\arabic{enumi})}
\renewcommand{\labelenumi}{\textup{\theenumi}}
\item\label{level:earlier} Each $x\in X$ has fewer than $(\ln t)^{4/5}$ previously
colored neighbors of its color.
\item\label{level:same} Each previously colored vertex and each vertex of
$X$ has at most $(\ln t)^{4/5}$ neighbors of its color in $X$.
\item\label{level:remain} For each small vertex $v\in V(J)$ at a later level
with $s(v)\ge(\ln t)^{1/5}$, at least $\frac{|R_v|}{20}$ colors
remain available at $v$ after we color $X$.
\end{enumerate}
\end{lemma}

\begin{proof}
We first show that each $x\in X$ still has at least
$\frac{\zeta |R_x|}2$ colors to choose from. A neighbor $u$ of $x$
colored before round $k$ satisfies $\ell(u)\le a(k-1)<\ell(x)$.
A neighbor colored earlier in round $k$ is a small vertex at
an earlier level. Thus each previously colored neighbor of $x$
has weight at least $f(x)$. Since $N^{7a}(x)\subseteq T_x$,
no color in $R_x$ has been used on $N^{7a}(x)$. By
inequality~\eqref{eq:small} with $y=x$ and
Lemma~\ref{lem:short}\ref{short:list}, the number of colors we discard is
at most
\[
 \frac{1+2\beta^2 s(x)}{(\ln t)^{4/5}}
 \le\frac{3\beta^2}{(\ln t)^{3/5}}|R_x|
 \le\frac{\zeta |R_x|}4.
\]
If we started with $R_x$, at least $3|R_x|/4$ colors remain. If we use $S_x(0,\zeta)$, then
$|R_x|\ge(\ln t)^{15}$ and by Lemma~\ref{lem:labels}\ref{lists:size},
\[
 |S_x(0,\zeta)|\ge(1-\zeta^2)\zeta |R_x|-(\ln t)^8
 \ge\frac{3\zeta |R_x|}4.
\]
Thus at least $\frac{\zeta |R_x|}2$ colors remain in either case, and
every one of them satisfies \ref{level:earlier}.

Independently for each $x\in X$, we choose one of the remaining
colors uniformly at random. For every color $i$, the probability
$p(x,i)$ that $x$ receives $i$ is at most $\frac2{\zeta |R_x|}$.
Consider a small vertex $v\in V(J)$ at a later level with
$s(v)\ge(\ln t)^{1/5}$. We first show that \ref{level:remain} holds for every
choice of colors if $v\notin Y$, and then estimate the probability
of failure if $v\in Y$.

Suppose first that $|R_v|\ge(\ln t)^{20}$. If all neighbors of
$v$ in $X$ use their sublists $S_x(0,\zeta)$, then all colors
lost from $R_v$ belong to $S_v(\zeta)$. By
Lemma~\ref{lem:labels}\ref{lists:contain} and~\ref{lists:size}, there are at most $2\zeta |R_v|$
such colors. Otherwise some $x\in N(v)\cap X$ has
$|R_x|<(\ln t)^{15}$. Since $f(v)<f(x)$ and all vertices in $X$
have weight $f(x)$, by inequality~\eqref{eq:small} with $y=v$,
$|N(v)\cap X|\le1+2\beta^2s(x)\le1+2\beta^2(\ln t)^{15+1/5}$.
Each of these neighbors excludes at most one color. Thus \ref{level:remain}
holds in either case, regardless of the choices in $X$.

Now suppose that $v\in Y$, so $|R_v|<(\ln t)^{20}$. Only vertices
of $U=X\cap T_v$ can exclude colors from $R_v$ when we color $X$.
We first bound $|U|$. The $t-|R_v|$ colors in $L(v)\setminus R_v$ have already
been used on $T_v$, so at least $t-|R_v|$ vertices of $T_v$ are
colored. None of these colored vertices is in $U$.
Since $s(v)\le(\ln t)^{1/5}|R_v|$, by inequality~\eqref{eq:smallT}
we have
\[
 |U|\le |T_v|-(t-|R_v|)\le |R_v|+4(\ln t)^{-1/4}s(v)\le\frac{11|R_v|}{10}.
\]
If $|U|<\frac{|R_v|}2$, then at least $\frac{|R_v|}2$ colors remain.

We may therefore assume that $|U|\ge \frac{|R_v|}2$. We show that each
$x\in U$ has enough choices to make $p(x,i)\le1/2$ for every
color $i$. Let $S=\{x,v\}$ and $b=\rho^{100}$. Since $\gamma_S=f(x)$
and $s(x)\le\rho$, inequality~\eqref{eq:stable} holds for $S$ and $b$.
The sets $T_x$ and $U\setminus\{x\}$ are disjoint subsets of
$N(S)$, since $v\notin T_x$ and every vertex of $U$ has weight
$f(x)$. Each vertex of $U\setminus\{x\}$ contributes
$\psi_b(1)\ge\beta^{-2}$. Since $\gamma_S=f(x)$, the contribution
of $T_x$ is the same as for the singleton $\{x\}$. Hence by
inequalities~\eqref{eq:stable} and~\eqref{eq:smallT},
\[
 |T_x|-\frac{4s(x)}{(\ln t)^{1/4}}+\frac{|U|-1}{\beta^2}\le t.
\]
Since $t-|T_x|\le |R_x|$ and $s(x)\le(\ln t)^{1/5}|R_x|$, we have
\[
 \frac{|R_v|}2\le |U|\le1+\beta^2\bigl(t-|T_x|+4(\ln t)^{-1/4}s(x)\bigr)
 \le3\beta^2|R_x|.
\]
Thus $p(x,i)\le\frac{12\beta^2}{\zeta |R_v|}\le\frac12$, where
the last inequality holds since $|R_v|\ge\omega(\ln t)^{1/5}$.

Let $Z$ be the number of colors in $R_v$ unused on $U$. For
each $i\in R_v$, the probability that no vertex of $U$ receives
$i$ is $\prod_{x\in U}(1-p(x,i))$. The inequality $1-q\ge4^{-q}$
holds for $0\le q\le\frac12$ by concavity of $\ln(1-q)$. Moreover,
$\sum_{i\in R_v}\sum_{x\in U}p(x,i)\le |U|$, since each $x$
receives only one color. Thus by the arithmetic--geometric mean
inequality,
\[
 \E[Z]=\sum_{i\in R_v}\prod_{x\in U}(1-p(x,i))
 \ge\sum_{i\in R_v}4^{-\sum_{x\in U}p(x,i)}
 \ge |R_v|\,4^{-\frac{|U|}{|R_v|}}>\frac{|R_v|}5.
\]
Changing the choice at one vertex of $U$ changes $Z$ by at most
one. By Lemma~\ref{lem:bd} with $b=\frac{|R_v|}{10}$,
\[
 \Prob\left(Z<\frac{|R_v|}{20}\right)\le\exp\left(-\frac{|R_v|^2}{50|U|}\right)\le\exp\left(-\frac{|R_v|}{100}\right).
\]

We next bound the probability that \ref{level:same} fails at a vertex $y$.
If $y$ is already colored, let $i$ be its color. If $y\in X$,
we condition on $y$ receiving color $i$. In either case, the
choices at the vertices of $N(y)\cap X$ are independent.
For $x\in N(y)\cap X$ with $p(x,i)>0$, if $y\in X$, then
$f(y)=f(x)$. Otherwise $f(y)\ge f(x)$ by the order of coloring,
and $y\notin T_x$ since $i\in R_x$. In either case,
$1\le\frac{f(y)}{f(x)}<(\ln t)^{3/10}$. By
inequality~\eqref{eq:small} and $s(x)\le(\ln t)^{1/5}|R_x|$,
\[
 |N(y)\cap X|p(x,i)
 \le (1+2\beta^2(\ln t)^{3/10}s(x))\frac2{\zeta |R_x|}
 \le(\ln t)^{3/5}.
\]
Let $Z$ count the neighbors of $y$ in $X$ that receive $i$.
Summing the bound on $p(x,i)$ over $N(y)\cap X$, we have
$\E[Z]\le(\ln t)^{3/5}$. By independence,
\[
 \E[e^Z]=\prod_{x\in N(y)\cap X}(1+(e-1)p(x,i))
 \le\exp\bigl((e-1)\E[Z]\bigr).
\]
By Markov's inequality,
\[
 \Prob(Z>(\ln t)^{4/5})
 \le\frac{\E[e^Z]}{\exp((\ln t)^{4/5})}
 \le \exp\bigl(-\tfrac12(\ln t)^{4/5}\bigr).
\]
This bound holds for each possible choice at $y$ and hence also
without conditioning. We therefore consider just one event for
each $y$, namely that more than $(\ln t)^{4/5}$ of its neighbors
in $X$ receive its color.

Each event for \ref{level:same} or \ref{level:remain} is determined by at most $\rho^2$
choices. Indeed, for \ref{level:remain} we need only the choices on $U$, where
$|U|\le\frac{11|R_v|}{10}$ and $|R_v|<(\ln t)^{20}$. For~\ref{level:same} we need only
the choices on $N[y]\cap X$. If a neighbor in $X$ can receive
the same color as $y$, then by inequality~\eqref{eq:small},
$|N(y)\cap X|\le1+2\beta^2(\ln t)^{3/10}\rho$.

Conversely, the choice at each $x\in X$ affects at most $\rho^2$
events. For~\ref{level:remain} we need only consider vertices in $N(x)\cap Y$,
whose number is bounded by inequality~\eqref{eq:short-cost}.
For~\ref{level:same} we need only consider $x$ and its neighbors $y$ with
$f(x)\le f(y)<(\ln t)^{3/10}f(x)$. There are at most
$1+2\beta^2s(x)$ such neighbors by inequality~\eqref{eq:small}
applied to $x$ alone.

Thus each event shares variables with at most $\rho^4$ others.
Since $\ln\rho=(\ln\ln t)^4$ and $|R_v|\ge\omega(\ln t)^{1/5}$ in
the estimate for \ref{level:remain}, both failure probabilities are less than
$\frac1{e(\rho^4+1)}$. By Lemma~\ref{lem:lll} we can choose the
colors at this level so that \ref{level:same} and \ref{level:remain} hold.
\end{proof}

We now color all the small vertices scheduled for round $k$.
For an uncolored large vertex $v$, let $R_k(v)$ be its list at
the start of this round and $R'_k(v)$ its list just after we
color the small vertices.

\begin{lemma}\label{lem:small-round}
Suppose that at the start of round $k$, for every small vertex
$v\in V(J)$ with $s(v)\ge(\ln t)^{1/5}$, each update since the
start of round $k_0(v)$ has preserved at least a fraction $1/p$
of its available colors. We can color all small vertices scheduled
for round $k$, in increasing order of their levels, so that
the following hold.
\begin{enumerate}
\renewcommand{\theenumi}{(\arabic{enumi})}
\renewcommand{\labelenumi}{\textup{\theenumi}}
\item\label{round:defect} At each level, each vertex colored at that level
has fewer than $(\ln t)^{4/5}$ previously colored neighbors of
its color. Each vertex already colored or colored at the
current level has at most $(\ln t)^{4/5}$ neighbors of its color
among the small vertices colored at this level.
\item\label{round:small} After each level, every small vertex
$v$ still in $J$ with $s(v)\ge(\ln t)^{1/5}$ retains at least
a fraction $1/p$ of the colors available to it before this level.
\item\label{round:large} For every large vertex $v$ in $J$ at the
start of round $k$, each level excludes at most $2\zeta|R_k(v)|+(\ln t)^8+\rho^{1/4}$
colors at $v$. In particular,
\[
 |R'_k(v)|\ge(1-2a\zeta)|R_k(v)|-\sqrt\rho.
\]
\end{enumerate}
\end{lemma}

\begin{proof}
We apply Lemma~\ref{lem:small-level} to the small vertices at
levels $(k-1)a+1,\ldots,ka$, in this order. At each level,
Lemma~\ref{lem:small-level}\ref{level:remain} leaves at least
a fraction $1/20>1/p$ of the colors at each small vertex
specified in~\ref{round:small}. Thus the hypothesis holds
at the next level. This proves~\ref{round:defect} and~\ref{round:small}.

Let $v$ be a large vertex of $J$. At any one level, all
colors lost at $v$ to neighbors $x$ colored from $S_x(0,\zeta)$
belong to $S_v(\zeta)$. By Lemma~\ref{lem:labels}\ref{lists:contain} and~\ref{lists:size}, there
are at most $2\zeta |R_k(v)|+(\ln t)^8$ such colors. Each other
neighbor colored at this level belongs to $Y$ just before the
level is colored. By Lemma~\ref{lem:short}\ref{short:cost},
these neighbors exclude at most $\rho^{1/4}$ more colors.
There are at most $a$ levels, and
$a((\ln t)^8+\rho^{1/4})\le\sqrt\rho$. This proves~\ref{round:large}.
\end{proof}

\section{Proof of the upper bound in Theorem~\ref{thm-main}}\label{sec:color}

In each round we color the small vertices by
Lemma~\ref{lem:small-round}. We now choose which large vertices
to color in the same round. We first show that we can make
this choice without preventing the next application of
Lemma~\ref{lem:small-round}. We then estimate the number of
colors left at a large vertex and prove that every ordinary
vertex is colored in its scheduled round
(Lemma~\ref{lem:ordinary}) and every main vertex at most one
round later (Lemma~\ref{lem:main}).
\subsection{Completing a round}\label{sec:large}

After coloring the small vertices in round $k$, we consider
the set $S_k$ of large vertices scheduled for round $k$ and
uncolored main vertices scheduled for round $k-1$. We choose
a set $X_k\subseteq S_k$ and color $G[X_k]$ with defect at most
\[
 d_t=(1+30\varepsilon)\frac{\ln t}{\ln\ln t}.
\]
We form $J$ and $Y$ as in Definition~\ref{def:current}.
By Lemma~\ref{lem:current} we may apply Lemma~\ref{lem:labels}
to the current lists on $J$. We choose an interval in $(0,\zeta]$
for each ordinary vertex in $S_k$ and one in $(\zeta,1]$ for each
main vertex in $S_k$. By Lemma~\ref{lem:labels}\ref{lists:disjoint}, an edge between
an ordinary vertex and a main vertex cannot be monochromatic if
both vertices receive colors from the corresponding sublists.

Let $v$ be a main vertex and let $b=r_0(v)=\lfloor\tau(v)\rfloor$.
In round $b$ we use the interval $(\zeta,\zeta+\pi(v)]$, where
\[
 \pi(v)=(1-\varepsilon)(b+1-\tau(v)).
\]
If $v$ is still uncolored in round $b+1$, we use
$(\zeta,\zeta+1-\varepsilon]$. Thus the length in the first round
can be very small, but in the second round it is always
$1-\varepsilon$. In either round $k$ the length is at most
$(1-\varepsilon)(k+1-\tau(v))$. We will use this bound to compare
the colors offered to adjacent main vertices.

For an ordinary vertex $v\in S_k$, we want the interval to have
a small right endpoint when $s(v)$ is much larger than $s^*(v)$.
This limits the number of colors that such vertices can exclude
at a neighbor by Lemma~\ref{lem:labels}\ref{lists:contain} and~\ref{lists:size}. Recall that
$s(v)=\beta^{\theta(v)}s^*(v)$. For $i=\lfloor\theta(v)\rfloor$,
we choose a subinterval of
\[
 \left(\frac{\zeta}{2p^{2(i+2)}},\frac{\zeta}{2p^{2(i+1)}}\right].
\]
Distinct values of $i$ correspond to disjoint intervals.
For a fixed $i$, we further separate adjacent vertices at
different levels. Indeed, suppose $u\in S_k$ is an ordinary
neighbor of $v$ with $\lfloor\theta(u)\rfloor=i$.
By symmetry, we may assume that $j=\ell(u)-\ell(v)\ge0$.
Since both $\tau(u)$ and $\tau(v)$ lie in $[k,k+1)$,
by Lemma~\ref{lem:schedule} we have
\[
 -1<\tau(v)-\tau(u)\le\theta(u)+3-\frac{9j}{10a}.
\]
In particular, $j<2a(4+\theta(u))<2a(i+5)$.

We therefore divide the interval for $i$ into $2a(i+5)$ equal
subintervals, open on the left and closed on the right. Numbering
the subintervals from $0$ to $2a(i+5)-1$ in increasing order, we
choose for $v$ the one whose index is congruent to $\ell(v)$
modulo $2a(i+5)$. Its right endpoint is at most
$\zeta p^{-2\theta(v)}$. Since $a=p^5$ and $i+5\le5p^{2i}$, its
length is
\[
 \frac{\zeta(1-p^{-2})}{4a(i+5)p^{2i+2}}
 \ge\frac{\zeta p^{-4\theta(v)}}{40p^7}.
\]
If $u$ and $v$ receive intersecting intervals, then $j$ is a
multiple of $2a(i+5)$, so $j=0$. Since $|\theta(u)-\theta(v)|<1$
and $|\tau(u)-\tau(v)|<1$, we have
\[
 \beta^{-2}<\frac{s(u)}{s(v)}
 =\beta^{\tau(u)-\tau(v)+\theta(u)-\theta(v)}<\beta^2.
\]
Thus $u\in B_v^0$ and $v\in B_u^0$.

For each $v\in S_k$ with chosen interval $(c_1,c_2]$, the colors
we offer to $v$ form the set
\[
 C_k(v)=S_v(c_1,c_2)\setminus\bigcup_{x\in N(v)\cap Y}R_x.
\]
Since $C_k(v)\subseteq R_v$, no color in $C_k(v)$ has been used
on a neighbor of $v$, including the small neighbors just colored.
By excluding the lists of the neighbors in $Y$, we ensure that
no vertex of $Y$ loses a color when we color $X_k$.

Among all sets $X\subseteq S_k$ and colorings $\phi$ of $G[X]$
with $\phi(x)\in C_k(x)$ for every $x\in X$, we choose a pair
$(X_k,\phi_k)$ maximizing the potential
\begin{equation}\label{eq:choice}
 d_t|X|-|\{uv\in E(G[X]):\phi(u)=\phi(v)\}|.
\end{equation}
Such a pair exists since we may take $X=\emptyset$. We assign
color $\phi_k(x)$ to each $x\in X_k$.

\begin{lemma}\label{lem:potential}
Let $(X_k,\phi_k)$ be any pair maximizing the
potential~\eqref{eq:choice} subject to $\phi_k(x)\in C_k(x)$
for all $x\in X_k\subseteq S_k$. Then the following hold.
\begin{enumerate}
\renewcommand{\theenumi}{(\arabic{enumi})}
\renewcommand{\labelenumi}{\textup{\theenumi}}
\item\label{pot:defect} Every $x\in X_k$ has at most $d_t$ neighbors
of its color in $X_k$.
\item\label{pot:blocked} For every $v\in S_k\setminus X_k$, each color
in $C_k(v)$ is used on at least $d_t$ neighbors of $v$ in $X_k$.
If $v$ is ordinary, all these neighbors are ordinary and belong
to $B_v^0$. If $v$ is main, all these neighbors are main.
\item\label{pot:keep} Every small vertex $x\in V(J)$ retains
at least a fraction $1/p$ of its available colors when we
color $X_k$.
\end{enumerate}
\end{lemma}

\begin{proof}
If $x\in X_k$ has $m$ neighbors of its color in $X_k$, then
deleting $x$ changes the potential~\eqref{eq:choice} by
$m-d_t$. Thus $m\le d_t$. On the other hand, if
$v\in S_k\setminus X_k$ and $i\in C_k(v)$, we can add $v$ to
$X_k$ and assign it color $i$. If $m$ neighbors of $v$ in $X_k$
have color $i$, the change is $d_t-m$. Thus $m\ge d_t$.

For each such neighbor $u$, the color $i$ belongs to both
$C_k(u)$ and $C_k(v)$. By Lemma~\ref{lem:labels}\ref{lists:disjoint},
the intervals of $u$ and $v$ intersect. Thus either both are
main or both are ordinary. In the latter case, the choice of
the subintervals ensures that $u\in B_v^0$. This proves~\ref{pot:blocked}.

For~\ref{pot:keep}, let $x$ be a small vertex of $J$. When
we color $X_k$, the list at $x$ does not change if $x\in Y$. Otherwise
$|R_x|\ge(\ln t)^{20}$. All intervals used on $X_k$ have right
endpoint at most $1-\varepsilon+\zeta$. Hence all colors lost at
$x$ belong to $S_x(1-\varepsilon+\zeta)$, and by
Lemma~\ref{lem:labels}\ref{lists:contain} and~\ref{lists:size} their number is at most
\[
 (1+\zeta^2)(1-\varepsilon+\zeta)|R_x|+(\ln t)^8
 \le\left(1-\frac1p\right)|R_x|.\qedhere
\]
\end{proof}

We can therefore carry out $1+\max_v r_0(v)$ rounds. Indeed,
at the start of round $k_0(x)$ there are no previous updates
to check for $x$. From then on,
Lemma~\ref{lem:small-round}\ref{round:small} applies after each
level of small vertices and Lemma~\ref{lem:potential}\ref{pot:keep}
after we color $X_k$. Thus the hypothesis of
Lemma~\ref{lem:small-round} holds at the start of every round.
It remains to prove that no vertex is left uncolored.

\subsection{The number of available colors}

Fix the choices in these rounds. We first estimate the number
of colors that a large vertex retains from one round to the next.
Recall that $R_k(v)$ and $R'_k(v)$ are the lists at $v$ before
and after the small vertices of round $k$ are colored, respectively.

\begin{lemma}\label{lem:retention}
Let $v$ be a large vertex and let $b=r_0(v)$. Consider rounds
$k_0(v),\ldots,b$, and include round $b+1$ if $v$ is main and
$v\notin X_b$. For each such round $k$,
\begin{equation}\label{eq:retain}
 |R'_k(v)|\ge(1-3a\zeta)|R_k(v)|-\sqrt\rho,\qquad
 |R_{k+1}(v)|\ge\frac{|R_k(v)|}p-\sqrt\rho,
\end{equation}
where the second inequality requires that round $k+1$ is also
included. For any two of these rounds $k\le r$,
\begin{equation}\label{eq:backward}
 |R_k(v)|\le p^{r-k}(|R_r(v)|+2\sqrt\rho).
\end{equation}
\end{lemma}

\begin{proof}
No large vertex is colored before its scheduled round.
If round $b+1$ is included, then $v$ is still uncolored at
its start. Thus $v$ belongs to $J$ at each application of
Lemma~\ref{lem:labels} in these rounds. The first inequality
in~\eqref{eq:retain} follows from
Lemma~\ref{lem:small-round}\ref{round:large}.
If round $k+1$ is also included, $v$ is not colored in round $k$.
Every interval used on $X_k$ ends at or before $1-\varepsilon+\zeta$.
Thus by
Lemma~\ref{lem:labels}\ref{lists:contain} and~\ref{lists:size},
\[
 |R_{k+1}(v)|\ge\bigl(1-(1+\zeta^2)(1-\varepsilon+\zeta)\bigr)|R'_k(v)|
 -(\ln t)^8\ge\frac{\varepsilon}2|R'_k(v)|-(\ln t)^8.
\]
Since $(1-3a\zeta)\frac{\varepsilon}2>\frac1p$ and
$\frac{\varepsilon}2\sqrt\rho+(\ln t)^8\le\sqrt\rho$,
the second inequality in~\eqref{eq:retain} follows. Iterating
it and using $\sum_{i=0}^{r-k-1}p^{-i}\le2$, we obtain
inequality~\eqref{eq:backward}.
\end{proof}

For neighbors in $N^{7a+j}(v)$ we can count one lost color
per vertex. The next lemma bounds the number of colors lost
to small and ordinary neighbors not in this set.

\begin{lemma}\label{lem:loss}
Let $v$ be a large vertex, $b=r_0(v)$ and $r$ one of the rounds
in Lemma~\ref{lem:retention}. Let $j\ge0$ be an integer with
$r+4j\le b+1$. In rounds $k_0(v),\ldots,r-1$, the small and
ordinary neighbors of $v$ not in $N^{7a+j}(v)$ exclude at most
\begin{equation}\label{eq:loss}
 \frac{\varepsilon}3|R_r(v)|+\sqrt\rho
\end{equation}
colors at $v$.
\end{lemma}

\begin{proof}
Let $u\in N(v)\setminus N^{7a+j}(v)$ be small or ordinary and
suppose that $u$ is colored in round $k$ with $k_0(v)\le k<r$. Then
$\ell(v)-\ell(u)<7a+j$ and $\tau(u)<k+1$. Whether $u$ lies at an
earlier level than $v$ or not, by inequality~\eqref{eq:times} we have
\[
 b-k-1<\tau(v)-\tau(u)\le\theta(u)+3+4(7a+j).
\]
Hence $\theta(u)>b-k-29a-4j\ge r-k-30a$.
If $u$ is ordinary, the right endpoint of its interval is at most
$\zeta p^{-2\theta(u)}$. If $u$ is small, then $\theta(u)=0$.
In either case
\[
 \zeta p^{-2\theta(u)}\le\zeta p^{60a-2(r-k)}
 =\sqrt\omega\,p^{-2(r-k)}.
\]
By inequality~\eqref{eq:backward} and
parts~\ref{lists:contain} and~\ref{lists:size} of Lemma~\ref{lem:labels},
the number of colors excluded
by all such ordinary neighbors in $X_k$ is at most
\[
 2\sqrt\omega\,p^{-2(r-k)}|R_k(v)|+(\ln t)^8
 \le 2\sqrt\omega\,p^{-(r-k)}(|R_r(v)|+2\sqrt\rho)+(\ln t)^8.
\]
If there is such a small neighbor in round $k$, then
$\zeta\le\sqrt\omega\,p^{-2(r-k)}$. Thus by
Lemma~\ref{lem:small-round}\ref{round:large}, the same estimate
with an additional $\rho^{1/4}$ holds at each level of small
vertices in this round.

We add these bounds for at most $a$ levels of small vertices
and one set of large vertices per round. Also $v$ lies in
$J$ in every round from $k_0(v)$ through $r$, so $|\ell(v)-ka|\le\ln t$
throughout this range by Lemma~\ref{lem:current}. Hence there
are at most $(\ln t)^2$ rounds. The coefficient of $|R_r(v)|$
in the sum of the bounds is at most
\[
 2(a+1)\sqrt\omega\sum_{i=1}^{\infty}p^{-i}
 =\frac{2(a+1)\sqrt\omega}{p-1}<\frac{\varepsilon}3.
\]
The remaining terms sum to at most
\[
 \frac{2\varepsilon}3\sqrt\rho
 +(a+1)(\ln t)^2\bigl((\ln t)^8+\rho^{1/4}\bigr)\le\sqrt\rho.
\]
Adding the two estimates proves the lemma.
\end{proof}

\subsection{Coloring the ordinary vertices}

At an ordinary vertex $v$, only neighbors in $B_v^0$ can use
a color offered to $v$ in the same round. We show that there
are too few such neighbors to use every offered color $d_t$
times.

\begin{lemma}\label{lem:ordinary}
Every ordinary vertex $v$ belongs to $X_{r_0(v)}$.
\end{lemma}

\begin{proof}
Let $b=r_0(v)$. We first show that at least $\omega s(v)$
colors are available at the start of round $b$. By the choice
of $i$ in inequality~\eqref{eq:start},
$t-|N^{7a+i}(v)|=a^is(v)$. The vertices in $N^{7a+i}(v)$ can
therefore exclude at most $t-a^is(v)$ colors in all.

Consider the start of round $r=\max\{k_0(v),b-29a-4i\}$.
If $r=k_0(v)$, then $|R_r(v)|\ge a^is(v)$ by
inequality~\eqref{eq:start}. Suppose that $r>k_0(v)$. Every neighbor
$u$ not in $N^{7a+i}(v)$ colored in a round $k<r$ satisfies
$\theta(u)>b-k-29a-4i=r-k>0$ since $\ell(v)-\ell(u)<7a+i$
and $\tau(u)<k+1$ in inequality~\eqref{eq:times}. Thus $u$ is ordinary. Also
$k\ge k_0(v)$ by the choice of $k_0(v)$. Since
$r=b-29a-4i$, we have $r+4i\le b+1$. Applying
inequality~\eqref{eq:loss} of Lemma~\ref{lem:loss} with $j=i$,
we obtain
\[
 t-|R_r(v)|\le t-a^is(v)+\frac{\varepsilon}3|R_r(v)|+\sqrt\rho.
\]
In either case $|R_r(v)|\ge\frac12a^i s(v)$ since $s(v)>\rho$.
As $b-r\le29a+4i$, by inequality~\eqref{eq:backward} we have
\begin{equation}\label{eq:large-list}
 |R_b(v)|\ge\frac{a^i s(v)}{2p^{29a+4i}}-2\sqrt\rho\ge\omega s(v).
\end{equation}
Indeed, $\frac{a^i}{p^{29a+4i}}=p^{i-29a}\ge p^a\omega$ and
$s(v)>\rho$, so $\omega s(v)>2\sqrt\rho$ for sufficiently large $t$.

The interval for $v$ has length at least
$\frac{\zeta}{40p^7}p^{-4\theta(v)}$. Since $\beta\ge p^4$,
the factor $p^{-4\theta(v)}$ is at least
$\beta^{-\theta(v)}=\frac{s^*(v)}{s(v)}$. The list available after we
color the small vertices is $R'_b(v)$, and we discard at most
$\rho^{1/4}$ colors on account of $Y$. Thus by
Lemma~\ref{lem:labels}\ref{lists:size} and inequalities~\eqref{eq:retain},
\eqref{eq:large-list} and~\eqref{eq:short-cost},
\[
 |C_b(v)|\ge\frac{(1-\zeta^2)\zeta}{40p^7}
 \bigl((1-3a\zeta)\omega s^*(v)-\sqrt\rho\bigr)
 -(\ln t)^8-\rho^{1/4}
 \ge\frac{\zeta\omega s^*(v)}{80p^7}.
\]
If $v\notin X_b$, then by Lemma~\ref{lem:potential}\ref{pot:blocked},
each color in $C_b(v)$ occurs on at least $d_t$ vertices of
$B_v^0\cap X_b$. Since each vertex receives only one color,
\[
 |B_v^0|\ge d_t|C_b(v)|
 \ge\frac{d_t\zeta\omega s^*(v)}{80p^7}
 >\omega^4 d_0s^*(v),
\]
where the strict inequality follows from $d_t>d_0$ and
$80p^7\sqrt\omega<1$, since $\zeta\omega=\omega^{7/2}$.
This contradicts $|B_v^0|\le\omega^4 d_0s^*(v)$ for ordinary
vertices. Thus $v\in X_b$.
\end{proof}

\subsection{Coloring the main vertices}

A main vertex may have too many neighbors at its own level
for the proof of Lemma~\ref{lem:ordinary} to apply. Instead,
we count the neighbors that would prevent it from receiving
a color in either of two successive rounds.

\begin{lemma}\label{lem:main}
Every main vertex $v$ belongs to $X_{r_0(v)}\cup X_{r_0(v)+1}$.
\end{lemma}

\begin{proof}
Let $b=r_0(v)$ and suppose that $v\notin X_b\cup X_{b+1}$.
Since $v\in S_b\setminus X_b$, we have $v\in S_{b+1}$.
By Lemma~\ref{lem:potential}\ref{pot:blocked}, each color in
$C_k(v)$ was used on at least $d_t$ neighbors of $v$ in $X_k$
for $k=b,b+1$. In particular,
$C_b(v)$ is disjoint from $R_{b+1}(v)$ and hence from $C_{b+1}(v)$.

Recall that $D_v=N^{4p}(v)$, $q(v)=|B_v|/d_0$ and
$A_v=\{u\in B_v:2s(u)\le q(v)\}$. We count each neighbor in
$D_v\cup A_v$ as one and each in $B_v\setminus A_v$ as
$\frac1{d_0}$. By Lemma~\ref{lem:weights}, the sum over all
these neighbors is at most
\[
 |D_v|+|A_v|+q(v)\le t+\varepsilon\omega^4s(v).
\]
We will exceed this bound by counting neighbors according to
their colors.

Consider a main neighbor $u\notin D_v$ colored by the end of
round $b+1$. Then $r_0(u)\le b+1$, so $\tau(u)<b+2\le\tau(v)+2$.
If $\ell(u)\ge\ell(v)$, by Lemma~\ref{lem:schedule} with
$\theta(u)=0$ we have
\[
 -2<\tau(v)-\tau(u)\le3-\frac{9(\ell(u)-\ell(v))}{10a}.
\]
It follows that $\ell(u)-\ell(v)<50a/9<6a$. This upper bound
also holds if $\ell(u)<\ell(v)$. Since $u\notin D_v$, we have
$\ell(u)>\ell(v)-4p$.
Since $s^*(u)=s(u)$ and $s^*(v)=s(v)$, we have
\[
 \frac{s(u)}{s(v)}
 =\beta^{\tau(u)-\tau(v)+(\ell(v)-\ell(u))/a}
 <\beta^{2+4/p^4}<\beta^3.
\]
Hence $u\in B_v$. Furthermore, if $\tau(u)\le\tau(v)-\frac8{p^4}$,
then
\[
 s(u)\le\beta^{-4/p^4}s(v)
 \le\frac{\omega^4s(v)}2\le\frac{q(v)}2,
\]
since $q(v)\ge |B_v^0|/d_0\ge\omega^4s(v)$ and $\beta$ tends to
infinity. Thus $u\in A_v$ in this case.

For $k=b,b+1$ and each color in $C_k(v)$, we count all neighbors
of $v$ that received this color in $X_k$. By
Lemma~\ref{lem:potential}\ref{pot:blocked}, there are at least
$d_t$ such neighbors, all main. They therefore belong to
$D_v\cup B_v$, so their contribution for each color is at least
\[
 \frac{d_t}{d_0}=1+\frac{10\varepsilon}{1+20\varepsilon}>1+9\varepsilon.
\]

Of the $t-|R_{b+1}(v)|$ colors lost before round $b+1$, we have
already counted neighbors for the colors in $C_b(v)$. For each
other lost color used on $D_v\cup A_v$ before round $b+1$, we
count one such neighbor. Let $Z$ consist of the remaining lost
colors. No vertex has been counted twice since it receives only
one color and keeps it.

Every neighbor colored before round $k_0(v)$ belongs to $D_v$.
Since $N^{7a}(v)\subseteq D_v$, by Lemma~\ref{lem:loss} with
$j=0$ and $r=b+1$, at most
$\frac{\varepsilon}3|R_{b+1}(v)|+\sqrt\rho$ colors in $Z$ were
lost to small or ordinary neighbors.

Any other color in $Z$ was lost to a main neighbor
$u\notin D_v\cup A_v$. For such a neighbor,
$\tau(u)>\tau(v)-\frac8{p^4}\ge b-\frac8{p^4}$, so
$r_0(u)\ge b-1$. Thus we need only consider rounds $b-1$ and
$b$, omitting the former if $b=1$. In both rounds $v$ belongs
to $J$ since $k_0(v)\le\max\{1,b-1\}$.

Suppose first that $u$ was colored in round $b-1$. The length of
its interval was at most $(1-\varepsilon)(b-\tau(u))<\frac8{p^4}$.
All colors lost to such neighbors therefore belong to
$S_v(\zeta+\frac8{p^4})$ by Lemma~\ref{lem:labels}\ref{lists:contain}. By
Lemma~\ref{lem:labels}\ref{lists:size}, their number is at most
\[
 (1+\zeta^2)\left(\zeta+\frac8{p^4}\right)|R'_{b-1}(v)|+(\ln t)^8.
\]

In round $b$, the length of the interval for $u$ is at most
\[
 (1-\varepsilon)(b+1-\tau(u))\le\pi(v)+\frac8{p^4}.
\]
Consequently all colors lost to such neighbors belong to
$S_v(\zeta+\pi(v)+\frac8{p^4})$. The endpoint is less than one
since $\pi(v)\le1-\varepsilon$ and
$\zeta+\frac8{p^4}<\varepsilon$. By Lemma~\ref{lem:labels}\ref{lists:contain}
applied at $v$ itself, this same sublist contains $C_b(v)$.
None of the colors in $C_b(v)$ belongs to $Z$. By
Lemma~\ref{lem:labels}\ref{lists:size} and inequality~\eqref{eq:short-cost},
\[
 |C_b(v)|\ge(1-\zeta^2)\pi(v)|R'_b(v)|-(\ln t)^8-\rho^{1/4}.
\]
Subtracting this lower bound from the upper bound on the size
of the sublist, we obtain
\begin{align*}
 \left|S_v\left(\zeta+\pi(v)+\frac8{p^4}\right)\setminus C_b(v)\right|
 &\le\left(\zeta+\frac8{p^4}+2\zeta^2\right)|R'_b(v)|\\
 &\qquad +2(\ln t)^8+\rho^{1/4}.
\end{align*}
Indeed, $(1+\zeta^2)(\zeta+\pi(v)+\frac8{p^4})-(1-\zeta^2)\pi(v)
\le\zeta+\frac8{p^4}+2\zeta^2$, since both $\pi(v)$ and
$\zeta+\pi(v)+\frac8{p^4}$ are at most one.

The same estimate with $R'_{b-1}(v)$ in place of $R'_b(v)$
suffices for round $b-1$ when $b>1$. For either round $k$, by
inequality~\eqref{eq:backward} we have
$|R'_k(v)|\le |R_k(v)|\le p^2(|R_{b+1}(v)|+2\sqrt\rho)$.
Since $2p^2(\zeta+8/p^4+2\zeta^2)<\varepsilon/3$, the number
of colors in $Z$ lost to main neighbors is at most
\[
 \frac{\varepsilon}3\bigl(|R_{b+1}(v)|+2\sqrt\rho\bigr)
 +4(\ln t)^8+2\rho^{1/4}
 \le\frac{\varepsilon}3|R_{b+1}(v)|+\sqrt\rho.
\]
Including the colors lost to small and ordinary neighbors, we
have $|Z|\le\varepsilon|R_{b+1}(v)|+2\sqrt\rho$.

If $C_b(v)$ is small, many colors must still be available in
round $b+1$. Indeed, the lost colors not in $C_b(v)\cup Z$ all
occur on $D_v\cup A_v$. Thus by Lemma~\ref{lem:weights},
\[
 t-|R_{b+1}(v)|-|C_b(v)|-|Z|
 \le |D_v|+|A_v|\le t+\varepsilon\omega^4 s(v)-q(v).
\]
Substituting the bound on $|Z|$, we have
\[
 |C_b(v)|+(1+\varepsilon)|R_{b+1}(v)|
 \ge q(v)-\varepsilon\omega^4 s(v)-2\sqrt\rho.
\]
Since $q(v)\ge\omega^4s(v)>\omega^4\rho$, for sufficiently large
$t$ we have $5\sqrt\rho<\varepsilon q(v)$. Hence
\[
 |C_b(v)|+|R_{b+1}(v)|\ge\frac{1-2\varepsilon}{1+\varepsilon}q(v)
 \ge\frac12q(v).
\]

In round $b+1$ we use the full interval $(\zeta,\zeta+1-\varepsilon]$.
By Lemma~\ref{lem:labels}\ref{lists:size} and inequalities~\eqref{eq:short-cost}
and~\eqref{eq:retain}, we have
\begin{align*}
 |C_{b+1}(v)|
 &\ge (1-\zeta^2)(1-\varepsilon)|R'_{b+1}(v)|-(\ln t)^8-\rho^{1/4}\\
 &\ge \left(1-\frac{3\varepsilon}2\right)|R_{b+1}(v)|-2\sqrt\rho.
\end{align*}
Here $(1-\zeta^2)(1-\varepsilon)(1-3a\zeta)\ge1-\frac{3\varepsilon}2$.

Each of the $t-|R_{b+1}(v)|-|Z|$ lost colors for which we
counted a neighbor contributes at least one. Each color in
$C_b(v)$ contributes at least $9\varepsilon$ more, and each
color in $C_{b+1}(v)$ contributes at least $1+9\varepsilon$ in
round $b+1$. Since $(1+9\varepsilon)(1-\frac{3\varepsilon}2)>1+7\varepsilon$
and $2+2(1+9\varepsilon)<5$, we have
\begin{align*}
 |D_v|+|A_v|+q(v)
 &\ge t-|R_{b+1}(v)|-|Z|+9\varepsilon|C_b(v)|+(1+9\varepsilon)|C_{b+1}(v)|\\
 &\ge t+6\varepsilon\bigl(|C_b(v)|+|R_{b+1}(v)|\bigr)-5\sqrt\rho\\
 &\ge t+3\varepsilon q(v)-5\sqrt\rho\\
 &>t+\varepsilon\omega^4s(v),
\end{align*}
contrary to Lemma~\ref{lem:weights}. Thus $v\in X_b\cup X_{b+1}$.
\end{proof}

\subsection{The defect of the coloring}\label{sec:finish}

By Lemmas~\ref{lem:ordinary} and~\ref{lem:main}, in every round $k$,
\begin{equation}\label{eq:uncolored}
 S_k\setminus X_k\subseteq\{v:v\text{ is main and }r_0(v)=k\}.
\end{equation}
In particular, if a main vertex is left uncolored in its
scheduled round $k$, it belongs to $S_{k+1}$ and hence to
$X_{k+1}$ by inclusion~\eqref{eq:uncolored} for round $k+1$.
Together with Lemma~\ref{lem:small-round}, this shows that
every vertex receives a color. Let $r(v)$ be the round in
which $v$ receives its color. Then $r(v)=r_0(v)$ if $v$ is
small or ordinary, and $r_0(v)\le r(v)\le r_0(v)+1$ if $v$ is main.

Let $y\in V(G)$. If $y$ is large, then $y\in X_{r(y)}$. No
neighbor colored before we colored $X_{r(y)}$ has the color of
$y$, and at most $d_t$ neighbors in $X_{r(y)}$ have its color by
Lemma~\ref{lem:potential}\ref{pot:defect}. If $y$ is small, then by
Lemma~\ref{lem:small-round}\ref{round:defect} fewer than $(\ln t)^{4/5}$
previously colored neighbors have its color.

Every remaining neighbor $x$ of the same color as $y$ is small,
since a large vertex avoids the colors of all previously colored
neighbors. Thus $x$ was colored either together with $y$ at a
level of small vertices or later. If $r(y)<r(x)$, then
\[
 \ell(y)\le a r_0(y)\le a r(y)\le a(r(x)-1)=a(r_0(x)-1)<\ell(x).
\]
If $r(y)=r(x)$, then $y$ is also small, since in this round we
colored all small vertices before the large vertices. Hence
$\ell(y)\le\ell(x)$ by the order of the levels.

If $\ell(y)<\ell(x)$, then $y$ was already colored when we
colored $x$, so $y\notin T_x$. If $\ell(y)=\ell(x)$, then
$f(y)=f(x)$. In either case
\[
 1\le\frac{f(y)}{f(x)}=\beta^{\ell(x)-\ell(y)}<(\ln t)^{3/10}<\beta^p.
\]
Thus all such neighbors $x$ lie at levels
$\ell(y),\ldots,\ell(y)+p-1$. When we color the small vertices at
a level containing such an $x$, we either color $y$ at the same
time or have already colored it. Thus by Lemma~\ref{lem:small-round}\ref{round:defect},
at most $(\ln t)^{4/5}$ of these neighbors lie at each level.

Since $p$ depends only on $\varepsilon$, for sufficiently large
$t$ the defect is at most
\[
 d_t+(p+1)(\ln t)^{4/5}\le(1+31\varepsilon)\frac{\ln t}{\ln\ln t}.
\]
As $\varepsilon$ is arbitrary, the upper bound follows. Together
with the lower bound in Section~\ref{sec-lower}, this proves
Theorem~\ref{thm-main}.

\section*{Statement of AI use}

The authors used \mbox{GPT-6.3} to prove the upper bound in
Theorem~\ref{thm-main} and \mbox{GPT-6.2} to prove the lower bound.
In earlier work on $\lambda_\ell(t)$, the authors obtained the
upper bounds
$O(t^{3/2}(\ln t)^{1/4})$ with \mbox{GPT-5.6},
$O(\sqrt{t}\,\frac{\ln t}{\ln\ln t})$ with \mbox{GPT-6.1} and
$O(\sqrt{t\ln t})$ with \mbox{GPT-6.2}.
The proof of Theorem~\ref{thm-main} has been formalized in Lean~4.
The authors take full responsibility for the content of this paper.

\begingroup
\normalsize
\newcommand{\doi}[1]{\href{https://doi.org/#1}{\urlstyle{tt}\nolinkurl{doi:#1}}}

\endgroup
\end{document}